\documentclass[11pt]{article}
\usepackage[margin=1.17in]{geometry}
\usepackage[T1]{fontenc}
\usepackage{lmodern,textcomp}

\usepackage{amsmath,amssymb,amsthm,mathtools,bm,mathrsfs}
\usepackage{microtype,enumitem}
\usepackage[table]{xcolor}
\usepackage{booktabs,tabularx,array}
\usepackage{float}
\usepackage{tikz}
\usetikzlibrary{decorations.pathreplacing}
\usepackage{hyperref}
\hypersetup{colorlinks=true,linkcolor=black,citecolor=black,filecolor=black,urlcolor=black,
  pdfauthor={Qinfeng Jiang, Qi Ma, Hua-Yang Wang},
  bookmarksnumbered=true,
  pdftitle={Optimal Regularity of the Weyl Problem with Nonnegative Gaussian Curvature}}
\usepackage[title]{appendix}
\newtheorem{theorem}{Theorem}[section]
\newtheorem{lemma}[theorem]{Lemma}
\newtheorem{proposition}[theorem]{Proposition}
\newtheorem{corollary}[theorem]{Corollary}
\theoremstyle{definition}

\theoremstyle{remark}

\numberwithin{equation}{section}

\newcommand{\Z}{\mathbb Z}

\newcommand{\R}{\mathbb R}

\DeclarePairedDelimiter{\abs}{\lvert}{\rvert}
\DeclarePairedDelimiter{\norm}{\lVert}{\rVert}
\newcommand{\dd}{\mathrm d}
\newcommand{\e}{\mathrm e}

\newcommand{\T}{\mathrm T}

\newcommand{\loc}{\mathrm{loc}}
\newcommand{\II}{\mathrm{II}}

\DeclareMathOperator{\supp}{supp}

\DeclareMathOperator{\diag}{diag}
\allowdisplaybreaks[2]
\setlist[enumerate]{leftmargin=*,labelsep=.55em,itemsep=3pt,topsep=4pt}
\setlist[itemize]{leftmargin=*,labelsep=.55em,itemsep=3pt,topsep=4pt}

\title{\textbf{Optimal Regularity of the Weyl Problem with Nonnegative Gaussian Curvature}\bigskip}
\author{\medskip Qinfeng Jiang,\ \ Qi Ma%
  \thanks{Q. Ma is partially supported by NSF grant DMS-2554267.},\ \ Hua-Yang Wang%
  \thanks{H.-Y. Wang is partially supported by NSFC grant 12601183.}}
\date{}

\begin{document}
\maketitle
\vspace{-\baselineskip}
\begin{abstract}
Guan--Li [\emph{J.\ Differential Geom.} \textbf{39} (1994)]
proved that if $g\in C^4$ is a Riemannian metric on the two-sphere $\mathbb S^2$ with nonnegative Gaussian curvature, then $(\mathbb S^2,g)$ admits a $C^{1,1}$
isometric embedding into Euclidean space $\R^3$.
This raises two natural questions.
\begin{itemize}[itemsep=2pt,parsep=0pt]
\item For a given $\alpha\in(0,1]$, does the same conclusion hold if $g\in C^{3,\alpha}$?
\item If $g$ is smooth, must $(\mathbb S^2,g)$ admit a $C^2$ isometric embedding into $\R^3$?
\end{itemize}
\noindent
We prove that the answer to the first question is affirmative precisely when $\alpha=1$
and we answer the second in the negative, even for $C^2$ isometric immersions.


\end{abstract}

\section{Introduction}\label{sec:intro}

In 1916, Weyl~\cite{Weyl1916} asked whether every metric $g$ on $\mathbb S^2$ with positive Gaussian curvature admits a $C^2$ isometric embedding into $\R^3$ as a closed convex surface.
Weyl proposed the method of continuity and obtained a priori estimates for the second derivatives of the embedding.
It was after twenty years that Lewy~\cite{Lewy1938} first solved this problem if $g$ is real-analytic.
In 1953, Nirenberg~\cite{Nirenberg1953} solved this problem when $g$ is $C^4$ by completing Weyl's continuity method.
A key ingredient was Nirenberg's work on a priori estimates for fully nonlinear elliptic equations in two dimensions~\cite{NirenbergHolder1953}.
An independent approach was based on the theory of convex surfaces.
Aleksandrov~\cite{Aleksandrov1942} used polyhedral approximation to realize the distance induced by $g$ as the intrinsic distance on a closed convex surface in $\R^3$.
Pogorelov~\cite{Pogorelov1949,PogorelovBending,Pogorelov1961} established the regularity of this realization. 
For further results on the Weyl problem, see Han--Hong~\cite[Chapter~9]{HanHong}.

We now consider metrics $g$ on $\mathbb S^2$ whose Gaussian curvature $K_g$ is nonnegative.
Iaia~\cite{Iaia} proved that every $C^4$ metric on $\mathbb S^2$ admits
a $C^{1,1}$ isometric embedding into $\R^3$ if $K_g$ vanishes at exactly
one point $p$ and $\Delta_g K_g\ge 0$ near $p$.
Later, Guan--Li~\cite{GuanLi} and Hong--Zuily~\cite{HongZuily}
independently obtained the same conclusion without these additional
assumptions on the Gaussian curvature.
For smooth metrics, C.-S.~Lin~\cite{Lin1985} established local $C^2$ isometric embeddings near every point on $\mathbb S^2$.
Burago--Shefel'~\cite{BuragoShefel} gave an example of a smooth metric on $\mathbb S^2$ admitting no global $C^3$ isometric embedding into $\R^3$,
see also Iaia~\cite{Iaia}.
Motivated by the above results, we study the following two questions concerning the sharpness of the regularity assumptions on the metric and the optimal regularity of the embedding.
\begin{description}[itemsep=2pt,parsep=0pt]
\item[$(\mathbf{Q1})$] Does every $C^{3,\alpha}$ metric, $\alpha \in (0,1]$ on $\mathbb S^2$ with nonnegative Gaussian curvature admit a $C^{1,1}$ isometric embedding into $\R^3$?
\item[$(\mathbf{Q2})$] Does every smooth metric on $\mathbb S^2$ with nonnegative Gaussian curvature  admit a $C^2$ isometric embedding into $\R^3$?
\end{description}

An embedding $X\colon\mathbb S^2\to\R^3$ is \emph{convex} 
if $X(\mathbb S^2)=\partial\mathcal K$ for some compact convex set $\mathcal K\subset\R^3$ with nonempty interior.
Our first theorem gives an affirmative answer to $(\mathbf{Q1})$ precisely when $\alpha=1$.
\begin{theorem}\label{thm:C31}
Every $C^{3,1}$ Riemannian metric $g$ on $\mathbb S^2$ with 
$K_g\ge 0$ admits a $C^{1,1}$ convex isometric embedding into $\R^3$.
However, there exists a Riemannian metric $g_0$ on $\mathbb S^2$ with
$K_{g_0}\ge 0$ such that $g_0\in C^{3,\alpha}(\mathbb S^2)$ for every
$0<\alpha<1$ and $(\mathbb S^2,g_0)$ admits no $C^{1,1}$ isometric
immersion into $\R^3$.
\end{theorem}

The proof of the first assertion of Theorem~\ref{thm:C31} follows the argument of Guan--Li~\cite{GuanLi}.
To prove the existence of \(C^{1,1}\) isometric embeddings, Guan--Li~\cite{GuanLi} established a uniform bound on the mean curvature in terms of the intrinsic diameter, \(\|K_g\|_{L^{\infty}}\), and \(\|\Delta_g K_g\|_{L^{\infty}}\). 
The last term involves fourth derivatives of \(g\). 
Later, Li--Weinstein~\cite{LiWeinstein} extended this estimate to dimensions $n \geq 2$. 
In the same paper, Li--Weinstein~\cite[Remark~1]{LiWeinstein} asked whether it is possible to bound the mean curvature $H$ by quantities involving only up to third derivatives of the metric $g$.
As a consequence of Theorem \ref{thm:C31}, we show that in dimension two even a uniform $C^{3,\alpha}$ bound on $g$ does not suffice to control the mean curvature $H$ for any fixed $0<\alpha<1$.
\begin{corollary}\label{cor:mean-curvature-blowup}
There exists a sequence of smooth convex embeddings $X_j\colon\mathbb S^2\to\R^3$ whose induced metrics $g_j$, Gaussian curvatures $K_{g_j}$, and mean curvatures $H_j$ satisfy
\[
 K_{g_j}>0,\qquad
 g_j\rightarrow g_0 \quad\text{in } C^{3,\alpha}\ \text{for every }0<\alpha<1,
 \qquad \|H_j\|_{L^\infty(\mathbb S^2)}\rightarrow\infty,
\]
where $g_0$ is the metric given in Theorem~\ref{thm:C31}.
\end{corollary}

Now we turn to $(\mathbf{Q2})$, which comes from Guan--Li~\cite[Question~1]{GuanLi}.
For metrics with $K_g\ge 0$, Guan--Sawyer~\cite{GuanSawyer} established $C^2$ regularity of convex isometric embeddings under additional hypotheses.
For recent developments, see Li--Su~\cite{LiSu}.
The regularity of such embeddings is closely related to solutions to degenerate Monge--Amp\`ere equations, see Guan~\cite{Guan1997}, Guan--Trudinger--Wang~\cite{GuanTrudingerWang1999},
Sawyer--Wheeden~\cite{SawyerWheeden2006}, Daskalopoulos--Savin~\cite{DaskalopoulosSavin2009}, Jin--Xiong~\cite{JinXiong2014}, and so on.
Our main result gives a negative answer to $(\mathbf{Q2})$ by constructing a smooth metric on $\mathbb S^2$ whose Gaussian curvature vanishes precisely along an arc.

\begin{theorem}\label{thm:main}
There exist a smooth Riemannian metric $g_*$ on $\mathbb S^2$ and a
minimizing $g_*$-geodesic arc $\Gamma$ such that the Gaussian curvature
$K_{g_*}$ satisfies
\[
 K_{g_*}=0 \quad \text{on }\Gamma,\qquad
 K_{g_*}>0 \quad \text{on }\mathbb S^2\setminus\Gamma.
\]
Moreover, $(\mathbb S^2,g_*)$ admits a $C^{1,1}$ convex isometric embedding but no
$C^2$ isometric immersion into $\R^3$.
\end{theorem}

We discuss the ideas common to both constructions in Theorem \ref{thm:C31} and Theorem \ref{thm:main}.
By Lemma~\ref{lem:closed-convexity}, every $C^{1,1}$ isometric immersion of $(\mathbb S^2,g)$ into $\R^3$ is a convex embedding.
By Pogorelov's rigidity theorem (Lemma~\ref{lem:convex-rigidity}), any two convex isometric embeddings \(X_1,X_2\) of the same metric satisfy \(X_1=\mathcal R\circ X_2\) for some isometry \(\mathcal R\) of \(\mathbb R^3\).
Hence \(X_1\) and \(X_2\) have the same regularity. 
Therefore, it suffices to construct one convex embedding with the desired regularity in each case.

Both counterexamples reduce to the construction of a local convex graph whose induced metric, in suitable coordinates, is more regular than the graph itself.
In our constructions, the graph is smooth and has positive Gaussian curvature away from a point in Theorem~\ref{thm:C31} and away from an arc in Theorem~\ref{thm:main}.
Indeed, by Lemma  \ref{lem:ellipsoidal-completion}, we can smoothly glue the local convex graph to a portion of an ellipsoid to obtain a closed convex surface, leaving the graph unchanged near the singular set. 
Using the chosen coordinates near the singular set and the usual smooth charts elsewhere, we equip this surface with a smooth structure under which it is diffeomorphic to \(\mathbb S^2\).
In a related example, Burago--Shefel'~\cite[p.~20]{BuragoShefel} claimed that the graph \(z=(x^2+y^2)^{3/2}\) over the unit disk can be completed to a closed convex surface with a smooth intrinsic metric.
The graph fails to be \(C^3\) at the origin, although its induced metric is real analytic there.
For the counterexample in Theorem~\ref{thm:C31}, we likewise construct a convex graph explicitly.
For Theorem \ref{thm:main}, we obtain a local convex graph by solving the Gauss--Codazzi equations in the sense of distributions on a rectangle.
We refer to Appendix \ref{app:forms} for preliminary results on surface theory.

Both constructions are motivated by the same geometric observation.
For a convex embedding $X: \mathbb S^2\to\mathbb R^3$, choose the unit normal $\mathbf n$ such that the second fundamental form $\II$ is nonnegative.
The Gauss formula~\eqref{eq:frame} gives
\[
 \partial_i\partial_j X=\Gamma^k_{ij}\partial_k X+\II_{ij}\mathbf n
 \quad\rightarrow\quad
 \II_{ij}=\partial_i\partial_j X\cdot\mathbf n.
\]
Since the principal curvatures $0\le\kappa_1\le\kappa_2$ are the eigenvalues of $g^{-1}\II$, we obtain
\[
 \begin{aligned}
 X\in C^{1,1} &\quad\rightarrow\quad \II\in L^\infty_{\loc}
               &&\quad\rightarrow\quad \kappa_1,\kappa_2\in L^\infty_{\loc},\\
 X\in C^2     &\quad\rightarrow\quad \II\in C^0
               &&\quad\rightarrow\quad \kappa_1,\kappa_2\in C^0.
 \end{aligned}
\]
As $\kappa_1$ tends to zero, $\kappa_2$ may become unbounded or have a jump while the Gaussian curvature $K_g=\kappa_1\kappa_2$ retains the desired regularity.
In Theorem~\ref{thm:C31}, as we approach the singular point of the graph,
\[
 \kappa_1\rightarrow 0,\qquad
 \kappa_2\rightarrow +\infty,\qquad
 K_g=\kappa_1\kappa_2\rightarrow 0.
\]
The unboundedness of $\kappa_2$ rules out $X\in C^{1,1}$.
In Theorem~\ref{thm:main}, at each interior point of the segment,
\[
 \kappa_1^\pm=0,\qquad
 0<\kappa_2^+<\kappa_2^-<\infty,\qquad
 K_g=0,
\]
where $\kappa_i^\pm$ denote the one-sided limits of $\kappa_i$ as $x\to 0^\pm$ in the coordinates used later,
which rules out $X\in C^2$.

For the counterexample in Theorem~\ref{thm:C31}, we consider the graph of
\[
 f(x,y)=-\bigl(\e^{-2/x^2}+y^2\bigr)\log\bigl(\e^{-2/x^2}+y^2\bigr)+x^2y^2,
\]
where we set $\e^{-2/x^2}=0$ at $x=0$ and use the convention $0\log 0=0$.
For sufficiently small $r>0$, we have $D^2f>0$ in $B_r\setminus\{0\}$.
In Section~\ref{subsec:c31-example}, we show that on $B_r$ the induced metric and Gaussian curvature satisfy, for every $0<\alpha<1$,
\[
 g=\dd x^2+\dd y^2+\dd f\otimes\dd f\in C^{1,\alpha},\qquad
 K_g=\frac{\det D^2f}{(1+|Df|^2)^2}\in C^{1,\alpha},
\]
where $K_g$ is extended by zero at the origin.
By Proposition~\ref{Prop:exists isothermal}, we choose isothermal coordinates $(u,v)=\Phi(x,y)$ in which
\[
 (\Phi^{-1})^*g=\e^{2\lambda}(\dd u^2+\dd v^2),\qquad
 -\Delta\lambda=(K_g\circ\Phi^{-1})\e^{2\lambda}.
\]
By standard Schauder estimates, $\lambda\in C^{3,\alpha}_{\loc}$ and hence
$(\Phi^{-1})^*g\in C^{3,\alpha}_{\loc}$ for every $0<\alpha<1$.
Extending the graph to a closed convex surface and using this isothermal chart near the origin induces a metric $g_0$ on $\mathbb S^2$ with $K_{g_0}\ge0$ and $g_0\in C^{3,\alpha}(\mathbb S^2)$ for every $0<\alpha<1$.
Meanwhile, as $y\to0$, the principal curvatures of the graph satisfy
\[
 \kappa_1(0,y)=\frac{2y^2}{\sqrt{1+4y^2(\log(y^2)+1)^2}}\rightarrow 0,\quad
 \kappa_2(0,y)=\frac{-2\log(y^2)-6}{\bigl(1+4y^2(\log(y^2)+1)^2\bigr)^{3/2}}
 \rightarrow+\infty.
\]
Based on our earlier discussions, the unboundedness of $\kappa_2$ rules out any $C^{1,1}$ isometric immersion of $(\mathbb S^2,g_0)$ into $\R^3$.
In particular, $g_0\notin C^{3,1}$ by the first assertion of Theorem~\ref{thm:C31}.

\begingroup
\setlength{\abovedisplayskip}{6pt plus 1pt minus 1pt}
\setlength{\belowdisplayskip}{6pt plus 1pt minus 1pt}
\setlength{\belowdisplayshortskip}{5pt plus 1pt minus 1pt}
Let $\Omega\subset\R^2$ be a domain and let $g$ be a smooth Riemannian metric on $\Omega$.
Denote by $\nabla$ and $K_g$ the Levi-Civita connection and the Gaussian curvature of $g$, respectively.
For a symmetric bilinear form $\II$ on $\Omega$, the Gauss equation reads
\begin{subequations}\label{eq:Gauss-Codazzi}
\begin{equation}\label{eq:gauss-smooth}
 \det\II=K_g\det g \quad \text{in } \Omega,
\end{equation}
and the Codazzi equations read
\begin{equation}\label{eq:codazzi-smooth}
 \begin{cases}
 (\nabla_{\partial_x}\II)_{xy}=(\nabla_{\partial_y}\II)_{xx} &\text{in } \Omega,\\
 (\nabla_{\partial_x}\II)_{yy}=(\nabla_{\partial_y}\II)_{xy} &\text{in } \Omega.
 \end{cases}
\end{equation}
\end{subequations}
If $\II\in L^\infty_{\loc}(\Omega)$, we understand both equations in the sense of distributions.

Finally, we turn to the local construction for Theorem~\ref{thm:main}.
By the weak fundamental theorem of surface theory proved by Mardare~\cite{Mardare} and a perturbation argument in Section \ref{sec:close},
we reduce the problem to finding a smooth metric $g$ and a bounded symmetric form $\II\ge0$
satisfying \eqref{eq:gauss-smooth}--\eqref{eq:codazzi-smooth} on a rectangle. We set
\[
 \Omega:=(-a/2,a/2)\times(-b-t_0,b+t_0),
 \qquad \Gamma:=\{0\}\times[-b,b],
\]
where $a,b$ and $t_0$ are positive constants which will be determined later.
Let $\Omega_c:=\Omega\cap\{|y|<b\}$ denote the center region and
$\Omega_{\mathrm{cap}}:=\Omega\cap\{|y|>b\}$ the union of the two caps
(Figure~\ref{fig:rectangle-matching}).

To construct $g$, we first prescribe the Gaussian curvature
\[
 K_g= \lambda^2\eta(y)^2x^2  ~~\text{in }\Omega_c,\qquad 
 K_g=\lambda^2[\rho'(|y|-b)]^2  ~~\text{in }\Omega_{\mathrm{cap}},
\]
where $\lambda>0$, $\eta$ is a smooth even cutoff function with
$\mathbf 1_{[-1/100,1/100]}\le \eta\le \mathbf 1_{(-1/20,1/20)}$, and
\[
 \rho(t)=
 \e^{1/t_0-1/t}~~\text{if }t>0,\qquad
 \rho(t) = 0 ~~ \text{if }t\le0 .
\]

\setlength{\intextsep}{6pt plus 1pt minus 1pt}
\setlength{\abovecaptionskip}{6pt}
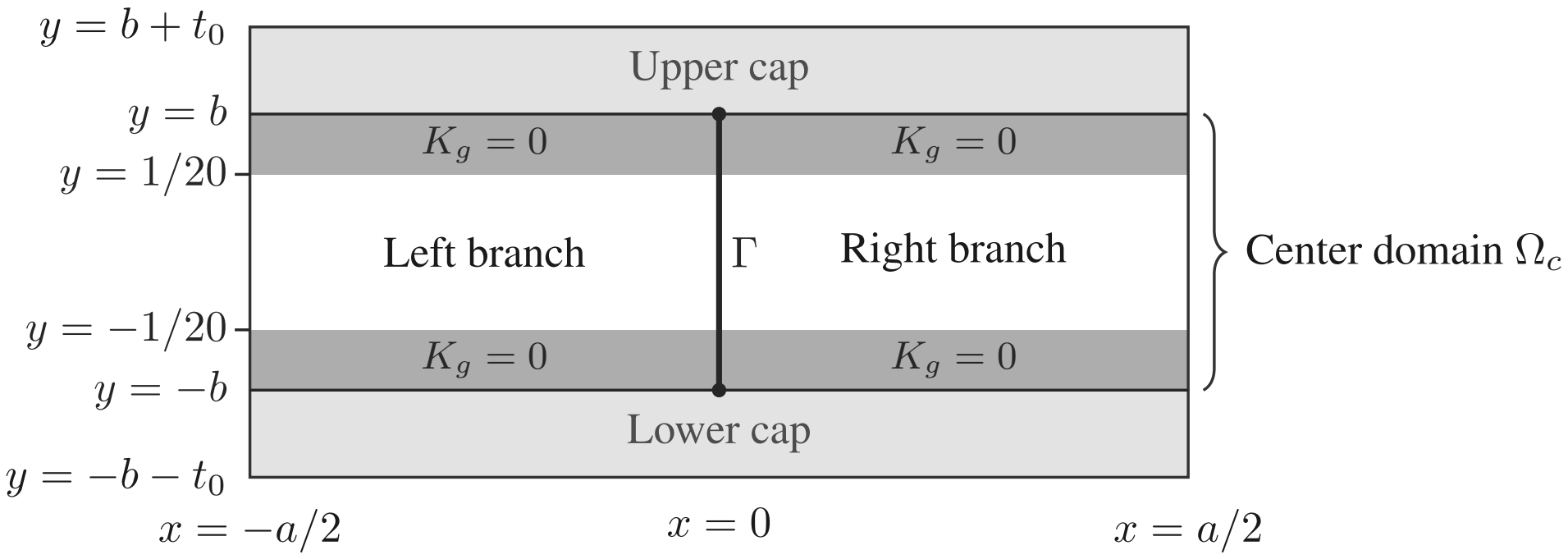
\begin{figure}[H]
\centering
\begin{tikzpicture}[x=1.22cm,y=1.08cm,font=\small,
    draw=black!80,line width=.65pt,every node/.style={text=black!90,inner sep=1.4pt}]
 \colorlet{zerocurvature}{black!85}
 \foreach \sgn in {-1,1}{
   \fill[black!11] (-3.1,{1.03*\sgn}) rectangle (3.1,{1.68*\sgn});
   \fill[black!32] (-3.1,{.58*\sgn}) rectangle (3.1,{1.03*\sgn});
 }
 \draw (-3.1,-1.68) rectangle (3.1,1.68);
 \foreach \yy/\v in {-1.03/{-b},1.03/b}{
   \draw[draw=zerocurvature] (-3.1,\yy)--(3.1,\yy);
   \node[anchor=east,text=zerocurvature] at (-3.2,\yy) {$y=\v$};
   \foreach \xx in {-1.55,1.55}
     \node[font=\footnotesize,text=zerocurvature] at (\xx,{.78*\yy}) {$K_g=0$};
 }
 \foreach \yy/\v in {.58/{1/20},-.58/{-1/20}}{
   \draw[draw=zerocurvature] (-3.2,\yy)--(-3.1,\yy);
   \node[anchor=east,text=zerocurvature] at (-3.2,\yy) {$y=\v$};
 }
 \draw[zerocurvature,line width=1.35pt] (0,-1.03)--(0,1.03);
 \foreach \yy in {-1.03,1.03}
   \fill[zerocurvature] (0,\yy) circle (1.65pt);
 \node[right,text=zerocurvature] at (.03,0) {$\Gamma$};
 \node[text=black!70] at (0,1.355) {Upper cap};
 \node[text=black!70] at (0,-1.355) {Lower cap};
 \node at (-1.55,0) {Left branch};
 \node at (1.55,0) {Right branch};
 \foreach \yy/\v in {1.68/{b+t_0},-1.68/{-b-t_0}}
   \node[anchor=east] at (-3.2,\yy) {$y=\v$};
 \foreach \xx/\v in {-3.1/{-a/2},0/0,3.1/{a/2}}
   \node[anchor=north] at (\xx,-1.86) {$x=\v$};
 \draw[decorate,decoration={brace,amplitude=5pt}]
   (3.2,1.03)--(3.2,-1.03) node[midway,right=8pt] {Center domain $\Omega_c$};
\end{tikzpicture}
\caption{The rectangle $\Omega$ before perturbation.}
\label{fig:rectangle-matching}
\end{figure}
\endgroup
\noindent By Gauss's \emph{Theorema Egregium}, $K_g$ depends only on $g$, but in general we cannot determine the metric via the Gaussian curvature.
However, if we seek $g$ of the following form
\[
 \begin{alignedat}{3}
 &g=\dd x^2+B(x,y)^2\dd y^2, &\qquad &K_g=-\frac{\partial_x^2 B}{B}
       &\qquad &\text{in }\Omega_c,\\
 &g=A(|y|-b)^2\dd x^2+\dd y^2,
       &&K_g=-\frac{A''(|y|-b)}{A(|y|-b)}
       &&\text{in }\Omega_{\mathrm{cap}},
 \end{alignedat}
\]
then the prescribed Gaussian curvature determines $B(\cdot,y)$ and $A$ uniquely through linear
ODEs with initial data $B(0,y)=A(0)=1$ and $\partial_xB(0,y)=A'(0)=0$.
By Lemmas~\ref{lem:ode-B} and~\ref{lem:ode-A}, this yields a smooth metric on $\Omega$ for all sufficiently small $\lambda>0$. 
On $y=\pm b$, we have $g=\dd x^2+\dd y^2$ and $K_g=0$.

We will study \eqref{eq:gauss-smooth}--\eqref{eq:codazzi-smooth} under extra conditions.
First, from our earlier geometric ideas about the principal curvatures, we propose the \emph{jump condition} on $\Omega_c$:
\[
 \begin{gathered}
 \lim_{x\to0^-}\II_{xx}(x,y)>\lim_{x\to0^+}\II_{xx}(x,y),\quad
 \lim_{x\to0}\II_{xy}(x,y)=\lim_{x\to0}\II_{yy}(x,y)=0.
 \end{gathered}
\]
To glue the solutions in $\Omega_c$ and $\Omega_{\mathrm{cap}}$ together, we impose the \emph{matching conditions}
\[
 \lim_{y\uparrow\pm b}\II_{xx}(x,y)=\lim_{y\downarrow\pm b}\II_{xx}(x,y),\qquad
 \lim_{y\uparrow\pm b}\II_{xy}(x,y)=\lim_{y\downarrow\pm b}\II_{xy}(x,y)
\]
for $0<|x|<a/2$.
Using conjugate coordinates, we reduce the Gauss--Codazzi equations to a nonlinear elliptic equation in each region (see Sections~\ref{sec:core-boundary} and~\ref{sec:cap-boundary}).
We finish the proof via the Banach contraction mapping principle in each of the following three steps.

\medskip\noindent\emph{Step~I. The center region.}
For $\lambda=0$, we solve an ordinary differential equation to obtain two profiles $z_1<z_2$ on $(-b,b)$ that yield solutions with the same Dirichlet data.
For small $\lambda>0$, we perturb the first solution to the left of $\Gamma$ and the second to the right to produce the desired jump.
Both linearized equations are degenerate, but the maximum principle fails for the linearization at $z_2$.
We overcome this difficulty by combining heat kernel regularization with a barrier argument to obtain a priori estimates.

\medskip\noindent\emph{Step~II. The caps.}
By symmetry, it suffices to consider the upper cap.
We prescribe the Neumann data from Step I at the interface and auxiliary Dirichlet data on the outer edge.
For $\lambda=0$, the equation is linear and degenerates to infinite order at the interface.
We solve this mixed problem by periodic approximation and variational methods.
For small $\lambda>0$, a change of variables introduces a singular first-order coefficient in the equation for the correction.
By interpreting the new variable as a radial coordinate, we treat the linear operator as a perturbation of the three-dimensional Laplacian.

\medskip\noindent\emph{Step~III. Matching.}
Using the matching conditions, we adjust the Dirichlet data in Step I to agree with the boundary values obtained in Step II.
By taking the caps sufficiently thin and then choosing $\lambda$ sufficiently small, we show that the mapping from the original data to these boundary values is a contraction mapping.

Our methods for treating the degenerate and singular elliptic equations in Steps~I and~II may be of independent interest.

\subsection*{Disclosure of AI use}
We chose the research problems addressed in this paper and proposed the geometric ideas behind both counterexamples.
We used several OpenAI models through ChatGPT and Codex, including GPT-5.6 Sol, GPT-6 Astra, GPT-6.2 Sol, GPT-6.2 Astra and GPT-6.3 Astra.
They provided substantial assistance with calculations, literature searches, the development and review of proofs, and the preparation of the manuscript. 
In addition to $(\mathbf{Q1})$ and $(\mathbf{Q2})$, which we answer in this paper, we also explored the other questions, e.g.,
\begin{description}[itemsep=2pt,parsep=0pt]
\item[$(\mathbf{Q3})$] For a smooth metric $g$ on $\mathbb S^2$ with $K_g\ge 0$, what additional conditions on $K_g$ guarantee a $C^{2,\alpha}$ isometric embedding into $\R^3$, and what is the optimal exponent $\alpha$?
\end{description}
\noindent
We investigated the vanishing order of $K_g$ along geodesics, H\"older or Dini conditions, and the effect of different global extensions of the same local metric.
ChatGPT also suggested many candidate counterexamples to $(\mathbf{Q2})$ in which $K_g$ vanishes at a single point.
We plan to study one of these examples in connection with $(\mathbf{Q3})$ in our future work.

The initial constructions of both counterexamples presented in this paper emerged from discussions with GPT-6 Astra and were subsequently refined with the help of GPT-6.2 Astra.
We substantially revised the proofs suggested by AI for all three parts of the Gauss--Codazzi construction in Section \ref{sec:corecap}.
For the degenerate/singular elliptic equations, AI initially suggested methods from harmonic analysis or weighted energy estimates.
For example, in Section~\ref{sec:core-boundary}, we derived the $C^{1,2/3}$ estimate for the linearized equation by combining heat kernel regularization in the horizontal variable with a barrier argument.
In Section~\ref{sec:cap-boundary}, we proposed using the maximum principle to estimate the boundary traces under tangential dilations.
In Section~\ref{sec:matching-joins}, we simplified the original iterative argument by combining the trace estimates from both regions to show that the matching map is a contraction map.
Besides, with the help of AI, we also developed an alternative approach to Theorem \ref{thm:main} via a Monge--Amp\`ere equation. 
After a partial Legendre transform, the resulting elliptic equations exhibit the same pattern of degeneracy as those in Section \ref{sec:corecap}.
We therefore omit this alternative approach.
We wrote the present paper with the assistance described above and take full responsibility for its contents.

After completing this paper, we learned that Jiang--Shi~\cite{JiangShi} had also obtained a counterexample to $(\mathbf{Q2})$.
In their example, the Gaussian curvature vanishes at a single point and their methods are different from ours.

\section{Preliminaries}\label{sec:prelim}
\subsection{Convex surfaces}\label{sec:convex-tools}

Let \(\Sigma\) be a smooth surface with a Riemannian metric \(g\).
A $C^1$ map $X\colon\Sigma\to\R^3$ is an \emph{immersion} if its differential is injective at every point.
An immersion $X$ is an \emph{embedding} if $X$ is injective and its inverse $X^{-1}\colon X(\Sigma)\to\Sigma$ is continuous.
Let $\delta$ be the Euclidean metric on $\R^3$. 
An immersion $X$ is \emph{isometric} if the pullback metric $X^*\delta$ equals $g$.
A convex body in $\R^3$ is a compact convex set with nonempty interior.
An immersion is locally convex if each point of its domain has a neighborhood whose image lies in the boundary of a convex body.

\begin{lemma}\label{lem:convex-regularity}
Let $\mathcal U\subset\R^2$ be open and let $g$ be a smooth Riemannian
metric on $\mathcal U$ with $K_g>0$. If $X\colon(\mathcal U,g)\to\R^3$
is a locally convex $C^1$ isometric immersion, then
$X\in C^\infty(\mathcal U;\R^3)$.
\end{lemma}
\begin{proof}
Without loss of generality,  we may assume that $X$ embeds $\mathcal U$ onto an open subset $S$ of the boundary of a convex body. Since $g$ is smooth and $K_g>0$,
it follows from Pogorelov's regularity theorem~\cite{Pogorelov} that $S$ is smooth. The Myers--Steenrod theorem~\cite{MyersSteenrod1939}
(see also~\cite[Theorem~5.6.15]{PetersenRG}) then implies that the isometry
$X\colon(\mathcal U,g)\to S$ is smooth.
\end{proof}

Let $B_r$ denote the ball of radius $r$ with center at the origin. For a function $f:E\to\mathbb R$ and a subset $S\subseteq E$, we write
\[
\operatorname{graph}(f|_S):=\{(x,f(x)):x\in S\}.
\]

\begin{lemma}\label{lem:ellipsoidal-completion}
Let $E\subset\R^2$ be an open ellipse and let $S$ be a nonempty compact
subset of $E$. Suppose that $u$ is convex in $E$ and
\[
 u\in C^\infty(E\setminus S),\qquad D^2u>0\quad\text{in }E\setminus S.
\]
Then there exists a convex body $\mathcal K\subset\R^3$ whose boundary
coincides with the graph of $u$ in a neighborhood of
$\operatorname{graph}(u|_S)$. Moreover,
$\partial\mathcal K\setminus\operatorname{graph}(u|_S)$ is smooth and
has positive Gaussian curvature.
\end{lemma}

\begin{proof}
By compactness of $S$, we can choose an open ellipse $E'$ with $S\subset E'\Subset E$.
Without loss of generality, we assume $E'=B_1$.
Since $u$ is convex in $E$, it is continuous there and hence bounded on $\overline B_1$.
Choose $0<r<1$ such that $S\subset B_r$ and fix $0<c<\sqrt{1-r^2}$.
Consider the ellipsoid
\[
 |x|^2+\frac{(z-Mc)^2}{M^2}=1,
\]
where $M>0$ will be chosen below. Its lower and upper sheets are given by
\[
 f_\pm(x)=M\Big(c\pm\sqrt{1-|x|^2}\Big),\qquad x\in\overline B_1.
\]
Fix $r<r_1<\sqrt{1-c^2}<r_2<1$. For sufficiently large $M$,
$f_+>u+2$ on $\overline B_1$ and
\[
 u-f_->1\quad\text{on }\overline B_{r_1},\qquad
 u-f_-<-1\quad\text{on }\overline B_1\setminus B_{r_2}.
\]
Choose a convex function $\theta\in C^\infty(\R)$ such that
$|\theta'(s)|\le1$ and $\theta(s)\le |s|+1$ for all $s\in\R$, and
$\theta(s)=|s|$ for $|s|\ge1$. Set
\[
 \tilde u=\frac12\bigl(u+f_-+\theta(u-f_-)\bigr).
\]
Since $(s,t)\mapsto(s+t+\theta(s-t))/2$ is convex and nondecreasing
in each variable, $\tilde u$ is convex. Moreover,
\[
 \tilde u=u\quad\text{on }\overline B_{r_1},\qquad
 \tilde u=f_-\quad\text{on }\overline B_1\setminus B_{r_2}.
\]
If $|u-f_-|<1$, we have $\tilde u\le u+3/2<f_+$. 
Otherwise, $\tilde u=\max\{u,f_-\}<f_+$ in $B_1$. 
Since $f_+$ is concave, the set
\[
 \mathcal K=\{(x,z):x\in\overline B_1,\ \tilde u(x)\le z\le f_+(x)\}
\]
is a convex body whose boundary coincides with the graph of $u$ in a
neighborhood of $\operatorname{graph}(u|_S)$.
On $B_1\setminus S$,  we have
\[
 2D^2\tilde u=(1+\theta')D^2u+(1-\theta')D^2f_-
       +\theta''D(u-f_-)\otimes D(u-f_-)>0
\]
since $D^2u,D^2f_->0$, $|\theta'|\le1$ and $\theta''\ge0$. Thus the lower
sheet is smooth with positive Gaussian curvature away from
$\operatorname{graph}(u|_S)$. The upper sheet and a neighborhood of
the equator are part of the original ellipsoid, which completes the proof.
\end{proof}

The following result is a consequence of Dmitriev~\cite[Theorem~2]{Dmitriev1982}.
For $C^2$ immersions, see also Ghomi--Xiong~\cite[Proposition~7.1]{GhomiXiong}.

\begin{lemma}\label{lem:closed-convexity}
Let $g$ be a $C^2$ Riemannian metric on $\mathbb S^2$ with $K_g\ge0$.
Every $C^{1,1}$ isometric immersion
\(
 X\colon(\mathbb S^2,g)\rightarrow\R^3
\)
is an embedding onto the boundary of a convex body.
\end{lemma}
\begin{proof}
The surface $(\mathbb S^2,g)$ is complete by compactness.
By the Gauss--Bonnet theorem, $\int_{\mathbb S^2}K_g\,\dd A_g=4\pi$, 
and so there is a point $p \in \mathbb S^2$ with $K_g(p)>0$. 
Since $X$ is an immersion, we may choose a disk $V$ about $p$ on which $X$ is an embedding and $K_g\ge c>0$.
For the nonempty exceptional set in Dmitriev~\cite[Theorem~2]{Dmitriev1982}, take $E=\{p\}$, 
whose one-dimensional Hausdorff measure $\mathcal H^1(E)$ is zero.
Since $X\in C^{1,1}$, we have $X\in C^{1,\alpha}$ for every $2/3<\alpha<1$.
Applying Dmitriev~\cite[Theorem~2]{Dmitriev1982} to $X|_{\mathbb S^2\setminus E}$,
we conclude that its continuous extension $X$ parametrizes a convex surface.
Consequently, $X(\mathbb S^2)$ lies in the boundary of its convex hull
$\mathcal K$. The convex hull is compact and has nonempty interior.
Since $X$ is an immersion, its image $X(\mathbb{S}^2)$ is open and closed in
$\partial \mathcal{K}$, so it is surjective. Since $\mathbb S^2$ is compact,
$X$ is proper and hence a covering map by \cite[Lemma~2(a)]{Ho1975}.
Radial projection from an interior point identifies $\partial\mathcal K$
with $\mathbb S^2$. Since the domain is path connected and the target is
simply connected, $X$ is a homeomorphism~\cite[Theorem~2]{Ho1975}.
\end{proof}

The intrinsic distance between two points on the boundary of a convex body
is the infimum of the Euclidean lengths of rectifiable curves in the boundary
that join them. The following rigidity theorem is due to
Pogorelov~\cite{Pogorelov1951}. See also~\cite[Chapter~III, \S~6, p.~167]{Pogorelov}.

\begin{lemma}\label{lem:convex-rigidity}
Let $\mathcal K_1,\mathcal K_2\subset\R^3$ be convex bodies and let
$\Psi\colon\partial\mathcal K_1\to\partial\mathcal K_2$ be a surjective
isometry for the intrinsic distances. There exists an isometry
$\mathcal R\colon\R^3\to\R^3$ such that
\[
 \Psi=\mathcal R|_{\partial\mathcal K_1}.
\]
\end{lemma}

\subsection{Ordinary differential equations}\label{subsec:ode}

Throughout this paper, we fix an even cutoff function $\eta\in C_c^\infty(\R)$ satisfying
\[
 \mathbf 1_{[-1/100,1/100]}\le \eta\le \mathbf 1_{(-1/20,1/20)}.
\]
For $a>0$ and $b>1$, consider
\begin{equation}\label{eq:ODE}
 \begin{cases}
 z''+2\eta^2z^3=0 & \text{in }(-b,b),\\
 z(-b)=z(b)=a.
 \end{cases}
\end{equation}
A solution $z$ of \eqref{eq:ODE} is \emph{nondegenerate} if $v\equiv0$
is the only solution in $C^2[-b,b]$ of the linearized problem
\begin{equation}
	\label{linep}
	\begin{cases}
		v''+6\eta^2z^2v=0 & \text{in }(-b,b),\\
		v(-b)=v(b)=0.
	\end{cases}
\end{equation}

\begin{lemma}\label{p:profiles}
There are constants $a=a(\eta)>0$ and $b=b(\eta)>1$ such that \eqref{eq:ODE} has two positive, even, and nondegenerate solutions $z_1,z_2\in C^\infty[-b,b]$ with
\[
 z_2(0)=2z_1(0)=2\quad \text{and}\quad  z_1<z_2~~  \text{on }(-b, b).
\]
\end{lemma}

\begin{proof}
    Set $I:=(-1/20,1/20)$. For $j=1,2$, let $z_j$ solve $z_j''+2\eta^2 z_j^3=0$ with initial data $z_j(0)=j$ and $z_j'(0)=0$.
    As long as $z_j>0$ on $[0,y]\subset[0,1]$, we have $z_j''\le0$ and hence $0<z_j\le j$. Integrating twice gives
    \[
        0\le j-z_j(y)=2\int_0^y(y-s)\eta(s)^2 z_j(s)^3\,\dd s
        \le 2j^3\int_0^y(y-s)\eta(s)^2\,\dd s\le \frac{j^3}{10} .
    \]
    Consequently, both solutions extend to $[0,1]$ with $9/10\le z_1\le 1<6/5\le z_2\le 2$ there.
    On $\mathbb R \setminus I$, $z_1$ and $z_2$ are affine functions.
    Set $w:=z_2-z_1$ and $p:=z_1^2+z_1z_2+z_2^2$. Then $w''+2\eta^2 pw=0$.
    Since $p,w>0$ on $[0,1]$ and $\eta\ge\mathbf 1_{[-1/100,1/100]}$, we have $w'(1)=-2\int_0^1\eta^2 pw\,\dd y<0$.
    As $w$ is affine on $[1,\infty)$ with $w(1)>0$, it vanishes at the unique point $b:=1-w(1)/w'(1)>1$ and remains positive on $[0,b)$.
    For any $u\in C^2[-b,b]$ satisfying $u''+2\eta^2 qu=0$, where $q$ is to be determined, we have
    \begin{equation}
    	\label{wid}
    	(w'u-wu')'=2\eta^2(q-p)wu .
    \end{equation}
    Taking $u=z_1$ and $q=z_1^2$, and integrating over $[0,b]$ using $w'(0)=z_1'(0)=w(b)=0$ and $w'(b)=w'(1)$, we obtain
    \[
        w'(1)z_1(b)=-2\int_0^b\eta^2(z_1z_2+z_2^2)wz_1\,\dd y<0 .
    \]
    Since $w'(1)<0$, it follows that $a:=z_1(b)=z_2(b)>0$.
    By uniqueness for the initial value problem, $z_1$ and $z_2$ are even.
    As $z_1$ is affine on $[1,b]$ with $z_1(1),z_1(b)>0$ and $w>0$ on $[0,b)$, we have $0<z_1<z_2$ on $(-b,b)$.

    Finally, fix $j\in\{1,2\}$ and let $v\in C^2[-b,b]$ be a solution to \eqref{linep} with $z=z_j$.
    Applying \eqref{wid} with $u=v$ and $q=3z_j^2$ on $[-b,b]$ shows that
    \[
        \int_I \eta^2(3z_j^2-p)wv\,\dd y=0 .
    \]
    Since $w>0$ and $3z_1^2<p<3z_2^2$ on $I$, the function $v$ vanishes at some $y_0\in I$.
    Integrating by parts and applying the Cauchy--Schwarz inequality, we deduce that
    \[
        \int_{-b}^b |v'|^2\,\dd y
        =6\int_I \eta^2 z_j^2 v^2\,\dd y
        \le 24|I|\,\|v\|_{L^\infty(I)}^2
        \le \frac{6}{25}\int_I |v'|^2\,\dd y,
    \]
    and hence $v\equiv0$.
	This completes the proof.
\end{proof}

\begin{lemma}\label{lem:endpoint-perturbation}
Let $\eta,a,b,z_1,z_2$ be as in Lemma~\ref{p:profiles}.
There exist constants $\delta= \delta(\eta)\in(0,a)$ and $C= C(\eta)>0$ such that for each $j=1,2$ and
each $|\tau|<\delta$, the following problem
\[
 \begin{cases}
 z''+2\eta^2z^3=0 & \text{in }(-b,b),\\
 z(-b)=z(b)=a+\tau
 \end{cases}
\]
has a unique solution $z_{j,\tau}$ in a fixed $C^2[-b,b]$ neighborhood of $z_j$.
Moreover, $z_{j,\tau}$ are smooth, positive, and even, with $z_{1,\tau}<z_{2,\tau}$ on $(-b,b)$ and
\[
 \max_{j=1,2}\|z_{j,\tau}-z_j\|_{C^2[-b,b]}\le C|\tau|.
\]
\end{lemma}

\begin{proof}
    For $(\alpha,\beta)\in\R^2$ near $(j,0)$, let $z(\cdot;\alpha,\beta)$ denote the solution of $z''+2\eta^2 z^3=0$ with initial data $(z(0),z'(0))=(\alpha,\beta)$.
    By \cite[Theorems~2.10 and 6.1]{Teschl}, the map $(\alpha,\beta)\mapsto z(\cdot;\alpha,\beta)\in C^2[-b,b]$ is smooth near $(j,0)$.
    In particular, the map
    \[
    \mathcal F(\alpha,\beta):=\bigl(z(-b;\alpha,\beta),\,z(b;\alpha,\beta)\bigr)
    \]
    is smooth near $(j,0)$, and its differential $D\mathcal F(j,0)$ sends $(v(0),v'(0))$ to $(v(-b),v(b))$ for solutions $v$ of $v''+6\eta^2 z_j^2 v=0$.
    Hence $D\mathcal F(j,0)$ is invertible by Lemma~\ref{p:profiles}.

    By the inverse function theorem, there exist an open neighborhood $U_j\subset\R^2$ of $(j,0)$ and $\delta=\delta(\eta)\in(0,a)$ such that for each $|\tau|<\delta$, the equation $\mathcal F(\alpha,\beta)=(a+\tau,a+\tau)$ has a unique solution $(\alpha_{j,\tau},\beta_{j,\tau})\in U_j$.
    Then $z_{j,\tau}:=z(\cdot;\alpha_{j,\tau},\beta_{j,\tau})\in C^\infty[-b,b]$ satisfies
    \[
    \|z_{j,\tau}-z_j\|_{C^2[-b,b]}\le C(\eta)|\tau| .
    \]
    Choose $r>0$ with $(j-r,j+r)\times(-r,r)\subset U_j$, shrink $\delta>0$ to satisfy $C(\eta)\delta\le r$, and set
    \[
    \mathcal V_j:=\bigl\{z\in C^2[-b,b]:\|z-z_j\|_{C^2[-b,b]}<r\bigr\}.
    \]
    Then $(z(0),z'(0))\in U_j$ for all $z\in\mathcal V_j$, and $z_{j,\tau}$ is the unique solution in $\mathcal V_j$ for $|\tau|<\delta$.
    Since $y\mapsto z_{j,\tau}(-y)$ also lies in $\mathcal V_j$ and solves the same problem, $z_{j,\tau}$ is even.

    Finally, take $\delta\in(0,a)$ small enough that $C(\eta)\delta\le\min_{[-1,1]}z_1$ and $2C(\eta)\delta\le\min_{[-1,1]}(z_2-z_1)$, which ensures $0<z_{1,\tau}<z_{2,\tau}$ on $[-1,1]$ for all $|\tau|<\delta$.
    Since $z_{1,\tau}$ and $z_{2,\tau}$ are even, affine on $[1,b]$, and equal to $a+\tau>0$ at $b$, both are positive on $[-b,b]$ with $z_{1,\tau}<z_{2,\tau}$ on $(-b,b)$.
\end{proof}

We next consider two linear initial value problems depending on a parameter $\lambda\ge0$.

\begin{lemma}\label{lem:ode-B}
Let $\eta \in C_c^{\infty}(\mathbb R)$ be the cutoff function fixed above. 
For any $\lambda\ge0$ and $y \in \mathbb R$, the following problem
\[
 \begin{cases}
 \partial_x^2 B(x,y)+\lambda^2\eta(y)^2x^2B(x,y)=0 & \text{in }\R^2,\\
 B(0,y)=1,\quad \partial_x B(0,y)=0 & 
 \end{cases}
\]
has a unique solution $B\in C^\infty(\R^2)$ which is even in each variable.
Moreover, for each $x_0>0$, there exist constants $\lambda_1=\lambda_1(\eta,x_0)>0$
and $C=C(\eta,x_0)>0$ such that if $0\le\lambda\le\lambda_1$, then 
\[
 \frac12\le B\le1 \quad \text{and}\quad
 |B-1|+|x|\,|\partial_x B|+|\partial_y B|\le C\lambda^2|x|^4 \qquad \text{on }
 [-x_0,x_0]\times\R.
\]
\end{lemma}

For $t_0>0$, define 
\[
 \rho(t):=
 \begin{cases}
 \e^{1/t_0-1/t} & \text{if }t>0,\\
 0 & \text{if }t\le0 .
 \end{cases}
\]
Then $\rho\in C^\infty(\R)$ and $\rho^{(k)}(0)=0$ for all $k\in\mathbb Z_{\geq0}$.

\begin{lemma}\label{lem:ode-A}
For each $\lambda\ge0$, the initial value problem
\[
 \begin{cases}
 A''(t)+\lambda^2\rho'(t)^2 A(t)=0 & \text{in }\R,\\
 A(0)=1,\quad A'(0)=0
 \end{cases}
\]
has a unique solution $A\in C^\infty(\R)$ with $A(t) \equiv 1$ for $t\le0$.
Moreover, there is a constant $C=C(t_0)>0$ such that if $\lambda^2(1+t_0)\le2$,
then 
\[
 \frac 12 \le A\le1 \quad \text{and}\quad |A-1|+t^2|A'|\le C\lambda^2\rho^2
 \qquad \text{on } [0,t_0].
\]
\end{lemma}

\begin{proof}[Proof of Lemmas~\ref{lem:ode-B} and~\ref{lem:ode-A}]
	Both equations take the form $u''+\lambda^2 P'' u=0$ with $u(0)=1$ and $u'(0)=0$, where
    \[
        P_B(x,y):=\frac{\eta(y)^2 x^4}{12},\qquad
        P_A(t):=\frac{1+t}{4}\rho(t)^2,\quad t\ge0.
    \]
    Indeed, it's easy to check that $\partial_x^2 P_B=\eta^2x^2$ and $P_A''=(\rho')^2$, with
    \[
    P_B(0,y)=\partial_x P_B(0,y)=P_A(0)=P_A'(0)=0.
    \] 
    By Teschl~\cite[Theorems~2.11 and 3.9]{Teschl}, both initial value problems have unique global solutions that depend smoothly on the parameters.
    The uniqueness immediately implies that $B$ is even in each variable and that $A\equiv1$ on $(-\infty,0]$.

    Take $\lambda_1:=\sqrt{6}/x_0^2$, and assume $0\le\lambda\le\lambda_1$ in Lemma~\ref{lem:ode-B} and $\lambda^2(1+t_0)\le2$ in Lemma~\ref{lem:ode-A}.
    Since $\rho\le1$ on $[0,t_0]$, we have
    \[
    \lambda^2 P\le1/2\quad \text{on}\;[0,T],
    \]
    where $(u,P,T)$ denotes either $(B(\cdot,y),P_B(\cdot,y),x_0)$ or $(A,P_A,t_0)$.
    As long as $u>0$ on $[0,s]\subset[0,T]$, we have $u''=-\lambda^2 P''u\le0$ and hence $0<u\le1$ there.
    Integrating $0\le -u''\le\lambda^2 P''$ twice over $[0,s]$, we obtain
    \[
    0\le -u'(s)\le\lambda^2 P'(s),\qquad
    0\le 1-u(s)\le\lambda^2 P(s)\le\frac12 .
    \]
    Thus $1/2\le u\le 1$ and both estimates hold throughout $[0,T]$.
    Since $t^2 P_A'(t)=(t^2+2t+2)\rho(t)^2/4$, this proves Lemma~\ref{lem:ode-A} on $[0,t_0]$.
    Likewise, as $\partial_x P_B(x,y)=\eta(y)^2 x^3/3$ and $B$ is even in $x$, we obtain $1/2\le B\le1$ and $|B-1|+|x|\,|\partial_x B|\le C\lambda^2|x|^4$ on $[-x_0,x_0]\times\R$.

    Finally, for $0\le\xi\le x\le x_0$, integrating the equation for \(B\) twice over $[0,\xi]$, we have 
    \[
        1-B(\xi,y)=\lambda^2\eta(y)^2\int_0^\xi(\xi-s)s^2 B(s,y)\,\dd s.
    \]
    Differentiating this identity with respect to $y$ and setting $M(x,y):=\max\limits_{0\le s\le x}|\partial_y B(s,y)|$, we obtain
    \[
        |\partial_y B(\xi,y)|
        \le \frac{\|(\eta^2)'\|_\infty}{12}\lambda^2\xi^4
            +\frac{\lambda^2\xi^4}{12}M(x,y)
        \le \frac{\|(\eta^2)'\|_\infty}{12}\lambda^2 x^4+\frac12 M(x,y) .
    \]
    Taking the maximum over $\xi\in[0,x]$, we have $ M(x,y)\le\|(\eta^2)'\|_\infty\lambda^2 x^4/6$. 
	Since $B$ is even in $x$, we complete the proof.
\end{proof}

\section{The \texorpdfstring{$C^{3,1}$}{C3,1} threshold for the metric}\label{sec:C31}
In this section, we prove Theorem~\ref{thm:C31} and Corollary~\ref{cor:mean-curvature-blowup}. 
Throughout this section, we write
\[
  C^{k,1-}(\Omega) := \bigcap_{0<\alpha < 1} C^{k,\alpha}(\Omega), \qquad k \in \mathbb N.
\]

\subsection{Existence of \texorpdfstring{$C^{1,1}$}{C1,1} isometric embeddings}

  \begin{lemma}\label{Lem:C31_gj_converge}
    For every $g\in C^{3,1}(\mathbb{S}^2)$ with $K_g \ge 0$, there exist smooth metrics $\{g^j\}_{j=1}^\infty$ on $\mathbb{S}^2$ with $K_{g^j}>0$ such that
  \begin{equation}\label{eq:approx-bounds}
   g^j\rightarrow g\quad\text{in }C^3(\mathbb{S}^2),\qquad
   \sup_{j\ge1}\lVert g^j\rVert_{C^4(\mathbb{S}^2)}<\infty.
  \end{equation}
  \end{lemma}

  \begin{proof}
  Following Guan--Li~\cite{GuanLi}, we consider $g_t = \e^{2tw} g$ for $t>0$, where $w \in C^{4,\alpha}(\mathbb S^2)$, $0<\alpha<1$ satisfies
  \begin{equation*}
    -\Delta_g w = 1 \quad \text{on } \{ x \in \mathbb{S}^2 : K_g(x) = 0 \}.
  \end{equation*}
  By the Gauss--Bonnet theorem, we have $\int_{\mathbb{S}^2}K_g\,\dd A_g=4\pi>0$. 
  To construct $w$, we choose $\psi \in C_c^\infty (\{K_g > 0\})$ with $\int_{\mathbb{S}^2} (1-\psi)\,\dd A_g = 0$.
  By the Lax--Milgram theorem and standard Schauder estimates, $-\Delta_g w = 1 - \psi$ admits a solution $w \in C^{4,\alpha}(\mathbb{S}^2)$ for every $0<\alpha<1$.
  Using 
  \begin{equation*}
    K_{g_t} = \e^{-2tw} ( -t \Delta_g w + K_g ),
  \end{equation*}
  we see that $K_{g_t} > 0$ on $\mathbb{S}^2$ for all sufficiently small $t>0$.
  Moreover, $\lVert g_t\rVert_{C^{3,1}(\mathbb{S}^2)} \le C_0$ uniformly for small $t>0$, and $g_t \to g$ in $C^3(\mathbb{S}^2)$ as $t \downarrow 0$.
  Taking $t_j\downarrow0$ and mollifying $g_{t_j}$ at sufficiently small scales on $\mathbb{S}^2$, we obtain smooth metrics $\{g^j\}_{j=1}^\infty$ with $K_{g^j}>0$ satisfying~\eqref{eq:approx-bounds}.
\end{proof}

\begin{proof}[Proof of the first assertion of Theorem~\ref{thm:C31}]
Let $\{g^j\}_{j=1}^\infty$ be the smooth metrics with $K_{g^j}>0$ given by Lemma~\ref{Lem:C31_gj_converge}.
By Nirenberg~\cite{Nirenberg1953}, each $(\mathbb S^2,g^j)$ admits a convex $C^2$ isometric embedding $X^j\colon\mathbb S^2\to\R^3$.
Using estimates of Guan--Li~\cite{GuanLi}, up to translation, we have $\lVert X^j\rVert_{C^2(\mathbb{S}^2)} \le C$ for some constant $C$ independent of $j$. By the Arzel\`a--Ascoli theorem, after passing to a subsequence, $X^j \to X$ in $C^1(\mathbb{S}^2)$ for some $X \in C^{1,1}(\mathbb{S}^2;\mathbb{R}^3)$, and $X$ satisfies
  \begin{equation*}
    \dd X \cdot \dd X = g > 0.
  \end{equation*}
  Thus $X$ is a $C^{1,1}$ isometric immersion. By
  Lemma~\ref{lem:closed-convexity}, $X$ is an embedding onto the boundary
  of a convex body. This proves the first assertion of Theorem~\ref{thm:C31}.
\end{proof}

\subsection{A counterexample in \texorpdfstring{$C^{3,1-}$}{C3,1-}}\label{subsec:c31-example}
For the graph constructed below, the key step is to pass from $K_g\in C^{1,\alpha}$ to $g\in C^{3,\alpha}$ in isothermal coordinates.

\begin{proposition}\label{Prop:exists isothermal}
Let $g=E\,\dd x^2+2F\,\dd x\,\dd y+G\,\dd y^2$ be a $C^{1,\alpha}$
Riemannian metric on $B_1\subset\R^2$, where $0<\alpha<1$.
For some $r>0$ there are orientation-preserving isothermal coordinates
$\Phi=(u,v)\in C^{2,\alpha}(\overline{B_r};\R^2)$ with $\Phi(0)=0$.
The map $\Phi$ is bi-Lipschitz on $B_r$ and
\[
 (\Phi^{-1})^*g=\e^{2\lambda}(\dd u^2+\dd v^2),
 \qquad \lambda\in C^{1,\alpha}(\Phi(B_r)).
\]
If $g$ is smooth on $B_1\setminus\{0\}$ and its Gaussian curvature extends
to a function $K_g\in C^{1,\alpha}(B_1)$, then $\Phi$ and $\Phi^{-1}$
are smooth away from the origin and $\lambda\in C^{3,\alpha}_{\loc}(\Phi(B_r))$.
\end{proposition}
\begin{proof}
  By Lemma~\ref{Lem-Cauchy-Riemann-Beltrami}, we seek a $C^2$ solution $(u,v)$ of the Beltrami equations~\eqref{eqn:Beltrami}.
  The identity $\partial_{xy}v=\partial_{yx}v$ gives
  \begin{equation*}
    \partial_x\left(\frac{G\partial_x u-F\partial_y u}{\sqrt{EG-F^2}}\right)
    +\partial_y\left(\frac{E\partial_y u-F\partial_x u}{\sqrt{EG-F^2}}\right)
    =0\quad\text{in }B_r.
  \end{equation*}
  This is an elliptic equation of divergence form. Consider $u_r$ satisfying the above PDE with the boundary value $u_r(x,y) = x$ on $\partial B_r$. It is standard to apply Schauder theory to get a $C^{2,\alpha}$ solution $u_r$. Then we may recover $v_r$ by
  \begin{equation*}
    v_r(x,y)=\int_{(0,0)}^{(x,y)}
    \left(\frac{F\partial_x u_r-E\partial_y u_r}{\sqrt{EG-F^2}}\,\dd x
    +\frac{G\partial_x u_r-F\partial_y u_r}{\sqrt{EG-F^2}}\,\dd y\right)
  \end{equation*}
  for $(x,y)\in B_r$. Since the integrand is a closed one-form and $B_r$ is simply connected, the integral is independent of the path in $B_r$.

  Set $\Phi(x,y)=(u_r(x,y)-u_r(0,0),v_r(x,y))$, so that $\Phi(0,0)=(0,0)$.
  By the inverse function theorem, it suffices for local invertibility to show that $\det D\Phi(0,0)\ne0$. Let
  \begin{equation*}
    A = \frac{1}{\sqrt{EG-F^2}} \begin{pmatrix}
      G & -F \\ -F & E
  \end{pmatrix} \in C^{1,\alpha}(\overline{B_r}).
  \end{equation*}
  By choosing the initial linear coordinates to be orthonormal at the origin, we may assume $A(0,0)=I$. Then $\det(D\Phi)(0) = |Du_r(0)|^2$, and $u_r$ is the solution to
  \begin{equation*}
    \begin{cases}
      \operatorname{div} (A\nabla u_r) =0 \quad \text{in } B_r, \\
      u_r = x \quad \text{on } \partial B_r.
    \end{cases}
  \end{equation*}
  After rescaling, for $0<r<1$, set $\tilde{u}_r(x,y) = r^{-1}u_r(rx,ry)$, $A_r(x,y) = A(rx,ry)$. Then $\tilde{u}_r$ satisfies
  \begin{equation*}
  \begin{cases}
      \operatorname{div} (A_r\nabla \tilde{u}_r) =0 \quad \text{in } B_1, \\
      \tilde{u}_r = x \quad \text{on } \partial B_1.
    \end{cases}
  \end{equation*}
  As $r\to0^+$, $A_r\to I$ in $C^{1,\alpha}(\overline{B_1})$. By Schauder estimates, $\tilde u_r\to \tilde u_0\equiv x$ in $C^{2,\alpha}(\overline{B_1})$. In particular,
  \begin{equation*}
    |Du_r(0,0)| = |D\tilde{u}_r(0,0)| \to 1 \quad \text{as }r\to 0^+.
  \end{equation*}
  Thus $\det D\Phi(0)>0$ for sufficiently small $r$. On a smaller disk, still denoted by $B_r$,
  $D\Phi$ is uniformly close to $D\Phi(0)$, so $\Phi$ is an orientation-preserving bi-Lipschitz diffeomorphism onto its image.

  Let $\tilde B_r=\Phi(B_r)$. Then $\Phi^{-1}\in C^{2,\alpha}(\tilde B_r;B_r)$ and
  $\lambda\in C^{1,\alpha}(\tilde B_r)$ by \eqref{eqn:isothermal-lambda}.
  Under the additional hypotheses, interior elliptic regularity gives smoothness of $\Phi$ and $\Phi^{-1}$ away from the origin.
  Thus $K_g\circ\Phi^{-1}\in C^{1,\alpha}(\tilde B_r)$ and
  \begin{equation}\label{eqn:isothermal-Gauss}
    -\Delta\lambda=(K_g\circ\Phi^{-1})\e^{2\lambda}\quad\text{in }\tilde B_r\setminus\{0\}.
  \end{equation}
  Integrating by parts outside $B_\delta$ gives a boundary term of order $O(\delta)$ since $D\lambda$ is bounded.
  Thus~\eqref{eqn:isothermal-Gauss} holds in distributions on $\tilde B_r$.
  Interior Schauder estimates give $\lambda\in C^{3,\alpha}_{\loc}(\tilde B_r)$.
  If the hypotheses hold for every $0<\alpha<1$, we fix the chart constructed with $\alpha=1/2$.
  Interior Schauder estimates for the same $u_r$ and the formula for $v_r$ give the asserted regularity for every such $\alpha$ on a common smaller disk.
\end{proof}

We now combine Proposition~\ref{Prop:exists isothermal} with an explicit singular convex graph to construct the metric $g_0$ on $\mathbb S^2$.

\begin{proof}[Proof of the second assertion of Theorem~\ref{thm:C31}]
  We first introduce the functions defined on $B_1(0) \subset \mathbb{R}^2$:
\begin{equation*}
\begin{aligned}
  h(x)&=\begin{cases}\e^{-1/x^2},&x\ne0,\\0,&x=0,\end{cases} \qquad s(x,y) = h(x)^2 + y^2,
  \\
  f(x,y)&=\begin{cases}
    - s(x,y)\log(s(x,y))+x^2y^2,&(x,y)\ne(0,0),\\[2pt]
    0,&(x,y)=(0,0).
  \end{cases}
\end{aligned}
\end{equation*}
Then $f \in C^\infty(B_1\setminus \{0\})$. Notice that for $(x,y) \neq (0,0)$,
\begin{equation*}
  \begin{aligned}
    \partial_x f&=-(\log s+1)\partial_x s+2xy^2,\qquad
    \partial_y f=-(\log s+1)\partial_y s+2x^2y,\\
    D^2f&=-(\log s+1)D^2s-\frac{Ds\otimes Ds}{s}
    +\begin{pmatrix}
      2y^2 & 4xy\\
      4xy & 2x^2
    \end{pmatrix}.
  \end{aligned}
\end{equation*}
Then $\partial_x f,\partial_y f,\partial_{xx}f,\partial_{xy}f\to0$ as $(x,y)\to(0,0)$, while
$\partial_{yy}f=-2(\log s+1)-4y^2/s+2x^2\to+\infty$ since $y^2\le s$.
Hence $f\in C^1(B_1)\setminus C^{1,1}(B_1)$ and $Df(0,0)=0$.

Fix $p>2$ and choose $0<\varepsilon<1/(2p)$. Since $|Ds|^2\le Cs$ and $s\ge y^2$,
\begin{equation*}
  |D^2f(x,y)|\le C(1+|\log s|)\le C_\varepsilon s^{-\varepsilon}
  \le C_\varepsilon |y|^{-2\varepsilon}\qquad (y\ne0).
\end{equation*}
Thus $D^2f\in L^p(B_1)$ since $2p\varepsilon<1$. Integrating by parts on
$B_1\setminus\overline{B_\rho}$ and letting $\rho\downarrow0$, we see that
these are also the weak second derivatives of $f$, as $Df$ is bounded.
Hence $f\in W^{2,p}(B_1)$, and the Sobolev embedding gives
$f\in C^{1,1-2/p}(B_1)$. Since $p>2$ is arbitrary, $f\in C^{1,1-}(B_1)$.

We next verify that $D^2f>0$ on a punctured disk. Set $L=-\log s-1$.
Then
\begin{align*}
 (a,b)D^2f(x,y)(a,b)^{\T}
 &=\bigl((h^2)''a^2+2b^2\bigr)L-\frac{(a\partial_x s+b\partial_y s)^2}{s}
   +2(ay+2bx)^2-6b^2x^2\\
 &\ge (h^2)''(L-2)a^2+\bigl(2(L-2)-6x^2\bigr)b^2+2(ay+2bx)^2.
\end{align*}
As $(x,y) \to 0$, $L\to +\infty$. Hence there exists $r>0$ sufficiently small such that $D^2f>0$ in
$B_r\setminus\{0\}$, and thus $f$ is convex on $B_r$.

The induced metric and Gaussian curvature of the graph of $f$ are given by
\begin{equation*}
  g=\dd x^2+\dd y^2+\dd f\otimes\dd f,\qquad
  K_g(x,y)=\begin{cases}
    \dfrac{\det D^2f}{(1+|Df|^2)^2},&(x,y)\ne(0,0),\\[6pt]
    0,&(x,y)=(0,0).
  \end{cases}
\end{equation*}
  We claim that $g \in C^{1,1-}(B_r) \cap C^\infty(B_r \setminus \{0\})$ and
  $K_g \in C^{1,1-}(B_r) \cap C^\infty(B_r \setminus \{0\})$.
  For every $\varepsilon\in(0,1)$, as $(x,y)\to(0,0)$ we have
  \begin{equation*}
  \begin{aligned}
    s^\varepsilon\bigl(|Df|\,|D^3f|+|D^2f|^2\bigr)&\to0,\\
    s^\varepsilon\bigl(|\partial_{xx}f|\,|D^2(\partial_{yy}f)|
      +|\partial_{yy}f|\,|D^2(\partial_{xx}f)|\bigr)&\to0,\\
    s^\varepsilon|D(\partial_{xx}f)|\,|D(\partial_{yy}f)|&\to0,\\
    s^\varepsilon\bigl(|\partial_{xy}f|\,|D^2(\partial_{xy}f)|
      +|D(\partial_{xy}f)|^2\bigr)&\to0.
  \end{aligned}
  \end{equation*}
  Indeed, $(h^2)^{(i)}(x)=O_\varepsilon(s^{1-\varepsilon})$ for $1\le i\le4$, so differentiating $f$ gives
  $|\partial_x^i\partial_y^j f|\le C_\varepsilon s^{1-j/2-\varepsilon}$ for $1\le i+j\le4$ and every $\varepsilon>0$.
  This yields the four limits and boundedness of $Dg$ and $DK_g$ near the origin.
  As for $f$, choosing $\varepsilon<1/(2p)$ gives $g,K_g\in W^{2,p}(B_r)$ for every finite $p>2$, and Sobolev embedding gives the claim.
  Since $D^2f>0$ on $B_r\setminus\{0\}$, we have $K_g>0$ there.
  By Proposition~\ref{Prop:exists isothermal}, after decreasing $r$ we have isothermal coordinates $(u,v)=\Phi(x,y)$ in which $g\in C^{3,1-}(\Phi(B_r))$.

  Shrinking $r$ so that the convexity and regularity above hold on $B_{2r}$, we apply Lemma~\ref{lem:ellipsoidal-completion} with $E=B_{2r}$ and $S=\overline{B_r}$. This gives a convex body $\mathcal K$ such that the graph $\{ (x,f(x)): |x|\le r \}$ is a part of $\partial \mathcal{K}$. Equip $\partial \mathcal{K}$ with a smooth structure using the chart $(x,f(x))\mapsto\Phi(x)$ near the origin and the ordinary smooth surface charts elsewhere. Since $\partial\mathcal K$ is homeomorphic to $\mathbb S^2$, the classification of compact smooth surfaces~\cite[Chapter~9, Theorem~3.5]{Hirsch} gives a $C^\infty$ diffeomorphism $\Psi\colon\mathbb S^2\to\partial\mathcal K$.
  
  Viewing $\Psi$ as a map into $\R^3$, set $g_0:=\Psi^*\delta$ and $p_0:=\Psi^{-1}(0,0,0)$.
On $\mathbb S^2\setminus\{p_0\}$, $g_0$ is smooth with $K_{g_0}>0$, whereas in the isothermal chart near $p_0$, $g_0$ and $K_{g_0}$ are given by $(\Phi^{-1})^*g$ and $K_g\circ\Phi^{-1}$.
Consequently,
\[
    g_0\in C^{3,1-}(\mathbb S^2),\qquad
    K_{g_0}\in C^{1,1-}(\mathbb S^2),\qquad
    K_{g_0}\ge0,\qquad
    K_{g_0}(p_0)=0 .
\]
On the graph of $f$, the larger principal curvature is bounded below by the normal curvature in the $y$-direction. Since $Df\to0$ and $\partial_{yy}f\to+\infty$, we obtain
\[
  \kappa_2(x,y)\ge\frac{\II_{yy}}{g_{yy}}
  =\frac{\partial_{yy}f}{\sqrt{1+|Df|^2}\,\bigl(1+(\partial_y f)^2\bigr)}
  \longrightarrow+\infty\qquad\text{as }(x,y)\to(0,0).
\]
Suppose that $X\colon(\mathbb S^2,g_0)\to\R^3$ is a $C^{1,1}$ isometric immersion.
By Lemma~\ref{lem:closed-convexity}, $X$ is a convex embedding.
Since $X^*\delta=\Psi^*\delta=g_0$, the map $\Psi\circ X^{-1}$ preserves intrinsic distances.
Using Lemma~\ref{lem:convex-rigidity}, we have $\Psi=\mathcal R\circ X$ for some Euclidean isometry $\mathcal R$.
Thus $\Psi\in C^{1,1}(\mathbb S^2;\R^3)$, and the Gauss formula~\eqref{eq:frame} implies that $\kappa_2$ is essentially bounded near $p_0$, a contradiction.
In particular, $g_0\notin C^{3,1}(\mathbb S^2)$ by the first assertion of Theorem~\ref{thm:C31}.
\end{proof}

Finally, we prove Corollary~\ref{cor:mean-curvature-blowup} by approximating the metric $g_0$ constructed above with smooth metrics of positive Gaussian curvature.

\begin{proof}[Proof of Corollary~\ref{cor:mean-curvature-blowup}]
Since $g_0\in C^{3,\beta}(\mathbb S^2)$ for every $\beta\in(0,1)$, the function $w$ constructed as in the proof of Lemma~\ref{Lem:C31_gj_converge} belongs to $C^{4,\beta}(\mathbb S^2)$ for every such $\beta$ by Schauder estimates. Proceeding similarly, we take $t_j\downarrow0$ and mollify $\e^{2t_jw}g_0$ to obtain smooth metrics $\{g_j\}_{j=1}^\infty$ on $\mathbb S^2$ satisfying
\[
    K_{g_j}>0,\qquad
    g_j\rightarrow g_0\quad\text{in }C^3(\mathbb S^2),\qquad
    \sup_{j\ge1}\|g_j\|_{C^{3,\beta}(\mathbb S^2)}<\infty\quad\forall\,\beta\in(0,1).
\]
For any $\alpha\in(0,1)$, choosing $\beta\in(\alpha,1)$ and interpolating between $C^3(\mathbb S^2)$ and $C^{3,\beta}(\mathbb S^2)$, we obtain $g_j\to g_0$ in $C^{3,\alpha}(\mathbb S^2)$.

By Nirenberg~\cite{Nirenberg1953} and Lemma~\ref{lem:convex-regularity}, each $(\mathbb S^2,g_j)$ admits a smooth convex isometric embedding $X_j\colon\mathbb S^2\to\R^3$.
If $\|H_j\|_{L^\infty(\mathbb S^2)}$ does not tend to infinity, then it remains bounded along a subsequence, still indexed by $j$.
By convexity, the principal curvatures of $X_j(\mathbb S^2)$ are uniformly bounded.
Together with $X_j^*\delta=g_j$ and $g_j\to g_0$ in $C^3(\mathbb S^2)$, this implies
\[
    \sup_j\bigl(\|DX_j\|_{L^\infty(\mathbb S^2)}+\|\II_j\|_{L^\infty(\mathbb S^2)}\bigr)<\infty .
\]
Since the Christoffel symbols of $g_j$ are also uniformly bounded, the Gauss formula~\eqref{eq:frame} shows that $\sup_j\|X_j\|_{C^2(\mathbb S^2;\R^3)}<\infty$ after translations in $\R^3$.
By the Arzel\`a--Ascoli theorem, there exist a subsequence $\{X_{j_k}\}$ and a map $X\in C^{1,1}(\mathbb S^2;\R^3)$ such that
\[
    X_{j_k}\rightarrow X\quad\text{in }C^1(\mathbb S^2;\R^3),\qquad
    X^*\delta=g_0 .
\]
Hence $X$ is a $C^{1,1}$ isometric immersion of $(\mathbb S^2,g_0)$ into $\R^3$, contradicting Theorem~\ref{thm:C31}.
\end{proof}

\section{The Gauss--Codazzi Equations on a Rectangle}\label{sec:corecap}

Throughout this section, let $\eta,a,b,z_1,z_2$ be as in Lemma~\ref{p:profiles}. 
For $t_0>0$, set
\begin{equation}\label{eq:rectangle-domain}
 \Omega=(-a/2,a/2)\times(-b-t_0,b+t_0),\qquad \Gamma=\{0\}\times[-b,b].
\end{equation}
For sufficiently small $\lambda>0$, define a smooth metric $g$ on $\Omega$ by
\begin{equation}\label{eq:rectangle-metric}
 g=
 \begin{cases}
 \dd x^2+B(x,y)^2\dd y^2 & \text{if }|y|\le b,\\
 A(|y|-b)^2\dd x^2+\dd y^2 & \text{if }b<|y|<b+t_0,
 \end{cases}
\end{equation}
where $B$ and $A$ are given in Lemma~\ref{lem:ode-B} and Lemma~\ref{lem:ode-A}, respectively.
As a result, the corresponding Gaussian curvature is
\begin{equation}\label{eq:rectangle-curvature}
 K_g=
 \begin{cases}
 \lambda^2\eta(y)^2x^2 & \text{if }|y|\le b,\\[2pt]
 \lambda^2[\rho'(|y|-b)]^2 & \text{if }b<|y|<b+t_0 .
 \end{cases}
\end{equation}

\begin{proposition}\label{p:gluing}
Let $\Omega$ be given by \eqref{eq:rectangle-domain} and $g$ by \eqref{eq:rectangle-metric}. 
There is $t_*=t_*(\eta)>0$ such that for each $0<t_0<t_*$, there exist constants
$\lambda_0=\lambda_0(\eta,t_0)>0$ and $C=C(\eta,t_0)>0$ with the following property. 
For any $0<\lambda<\lambda_0$, there exists a
symmetric form $\II\in L^\infty(\Omega)$ with 
$$\II\ge0 \quad \text{ a.e. on } \Omega \qquad \text{and} \qquad \|\II\|_{L^\infty(\Omega)}\le C\lambda,$$
which satisfies the Gauss equation \eqref{eq:gauss-smooth} 
and the Codazzi equations \eqref{eq:codazzi-smooth} in the distributional sense.
Moreover, it holds uniformly for $|y|\le b$ that
\begin{equation}\label{eq:gluing-axis-limit}
 \lim_{x\to0^-}\II(x,y)=\frac{\lambda}{\widehat z_1(y)}\,\dd x^2,
 \qquad
 \lim_{x\to0^+}\II(x,y)=\frac{\lambda}{\widehat z_2(y)}\,\dd x^2,
\end{equation}
where $\widehat z_j=z_{j,\tau}$, $j=1,2$, are the profiles in Lemma~\ref{lem:endpoint-perturbation}
for some $\tau=\tau(t_0,\lambda)$ with $|\tau|<\delta$.
\end{proposition}

The two limits in \eqref{eq:gluing-axis-limit} differ in the interior
of $\Gamma$ and agree at its endpoints. To construct $\II$, we use
conjugate coordinates $x=U(\xi,y)$. In Section~\ref{sec:core-boundary}
we prescribe $U$ at $y=\pm b$ and compute $\partial_y U$ from the
solution in the center region. In Section~\ref{sec:cap-boundary} we
prescribe these derivatives on the caps and recover the values of $U$
at the same interfaces. Section~\ref{sec:matching-joins} determines the
boundary data for which the two values agree at each interface.

\subsection{The center region}\label{sec:core-boundary}

On $\Omega_c$, we write the second fundamental form $\II$ as
\begin{equation}\label{eq:second-form-normalization}
 \II=\lambda\bigl(L\,\dd x^2+2M\,\dd x\,\dd y+N\,\dd y^2\bigr).
\end{equation}
The Gauss equation \eqref{eq:gauss-smooth} becomes
\begin{subequations}\label{eq:core-strip-gc}
\begin{equation}\label{eq:core-strip-gauss}
 LN-M^2=B^2\eta(y)^2 x^2 \quad \text{a.e. in }\Omega_c,
\end{equation}
and the Codazzi equations \eqref{eq:codazzi-smooth} become
\begin{equation}\label{eq:core-strip-codazzi}
 \begin{cases}
 \partial_y L-\partial_x M=\dfrac{\partial_x B}{B}M & \text{in }\mathscr{D}'(\Omega_c),\\[5pt]
 \partial_y\left(\dfrac{M}{B}\right)-\partial_x\left(\dfrac{N}{B}\right)=-L\,\partial_x B & \text{in }\mathscr{D}'(\Omega_c).
 \end{cases}
\end{equation}
\end{subequations}
The jump condition of solutions to
\eqref{eq:core-strip-gauss} and \eqref{eq:core-strip-codazzi} is
\[
 \begin{gathered}
 \lim_{x\to0^-}L(x,y)>\lim_{x\to0^+}L(x,y),\quad
 \lim_{x\to0}M(x,y)=\lim_{x\to0}N(x,y)=0
 \qquad\text{for }|y|<b .
 \end{gathered}
\]

We seek a map $\Phi(\xi,y)=(U(\xi,y),y)$ on $\R\times[-b,b]$,
where $U$ is locally Lipschitz, $U(0,y)=0$, and $\partial_\xi U\ge a/2$ almost everywhere.\footnote{%
Unless otherwise indicated, we evaluate functions of the original variables
$(x,y)$ and their partial derivatives at $\Phi(\xi,y)$. 
For example, $\partial_y B$ means $(\partial_y B)\circ\Phi$,
which in general differs from $\partial_y(B\circ\Phi)$.
The latter is given by the chain rule as $\partial_y(B\circ\Phi)=\partial_x B\,\partial_y U+\partial_y B$.}
We say that $(\xi,y)$ are \emph{conjugate coordinates} if the mixed coefficient of $\Phi^*\II$ vanishes, i.e.,
\begin{equation}\label{eq:core-conjugacy}
 0=(\Phi^*\II)_{\xi y}
   =\lambda\,\partial_\xi U\bigl(L\,\partial_y U+M\bigr)
   \quad\text{a.e. in }\Phi^{-1}(\Omega_c).
\end{equation}
For $\lambda>0$ and $L>0$, it follows that
$\partial_y U=-M/L$. Consequently,
\begin{equation}\label{eq:core-pullback-forms}
 \begin{aligned}
 \Phi^*g
 &= (\partial_\xi U)^2\,\dd\xi^2
     +2(\partial_\xi U)(\partial_y U)\,\dd\xi\,\dd y
     +\big((\partial_y U)^2+B^2\big)\,\dd y^2,\\
 \Phi^*\II
 &=\lambda L(\partial_\xi U)^2\,\dd\xi^2
     +\lambda(N+M\,\partial_y U)\,\dd y^2 .
 \end{aligned}
\end{equation}
By \eqref{eq:core-conjugacy}, the Gauss equation \eqref{eq:core-strip-gauss} becomes
\begin{equation}\label{eq:core-conjugate-gauss}
 L(N+M\,\partial_y U)=B^2\eta(y)^2 U^2
 \quad\text{a.e. in }\Phi^{-1}(\Omega_c).
\end{equation}
Applying \eqref{eq:codazzi-one-form-change} to the Codazzi equations \eqref{eq:core-strip-codazzi} and using \eqref{eq:core-conjugacy} and \eqref{eq:core-conjugate-gauss}, we obtain
\begin{equation}\label{eq:Codazzi_conjugate}
 \begin{cases}
 \partial_y(L\,\partial_\xi U)
     =-\dfrac{\partial_x B}{B}L\,\partial_\xi U\,\partial_y U
     & \text{in }\mathscr{D}'(\Phi^{-1}(\Omega_c)),\\[6pt]
 \partial_y\left(\dfrac{L\,\partial_\xi U}{B}\,\partial_y U\right)
     +\partial_\xi\left(\dfrac{B\eta(y)^2U^2}{L}\right)
     =L\,\partial_\xi U\,\partial_x B
     & \text{in }\mathscr{D}'(\Phi^{-1}(\Omega_c)).
 \end{cases}
\end{equation}
For $\lambda>0$, we define $R$ in conjugate coordinates and prescribe its value at $y=b$ by
\[
 R(\xi,y):=\frac{(\Phi^*\II)_{\xi\xi}}{\lambda\sqrt{\det(\Phi^*g)}}
          =\frac{L\,\partial_\xi U}{B},\qquad R(\xi,b):=1.
\]
Thus \eqref{eq:Codazzi_conjugate} becomes
\begin{equation}\label{eq:Codazzi_conjugate_rewritten}
 \begin{cases}
 \partial_y R
     =-\dfrac{R}{B}\bigl(\partial_y B+2(\partial_x B)\partial_y U\bigr)
     & \text{in }\mathscr{D}'(\Phi^{-1}(\Omega_c)),\\[6pt]
 \partial_y(R\,\partial_y U)
     +\partial_\xi\left(\dfrac{\eta(y)^2U^2}{R}\,\partial_\xi U\right)
     =RB\,\partial_x B
     & \text{in }\mathscr{D}'(\Phi^{-1}(\Omega_c)).
 \end{cases}
\end{equation}
By the first equation of \eqref{eq:Codazzi_conjugate_rewritten} and the chain rule for $B\circ\Phi$, we obtain
\[
 \partial_y\bigl(R(B\circ\Phi)^2\bigr)
   =R(B\circ\Phi)^2\bigl((\partial_y\log B)\circ\Phi\bigr)
   \quad\text{in }\mathscr{D}'(\Phi^{-1}(\Omega_c)).
\]
For the rest of this subsection, set
\[
 S:=\R\times(-b,b),\qquad S_+:=(0,\infty)\times(-b,b).
\]
Fix once and for all an even cutoff function $\theta\in C_c^\infty(\R)$ satisfying
$\mathbf 1_{[-3,3]}\le\theta\le\mathbf 1_{(-4,4)}.$
For $(x,y)\in\overline S$, define
\begin{equation}
	\label{Bext}
	B_{\rm ext}(x,y):=1+\theta(x)\left(B(x,y)-1\right).
\end{equation}
For $0\le\lambda\le\lambda_1(\eta,4)$, it follows from
Lemma~\ref{lem:ode-B} that
$1/2\le B_{\rm ext}\le1$ on $\overline S$, 
$B_{\rm ext} \equiv B$ on $[-3,3]\times[-b,b]\supset\Omega_c$,
and $B_{\rm ext}(\cdot,b)=1$.
Replacing $B$ by $B_{\rm ext}$ in the preceding identity and solving the resulting linear equation on $[-b,b]$ for each fixed $\xi$ with $R(\xi,b)=1$ defines $R=R[U]$ on $S$ by
\begin{equation}\label{eq:core-density-integral}
 R[U](\xi,y)=B_{\rm ext}^{-2}
 \exp\Bigl(-\int_y^b
     (\partial_y\log B_{\rm ext})(U(\xi,t),t)\,\dd t\Bigr),
\end{equation}
and gives the following auxiliary problem on $S$:
\begin{equation}\label{eq:Codazzi_U}
 \begin{cases}
 \partial_y(R\,\partial_y U)+\partial_\xi(\eta^2 U^2 R^{-1} \partial_\xi U)
     =R B_{\rm ext}\partial_x B_{\rm ext}
      & \text{in }\mathscr{D}'(S),\\[3pt]
 R(\xi,y)=R[U](\xi,y)
      & \text{a.e. in }S.
 \end{cases}
\end{equation}
We recover the second fundamental form $\II$  by
\begin{equation}\label{eq:core-recovery}
 L=\frac{R[U]B}{\partial_\xi U},\qquad
 M=-L\,\partial_y U,\qquad
 N=L(\partial_y U)^2+\frac{B\eta(y)^2U^2\,\partial_\xi U}{R[U]}.
\end{equation}
Since $B_{\rm ext}$ is even in $x$, \eqref{eq:Codazzi_U} is invariant
under $U(\xi,y)\mapsto -U(-\xi,y)$, which sends $R(\xi,y)$ to $R(-\xi,y)$. 
We seek two solutions $U_1,U_2$ on $S_+$ with $U_j(0,y)=0$ and $\partial_\xi U_j\ge a/2$ almost everywhere.
The invariance under this transformation allows us to construct a solution $U$ on all of $S$ by taking
$U(\xi,y)=U_2(\xi,y)$ for $\xi>0$ and $U(\xi, y)=-U_1(-\xi, y)$ for $\xi<0$.

At $\lambda=0$, we have $B_{\rm ext}=R=1$.
By~\eqref{eq:ODE}, the functions $U_j(\xi,y)=\xi z_j(y)$, $j=1,2$ are solutions to \eqref{eq:Codazzi_U} on $S_+$ with $U_j(\xi,\pm b)=a\xi$.
For $\varphi_j\in C^{1,2/3}(\R)$ to be determined in Section \ref{sec:matching-joins}, we set
\[
 \begin{cases}
 U_j=\xi\bigl[a+\varphi_j(\log\xi)\bigr] & \text{on }(0,\infty)\times\{-b,b\},\\
 U_j=0 & \text{on }\{0\}\times[-b,b].
 \end{cases}
\]
Using logarithmic coordinates $s=\log\xi\in\R$, we seek a bounded correction $w_j$ on $S$ such that
\[
 U_j(\e^s,y)=\e^s\bigl(z_j(y)+w_j(s,y)\bigr)
 \qquad\text{for }(s,y)\in S.
\]
Below we omit $j$, write $(z,w,\varphi)=(z_j,w_j,\varphi_j)$ and $R(s,y)=R[U](\e^s,y)$, and evaluate $B_{\rm ext},\partial_x B_{\rm ext}$ at $(\e^s(z+w),y)$.
Substituting $U=\e^s(z+w)$ into the first equation of \eqref{eq:Codazzi_U} on $S_+$ leads to
\[
 \partial_y\bigl[R(z'+\partial_y w)\bigr]
 +\eta^2(\partial_s+2)\Bigl[\frac{(z+w)^2}{R}(z+w+\partial_s w)\Bigr]
 =\e^{-s}R B_{\rm ext}\,\partial_x B_{\rm ext}
 \qquad\text{in }\mathscr{D}'(S).
\]
Using \eqref{eq:ODE} and
\[
 (z+w)^2(z+w+\partial_s w)
 =\frac13(\partial_s+3)(z+w)^3
 =z^3+(\partial_s+3)\Bigl(z^2w+zw^2+\frac{w^3}{3}\Bigr),
\]
the problem is rewritten as
\begin{equation}\label{eq:core-correction}
 \begin{cases}
 \mathcal L_z w=f(w) & \text{in }\mathscr{D}'(S),\\
 w=\varphi(s) & \text{on }\partial S,
 \end{cases}
\end{equation}
where $\mathcal L_z w:=\partial_y^2 w+\eta^2 z^2(\partial_s+2)(\partial_s+3)w$ and
\[
 \begin{aligned}
 f(w)={}&-\eta^2(\partial_s+2)(\partial_s+3)
              \Bigl(zw^2+\frac{w^3}{3}\Bigr)\\
 &+\eta^2(\partial_s+2)
     \bigl[(1-R^{-2})(z+w)^2(z+w+\partial_s w)\bigr]\\
 &-\frac{\eta^2\,\partial_s R}{R^3}(z+w)^2(z+w+\partial_s w)
  -\frac{\partial_y R}{R}(z'+\partial_y w)
  +\e^{-s}B_{\rm ext}\,\partial_x B_{\rm ext}.
 \end{aligned}
\]

For $k\in\mathbb Z_{\ge0}$ and $0<\alpha<1$, we use the norm
\[
 \|u\|_{C^{k,\alpha}(\R;C[-b,b])}
 :=\sum_{i=0}^k\|\partial_s^i u\|_\infty
 +\sup_{\substack{s\ne t\\ |y|\le b}}
 \frac{|\partial_s^k u(s,y)-\partial_s^k u(t,y)|}{|s-t|^\alpha}.
\]
This norm only reveals H\"older regularity only in $s$, whereas $C^{1,2/3}(\overline S)$ denotes the standard H\"older space in both variables $(s,y)$.
We seek solutions of \eqref{eq:core-correction} in the Banach space
\[
\mathscr{X}:=\{w\in C^{1,2/3}(\R;C[-b,b]):
\partial_y w\in C^{0,2/3}(\R;C[-b,b])\},
\]
with 
\[
\|w\|_{\mathscr{X}}:=\|w\|_{C^{1,2/3}(\R;C[-b,b])}
+\|\partial_y w\|_{C^{0,2/3}(\R;C[-b,b])}.
\]
We first study the linear problem with homogeneous Dirichlet boundary conditions.
\begin{lemma}\label{lem:core-inverse}
Let $F,G\in C^{0,2/3}(\R;C[-b,b])$.
The problem
\begin{equation}
	\label{lzpro}
	\begin{cases}
		\mathcal L_z u=\eta^2(\partial_s+2)F+\eta G & \text{in }\mathscr{D}'(S),\\
		u=0 & \text{on }\partial S
	\end{cases}
\end{equation}
has a unique bounded solution $u\in C(\overline S)$, where $\mathcal L_z$ is defined in \eqref{eq:core-correction}.
Moreover, $u\in C^{1,2/3}(\overline S)\subset\mathscr X$ and satisfies
\[
 \|u\|_{C^{1,2/3}(\overline S)}\le C\bigl(\|F\|_{C^{0,2/3}(\R;C[-b,b])}
                           +\|G\|_{C^{0,2/3}(\R;C[-b,b])}\bigr),
\]
where $C=C(\eta)>0$.
\end{lemma}

\begin{proof}
For $0\le\nu\le1$, set
\[
    c:=\eta^2 z^2+\nu,\qquad
    \mathcal L_{z,\nu}:=\partial_y^2+c(\partial_s+2)(\partial_s+3).
\]
We consider~\eqref{lzpro} with $\mathcal L_z$ replaced by $\mathcal L_{z,\nu}$.
In Steps~1 and~2, let $u\in C(\overline S)$ be a bounded solution.
By linearity, we may assume that
\[
    \|u\|_\infty\le1,\qquad
    \|F\|_{C^{0,2/3}(\R;C[-b,b])}
    +\|G\|_{C^{0,2/3}(\R;C[-b,b])}\le1 .
\]
Using Lemma~\ref{p:profiles} and~\eqref{eq:ODE}, $a\le z\le2$ on $[-b,b]$.
In particular, $\eta^2\le a^{-2}c$ and $0\le c\le5$.
All estimates in Steps~1 and~2 are uniform in $\nu$.

\medskip\noindent\textit{Step~1. A heat kernel comparison estimate in $s$.}
For any bounded function $g\in C(\overline S)$ and any $r>0$, define its horizontal heat regularization $g^r\in C(\overline S)$ by
\[
g^r(s,y):=\int_{\R}K_r(t)\,g(s-t,y)\,\dd t,
\qquad
K_r(t):=\frac{1}{\sqrt{4\pi r}}\e^{-t^2/(4r)},
\qquad (s,y)\in\overline S.
\]
Since convolution in $s$ commutes with $\mathcal L_{z,\nu}$ and preserves the zero boundary values on $\partial S$, the smoothed function $u^r$ satisfies
\begin{equation}\label{eq:smoothed-core-pde}
    \partial_y^2 u^r+c(\partial_s+2)(\partial_s+3)u^r
    =\eta^2(\partial_s F^r+2F^r)+\eta G^r
    \qquad\text{in }\overline S,
\end{equation}
and hence $\partial_s^k u^r\in C^2(\overline S)$ up to $y=\pm b$ for every $k\ge0$.

For $g\in\{F,G\}$ and $k\ge1$, we have $\int_{\R}\partial_t^k K_r(t)\,\dd t=0$.
Subtracting $g(s,y)$ inside the convolution integral, we obtain
\begin{equation}
    \label{gbound}
    \|\partial_s^k g^r\|_\infty
    \le\int_{\R}|\partial_t^k K_r(t)|\,|t|^{2/3}\,\dd t
    \le C_k r^{1/3-k/2}.
\end{equation}
Since $\partial_r \partial_s^2 u^r=\partial_s^4 u^r$, for any fixed $s_0\in\R$ the function
\[
W(r,y):=\e^{6r}\partial_s^2 u^r(s_0+5r,y),\qquad (r,y)\in(0,1]\times[-b,b],
\]
satisfies $\partial_r W=\e^{6r}\bigl[(\partial_s+2)(\partial_s+3)\partial_s^2 u^r\bigr](s_0+5r,y)$.
Differentiating~\eqref{eq:smoothed-core-pde} twice in $s$, we obtain
\[
\partial_y^2 W+c\partial_r W
=\e^{6r}\bigl[\eta^2(\partial_s^3 F^r+2\partial_s^2 F^r)+\eta \partial_s^2 G^r\bigr](s_0+5r,y).
\]
By \eqref{gbound}, we have
\[
|\partial_y^2 W+c\partial_r W|\le C(\eta^2 r^{-7/6}+\eta r^{-2/3}) \leq C\bigl(c r^{-7/6}+r^{-1/6}\bigr),
\qquad 0<r\le1.
\]
To control both powers of $r$, we introduce the barrier $P(r,y):=r^{-1/6}(1+b^2-y^2)$, which satisfies
\[
-(\partial_y^2 P+c\partial_r P)=2r^{-1/6}+\frac16 c(1+b^2-y^2)r^{-7/6}.
\]
Fix $0<\delta<1$.
Note that $W(r,\pm b)=0$, while at $r=1$ we have $\|W(1,\cdot)\|_\infty\le\e^6\|K_1''\|_{L^1(\R)}\|u\|_\infty\le C$ and $P(1,\cdot)\ge1$.
Hence we may fix $A=A(\eta)>0$ large enough, which is independent of $\nu$, $\delta$ and $s_0$, such that $|W|\le AP$ on $[\delta,1]\times\{ b,-b\}$ and $\{1\}\times[-b,b]$.
Then
\[
(\partial_y^2+c\partial_r)(\pm W-AP)>0
\qquad\text{in }[\delta,1]\times(-b,b).
\]
At a positive maximum of $\pm W-AP$ in $[\delta,1)\times(-b,b)$, both $\partial_y^2(\pm W-AP)$ and $\partial_r(\pm W-AP)$ would be nonpositive, a contradiction.
Thus $|W|\le AP$ on $[\delta,1]\times[-b,b]$.
Letting $\delta\downarrow0$ and taking the supremum over $s_0\in\R$, we conclude that
\[
\|\partial_s^2 u^r\|_\infty\le C r^{-1/6},\qquad 0<r\le1.
\]

\medskip\noindent\textit{Step~2. H\"older continuity of the gradient.}
Since $\|\partial_s u^r\|_\infty\le 2\|u^r\|_\infty+\|\partial_s^2 u^r\|_\infty/2$ and $\|\partial_s F^r\|_\infty\le C r^{-1/6}$, it follows from~\eqref{eq:smoothed-core-pde} and Step~1 that $\|\partial_y^2 u^r\|_\infty\le C r^{-1/6}$ for $0<r\le1$.
Set $V^r:=\partial_s^2 u^r=\partial_r u^r$.
By the semigroup property of the heat kernel,
\[
u^r(s,y)=\int_{\R}K_{r/2}(t)\,u^{r/2}(s-t,y)\,\dd t.
\]
Differentiating this identity in $s$ and $y$, for $0<r\le1$ we obtain
\[
\begin{aligned}
    \|\partial_s V^r\|_\infty
    &\le\|K'_{r/2}\|_{L^1(\R)}\|\partial_s^2 u^{r/2}\|_\infty\le C r^{-2/3},\\
    \|\partial_y^2 V^r\|_\infty
    &\le\|K''_{r/2}\|_{L^1(\R)}\|\partial_y^2 u^{r/2}\|_\infty\le C r^{-7/6}.
\end{aligned}
\]
Since $\sqrt r\le1<b$, for each $y\in[-b,b]$ at least one of $y\pm\sqrt r$ lies in $[-b,b]$. 
Then
\[
\|\partial_y V^r\|_\infty
\le C\bigl(r^{-1/2}\|V^r\|_\infty+r^{1/2}\|\partial_y^2 V^r\|_\infty\bigr)
\le C r^{-2/3}.
\]
Hence $\|\partial_r Du^r\|_\infty\le C r^{-2/3}$.
Similarly, $\partial_y V^r(s,y)=\int_{\R}K_{r/2}(t)\,\partial_y V^{r/2}(s-t,y)\,\dd t$, and so
\[
\|\partial_r \partial_{sy}u^r\|_\infty
=\|\partial_{sy}V^r\|_\infty
\le\|K'_{r/2}\|_{L^1(\R)}\|\partial_y V^{r/2}\|_\infty
\le C r^{-7/6},\qquad 0<r\le1.
\]
Since $\tau^{-2/3}$ is integrable at $0$, $Du^r$ converges uniformly on $\overline S$ as $r\downarrow0$.
As $u^r\to u$ locally uniformly, we have $u\in C^1(\overline S)$ and
\[
\|Du-Du^r\|_\infty
\le\int_0^r\|\partial_\tau Du^\tau\|_\infty\,\dd\tau
\le C r^{1/3},\qquad 0<r\le1.
\]
At $r=1$, we use the $L^1$ bounds if $K_1^{(k)}$ in~\eqref{eq:smoothed-core-pde} and its $s$-derivative.
By interpolation inequality, we have
\[
\|Du^1\|_\infty+\|\partial_{sy}u^1\|_\infty\le C.
\]
Taking $r=1$ in the estimate for $\|Du-Du^r\|_\infty$, we have $\|Du\|_\infty\le C$.
Integrating $\partial_\tau \partial_{sy}u^\tau$ over $(r,1)$, we obtain
\[
\|\partial_{sy}u^r\|_\infty
\le\|\partial_{sy}u^1\|_\infty+\int_r^1\|\partial_\tau \partial_{sy}u^\tau\|_\infty\,\dd\tau
\le C r^{-1/6},\qquad 0<r\le1.
\]
Together with the bounds on $\partial_s^2 u^r$ and $\partial_y^2 u^r$, this implies
$\|D^2 u^r\|_\infty\le C r^{-1/6}$ for $0<r\le1$.
For any $p,q\in\overline S$ with $0<|p-q|\le1$, take $r=|p-q|^2$. Then
\[
\begin{aligned}
|Du(p)-Du(q)|
\le 2\|Du-Du^r\|_\infty+\|D^2 u^r\|_\infty|p-q|
\le C\bigl(r^{1/3}+r^{-1/6}|p-q|\bigr)
=2C|p-q|^{2/3},
\end{aligned}
\]
and so $\|u\|_{C^{1,2/3}(\overline S)}\le C$.
After rescaling, we obtain that for $0\le\nu\le1$,
\begin{equation}\label{eq:core-apriori}
    \|u\|_{C^{1,2/3}(\overline S)}
    \le C\bigl(\|u\|_\infty+\|F\|_{C^{0,2/3}(\R;C[-b,b])}
                         +\|G\|_{C^{0,2/3}(\R;C[-b,b])}\bigr).
\end{equation}

\medskip\noindent\textit{Step~3. Uniqueness and a uniform estimate.}
First suppose that $\nu=0$ and $F=G=0$, and fix $0<r\le1$.
Set
\[
    E(s):=\frac12\int_{-b}^b\Bigl[c\bigl((\partial_s u^r)^2+6(u^r)^2\bigr)-(\partial_y u^r)^2\Bigr](s,y)\,\dd y .
\]
Multiplying~\eqref{eq:smoothed-core-pde} by $\partial_s u^r$ and integrating by parts in $y$ using $\partial_s u^r(s,\pm b)=0$, we obtain
\[
    E'(s)=-5\int_{-b}^b c(y)\,|\partial_s u^r(s,y)|^2\,\dd y\le0 .
\]
By~\eqref{eq:core-apriori}, $E$ is bounded. Integrating in $s$, we obtain $\displaystyle\int_S c\,(\partial_s u^r)^2\,\dd s\,\dd y<\infty$.

Let $s_n\to+\infty$ or $s_n\to-\infty$.
By~\eqref{eq:core-apriori} and the Arzel\`a--Ascoli theorem, there is a subsequence along which
$u^r(\cdot+s_n,\cdot)\to u_*$ in $C^1_{\loc}(\overline S)$.
For every $d>0$,
\[
    \int_{-d}^d\int_{-b}^b c(y)\,|\partial_s u^r(s+s_n,y)|^2\,\dd y\,\dd s
    \rightarrow 0 .
\]
Hence $c\,\partial_s u_*=0$ on $\overline S$ and $c\,\partial_s^2 u_*=0$ in $\mathscr D'(S)$.
Passing to the limit in \eqref{eq:smoothed-core-pde}, we see that $u_*(s,\cdot)$ is a solution to \eqref{linep} for every $s\in\R$.
By Lemma~\ref{p:profiles}, $u_*\equiv0$.
Thus $E(s_n)\to0$ along the subsequence.
Since $E$ is nonincreasing and has limit zero at both ends, $E\equiv0$.
It follows that $c\,\partial_s u^r=c\,\partial_s^2 u^r=0$.
By~\eqref{eq:smoothed-core-pde}, $u^r(s,\cdot)$ is also a solution to \eqref{linep} for every $s$.
Applying Lemma~\ref{p:profiles} again, we obtain $u^r\equiv0$.
Letting $r\downarrow0$, we conclude that $u\equiv0$.

We claim that there exist $\nu_0=\nu_0(\eta)\in(0,1]$ and $C=C(\eta)>0$ such that, for $0\le\nu\le\nu_0$,
\begin{equation}\label{eq:core-uniform-sup}
    \|u\|_\infty\le C\bigl(\|F\|_{C^{0,2/3}(\R;C[-b,b])}
                       +\|G\|_{C^{0,2/3}(\R;C[-b,b])}\bigr).
\end{equation}
Otherwise, for each $n\ge1$ choose $0\le\nu_n\le1/n$ and a bounded solution violating~\eqref{eq:core-uniform-sup} with $C=n$.
Scaling and translating in $s$, we obtain solutions $u_n$ with data $F_n,G_n$ satisfying
\[
    \|u_n\|_\infty=1,\qquad |u_n(0,y_n)|\ge\frac12,\qquad
    \|F_n\|_{C^{0,2/3}(\R;C[-b,b])}+\|G_n\|_{C^{0,2/3}(\R;C[-b,b])}<\frac1n .
\]
By~\eqref{eq:core-apriori}, $\|u_n\|_{C^{1,2/3}(\overline S)}\le C$ for all $n$.
Thus, up to a subsequence, $u_n\to u_*$ in $C^1_{\loc}(\overline S)$ and $y_n\to y_*\in[-b,b]$.
Since $\nu_n(\partial_s+2)(\partial_s+3)u_n\to0$ in $\mathscr D'(S)$, $u_*$ is a bounded solution to \eqref{lzpro} with $F=G=0$.
This contradicts $|u_*(0,y_*)|\ge1/2$.
Combining~\eqref{eq:core-apriori} and~\eqref{eq:core-uniform-sup}, we obtain the asserted $C^{1,2/3}(\overline S)$ estimate uniformly for $0\le\nu\le\nu_0$.

\medskip\noindent\textit{Step~4. Existence.}
For each integer $n\ge1$ and $g\in\{F,G\}$, reflect $g|_{[-n,n]\times[-b,b]}$ evenly across $s=n$ and extend it $4n$-periodically in $s$.
Extend $g$ constantly beyond $y=\pm b$ and mollify in both variables at scale $1/n$.
The resulting smooth functions $g_n$ converge to $g$ locally uniformly on $\overline S$.
Since the periodic extension in $s$ composes $g$ with a $1$-Lipschitz map and the mollifier is nonnegative with unit integral, we have
\begin{equation}\label{eq:core-data-approx}
    \|g_n\|_{C^{0,2/3}(\R;C[-b,b])}
    \le\|g\|_{C^{0,2/3}(\R;C[-b,b])},\qquad g\in\{F,G\}.
\end{equation}
Set $\nu_n:=\nu_0/n$ and $Q_n:=(\R/(4n\mathbb Z))\times(-b,b)$.
Consider the Dirichlet problem
\begin{equation}\label{eq:approx-core-pde}
    \begin{cases}
        \mathcal L_{z,\nu_n}u_n=\eta^2(\partial_s+2)F_n+\eta G_n &\text{in }Q_n,\\
        u_n=0 &\text{on }\partial Q_n .
    \end{cases}
\end{equation}
For each fixed $n$, we have $c=\eta^2z^2+\nu_n\ge\nu_n>0$, and since $c$ depends only on $y$, periodicity in $s$ implies $\int_{Q_n}c\,v\,\partial_s v\,\dd s\,\dd y=0$ for all $v\in H^1_0(Q_n)$.
Thus
\[
    \langle (6c-\mathcal L_{z,\nu_n})v,v\rangle
    =\int_{Q_n}\bigl((\partial_y v)^2+c\,(\partial_s v)^2\bigr)\,\dd s\,\dd y
    \ge\nu_n\|Dv\|_{L^2(Q_n)}^2 .
\]
By the Poincar\'e inequality and the Lax--Milgram theorem,
$6c-\mathcal L_{z,\nu_n}\colon H^1_0(Q_n)\to H^{-1}(Q_n)$ is an isomorphism.
Since $H^1_0(Q_n)\hookrightarrow L^2(Q_n)$ is compact, multiplication by $6c$ defines a compact map from $H^1_0(Q_n)$ into its dual space.
Hence $\mathcal L_{z,\nu_n}$ is Fredholm of index zero.
Let $v\in H^1_0(Q_n)$ satisfy $\mathcal L_{z,\nu_n}v=0$.
By elliptic regularity, $v\in C^\infty(\overline{Q_n})$.
Since $0<\nu_n\le\nu_0$, applying~\eqref{eq:core-uniform-sup} to the periodic extension of $v$ shows that $v\equiv0$.
Thus~\eqref{eq:approx-core-pde} has a unique solution $u_n\in C^\infty(\overline{Q_n})$.

By Step~3 and~\eqref{eq:core-data-approx}, the periodic extensions of $u_n$ are uniformly bounded in $C^{1,2/3}(\overline S)$.
By the Arzel\`a--Ascoli theorem, there is a subsequence such that
\[
    u_{n_k}\rightarrow u\quad\text{in }C^1_{\loc}(\overline S).
\]
The limit $u$ is bounded and vanishes on $\partial S$ and so $u$ solves \eqref{lzpro}.
The asserted estimate follows from Step~3 with $\nu=0$.
\end{proof}

Fix $z\in\{z_1,z_2\}$ and $\varphi\in C^{1,2/3}(\R)$.
For a given $w\in\mathscr{X}$, consider the inhomogeneous Dirichlet problem
\begin{equation}\label{eq:center-picard}
 \begin{cases}
 \mathcal L_z u=f(w) & \text{in }\mathscr{D}'(S),\\
 u=\varphi(s) & \text{on }\partial S,
 \end{cases}
\end{equation}
where $\mathcal L_z$ and $f(w)$ are as in \eqref{eq:core-correction}.
Applying Lemma~\ref{lem:core-inverse} to the difference of two solutions
shows that \eqref{eq:center-picard} has at most one solution $u\in\mathscr{X}$.
Whenever such a solution exists, we set
\[
 \mathcal P_\varphi(w):=u.
\]
Write $\mathscr B_\varepsilon:=\{w\in\mathscr{X}:\|w\|_{\mathscr{X}}<\varepsilon\}$
and let $\overline{\mathscr B}_\varepsilon$ denote its closure in $\mathscr{X}$.

\begin{lemma}\label{lem:core-map}
There exist constants $\varepsilon_0=\varepsilon_0(\eta)\in(0,a/4)$,
$\lambda_2=\lambda_2(\eta,\theta)>0$, $C_0=C_0(\eta)>0$,
and $C_1=C_1(\eta,\theta)>0$ such that for
$0\le\lambda\le\lambda_2$ and $0<\varepsilon\le\varepsilon_0$,
the map $\mathcal P_\varphi$ is well defined on
$\overline{\mathscr B}_\varepsilon$ for every $\varphi\in C^{1,2/3}(\R)$.
Moreover, for any $\varphi,\widetilde\varphi\in C^{1,2/3}(\R)$
and $w,\widetilde w\in\overline{\mathscr B}_\varepsilon$, we have
\begin{equation}\label{eq:center-map-bounds}
 \begin{aligned}
  \|\mathcal P_\varphi(w)\|_{\mathscr{X}}
  &\le C_0\left(\|\varphi\|_{C^{1,2/3}(\R)}+\varepsilon^2\right)+C_1\lambda^2,\\
  \|\mathcal P_\varphi(w)-\mathcal P_{\widetilde\varphi}(\widetilde w)\|_{\mathscr{X}}
  &\le C_0\|\varphi-\widetilde\varphi\|_{C^{1,2/3}(\R)}
       +(C_0\varepsilon+C_1\lambda^2)\|w-\widetilde w\|_{\mathscr{X}}.
 \end{aligned}
\end{equation}
\end{lemma}

\begin{proof}
	Write $\mathscr Y:=C^{0,2/3}(\R;C[-b,b])$.
	Throughout the proof, $C>0$ depending only on $\eta$ and $\theta$ may vary from line to line.
	We take $\varepsilon_0=a/8$ and
	$0<\lambda_2\le\min\{1,\lambda_1(\eta,4)\}$, where $\lambda_1$ is defined in Lemma \ref{lem:ode-B}.
	Fix $0<\varepsilon\le\varepsilon_0$, $0\le\lambda\le\lambda_2$ and
	$w\in\overline{\mathscr B}_\varepsilon$.

	\medskip\noindent\textit{Step~1. Reduction to zero boundary values.}
	Extend $\varphi$ constantly in $y$ and set
	\begin{equation*}
		v:=z+w,\quad x(s,y):=\e^s v(s,y),\quad
		R(s,y):=R[U](\e^s,y),\quad \ell:=\log R,
	\end{equation*}
	where $U(\e^s,y)=x(s,y)$.
	By Lemma~\ref{p:profiles} and~\eqref{eq:ODE}, $z$ is even and concave on $[-b,b]$ with $a\le z(y)\le z(0)\le2$, and $a\le z_1(0)=1$.
	Hence $3a/4\le v\le3$ on $\overline S$, and $v\in C^1(\overline S)$.
	As in~\eqref{eq:core-correction}, we evaluate $B_{\rm ext}$ and its partial derivatives at $(x(s,y),y)$.

	Note that $\mathcal L_z\varphi=\eta^2(\partial_s+2)\left[z^2(\partial_s+3)\varphi\right]$ in $\mathscr D'(S)$.
	Writing $\mathcal J(v):=v^2(v+\partial_s v)=(z+w)^2(z+w+\partial_sw)$, we obtain from~\eqref{eq:center-picard} that
	\begin{equation*}
		\mathcal L_z(u-\varphi)=\eta^2(\partial_s+2)F+\eta G
		\quad\text{in }\mathscr D'(S),\quad
		(u-\varphi)(s,\pm b)=0,
	\end{equation*}
	where
	\begin{equation}\label{eq:center-data-FG}
		\begin{aligned}
			F&=-(\partial_s+3)\left(zw^2+\frac{w^3}{3}\right)
			+(1-R^{-2})\mathcal J(v)-z^2(\partial_s+3)\varphi,\\
			G&=-\eta R^{-2}(\partial_s\ell)\mathcal J(v)
			-\frac{\partial_y\ell}{\eta}\,\partial_y v
			+\frac{\e^{-s}B_{\rm ext}\partial_x B_{\rm ext}}{\eta}.
		\end{aligned}
	\end{equation}
	We next verify that the two quotients in $G$ extend across the zero set of $\eta$ and estimate $F,G$ in $\mathscr Y$.

	\medskip\noindent\textit{Step~2. Estimates for the coefficients.}
	Integrating the equation for $B$ in Lemma~\ref{lem:ode-B} twice, we have
	\begin{equation*}
		\begin{aligned}
			B(x,y)-1
			&=-\lambda^2\eta(y)^2\int_0^x(x-t)t^2B(t,y)\,\dd t\\
			&=-\lambda^2\eta(y)^2x^4\int_0^1(1-t)t^2B(tx,y)\,\dd t .
		\end{aligned}
	\end{equation*}
	With the cutoff $\theta$ in~\eqref{Bext}, let
	\begin{equation*}
		m(x,y):=\theta(x)\int_0^1(1-t)t^2B(tx,y)\,\dd t,\quad H(x,y):=\log B_{\rm ext}(x,y).
	\end{equation*}
	By smooth dependence on the parameters in the ordinary differential equation for $B$, the derivatives of $m$ of each fixed order are bounded uniformly for $0\le\lambda\le\lambda_2$.
	We have $m=0$ for $|x|\ge4$ and
	\begin{equation}\label{eq:center-B-factors}
		\begin{aligned}
			B_{\rm ext}&=1-\lambda^2\eta^2 x^4 m,\\
			\partial_x B_{\rm ext}&=-\lambda^2\eta^2 x^3(4m+x\partial_xm),\\
			\partial_y B_{\rm ext}&=-\lambda^2\eta x^4(2\eta'm+\eta\partial_y m).
		\end{aligned}
	\end{equation}
	Then by~\eqref{eq:core-density-integral},
	\begin{equation}\label{eq:center-log-R}
		\begin{aligned}
			\ell(s,y)
			&=-2H(x(s,y),y)-\int_y^b (\partial_y H)(x(s,t),t)\,\dd t,\\
			\partial_s\ell(s,y)
			&=-2(\partial_x H)(x(s,y),y)\partial_s x(s,y)
			-\int_y^b (\partial_{xy}H)(x(s,t),t)\partial_s x(s,t)\,\dd t,\\
			\partial_y\ell(s,y)
			&=-(\partial_y H)(x(s,y),y)-2(\partial_x H)(x(s,y),y)\partial_y x(s,y).
		\end{aligned}
	\end{equation}
	In particular, by $\partial_y x=x\partial_y v/v$ and~\eqref{eq:center-B-factors},
	\begin{equation}\label{eq:center-quotients}
		\begin{aligned}
			\frac{\partial_y\ell}{\eta}
			&=\frac{\lambda^2 x^4}{B_{\rm ext}}
			\left[2\eta'm+\eta\partial_y m
			+2\eta(4m+x\partial_xm)\frac{\partial_y v}{v}\right],\\
			\frac{\e^{-s}B_{\rm ext}\partial_x B_{\rm ext}}{\eta}
			&=-\lambda^2\eta x^2 v B_{\rm ext}(4m+x\partial_xm).
		\end{aligned}
	\end{equation}
	The right hand sides define the quotients also at the zeros of $\eta$.

	For $p,q\in\mathscr Y$, we have
	\begin{equation*}
		\|pq\|_{\mathscr Y}\le\|p\|_{\mathscr Y}\|q\|_{\mathscr Y},\quad
		\left\|\int_y^b p(\cdot,t)\,\dd t\right\|_{\mathscr Y}\le2b\|p\|_{\mathscr Y}.
	\end{equation*}
	Using $|w(s,y)-w(t,y)|\le\min\{2\|w\|_\infty,\|\partial_s w\|_\infty|s-t|\}$, we also have
	\begin{equation*}
		\|w\|_{\mathscr Y}+\|\partial_s w\|_{\mathscr Y}
		+\|\partial_y w\|_{\mathscr Y}\le C\|w\|_{\mathscr X}.
	\end{equation*}

		For $(s,y,p)\in\R\times[-b,b]\times[a/2,3]$, set $x=\e^s p$.
	By~\eqref{eq:center-B-factors} and $B_{\rm ext}\ge1/2$, each of $H$, $\partial_y H$, $x\partial_x H$, and $x\partial_{xy}H$ in~\eqref{eq:center-log-R} has the form $\lambda^2 Q(s,y,p)$, while~\eqref{eq:center-quotients} can be written as
	\begin{equation*}
		\frac{\partial_y\ell}{\eta}
		=\lambda^2 Q_1(s,y,v)+\lambda^2 Q_2(s,y,v)\,\partial_y v,\qquad
		\frac{\e^{-s}B_{\rm ext}\partial_x B_{\rm ext}}{\eta}
		=\lambda^2 Q_3(s,y,v),
	\end{equation*}
	where $Q,Q_1,Q_2,Q_3$ are smooth on $\R\times[-b,b]\times[a/2,3]$ and their partial derivatives in $(s,p)$ up to second order are bounded uniformly for $0\le\lambda\le\lambda_2$.
	Indeed, for $H$ we use
	\begin{equation*}
		H=-\lambda^2\eta^2x^4m\int_0^1\frac{\dd t}{1-t\lambda^2\eta^2x^4m},
	\end{equation*}
	and all these functions vanish when $\e^s\ge8/a$ (since $x=\e^s p\ge4$ and then $\theta\equiv 0$), whereas for $\e^s\le8/a$, the derivatives of $x=\e^s p$ in $(s,p)$ are bounded.
	
	For any such function $Q$, write $Q[v](s,y):=Q(s,y,v(s,y))$ and let $\widetilde v=z+\widetilde w$,
	$\widetilde w\in\overline{\mathscr B}_\varepsilon$.
	For $|s-t|\le1$, since $v(s,y)-v(t,y)=w(s,y)-w(t,y)$,
	\begin{equation*}
		|Q[v](s,y)-Q[v](t,y)|
		\le C\bigl(|s-t|+|w(s,y)-w(t,y)|\bigr)\le C|s-t|^{2/3}.
	\end{equation*}
	For $|s-t|>1$ we use the supremum bound. Applying the same argument to $\partial_p Q$ and using
	\begin{equation*}
		Q[v]-Q[\widetilde v]
		=(w-\widetilde w)\int_0^1(\partial_p Q)[\widetilde v+t(v-\widetilde v)]\,\dd t,
	\end{equation*}
	we obtain
	\begin{equation*}
		\|Q[v]\|_{\mathscr Y}\le C,\quad
		\|Q[v]-Q[\widetilde v]\|_{\mathscr Y}\le C\|w-\widetilde w\|_{\mathscr X}.
	\end{equation*}
	Applying the same calculation to $p\mapsto 1/p$ on $[a/2,3]$, we have $\|1/v\|_{\mathscr Y}\le C$ and
	$\|1/v-1/\widetilde v\|_{\mathscr Y}\le C\|w-\widetilde w\|_{\mathscr X}$.

		To estimate $\partial_s\ell$ in~\eqref{eq:center-log-R}, note that $\partial_s x=x(1+\partial_s w/v)$ for $x=\e^s v$, where the bounds on $1/v$ and $\partial_s w$ imply
	\begin{equation*}
		\Bigl\|1+\frac{\partial_s w}{v}\Bigr\|_{\mathscr Y}\le C,\qquad
		\Bigl\|\frac{\partial_s w}{v}-\frac{\partial_s\widetilde w}{\widetilde v}\Bigr\|_{\mathscr Y}
		\le C\|w-\widetilde w\|_{\mathscr X}.
	\end{equation*}
		Writing $\partial_x H\,\partial_s x=(x\partial_x H)(1+\partial_s w/v)$ and $\partial_{xy}H\,\partial_s x=(x\partial_{xy}H)(1+\partial_s w/v)$, and combining the bounds for $Q[v]$ with~\eqref{eq:center-log-R} and~\eqref{eq:center-quotients}, we obtain
	\begin{equation}\label{eq:center-coefficient-bounds}
		\|\psi\|_{\mathscr Y}\le C\lambda^2,\qquad
		\|\psi-\widetilde\psi\|_{\mathscr Y}
		\le C\lambda^2\|w-\widetilde w\|_{\mathscr X}
	\end{equation}
	for each $\psi\in\{\ell,\ \partial_s\ell,\ \eta^{-1}\partial_y\ell,\ \eta^{-1}\e^{-s}B_{\rm ext}\partial_x B_{\rm ext}\}$, where $\widetilde\psi$ denotes the corresponding quantity for $\widetilde w$.
	Finally, decreasing $\lambda_2$ if necessary such that $\|\ell\|_{\mathscr Y}\le\log 2$ on $\overline{\mathscr B}_\varepsilon$, we have $1/2\le R=\e^\ell\le2$.
	Since $R^{-2}=\e^{-2\ell}$, by the fundamental theorem of calculus,
	\begin{equation*}
			1-R^{-2}=2\ell\int_0^1\e^{-2t\ell}\,\dd t, \quad 
			(1-R^{-2})-(1-\widetilde R^{-2})=2(\ell-\widetilde\ell)\int_0^1\e^{-2[(1-t)\widetilde\ell+t\ell]}\,\dd t.
	\end{equation*}
	Using $\|pq\|_{\mathscr Y}\le\|p\|_{\mathscr Y}\|q\|_{\mathscr Y}$ and $\|\e^\phi\|_{\mathscr Y}\le\e^{\|\phi\|_{\mathscr Y}}$ for all $\phi\in\mathscr Y$, both integrands above have $\mathscr Y$-norm at most $4$, and hence~\eqref{eq:center-coefficient-bounds} also holds for $\psi=1-R^{-2}$.

	\medskip\noindent\textit{Step~3. Estimates for the solution and its differences.}
	Note that
	\begin{equation*}
		(\partial_s+3)\left(zw^2+\frac{w^3}{3}\right)
		=(2zw+w^2)\partial_s w+3zw^2+w^3 .
	\end{equation*}
	The $\mathscr Y$ norm of the right hand side is bounded by $C\varepsilon^2$.
	For instance,
	\begin{equation*}
		\begin{aligned}
			&\quad\|(2zw+w^2)\partial_s w-(2z\widetilde w+\widetilde w^2)\partial_s\widetilde w\|_{\mathscr Y}\\
			&\le\|2zw+w^2\|_{\mathscr Y}\|\partial_s(w-\widetilde w)\|_{\mathscr Y}+\|2z+w+\widetilde w\|_{\mathscr Y}
			\|w-\widetilde w\|_{\mathscr Y}\|\partial_s\widetilde w\|_{\mathscr Y}\\
			&\le C\varepsilon\|w-\widetilde w\|_{\mathscr X}.
		\end{aligned}
	\end{equation*}
	Factoring $w^2-\widetilde w^2$ and $w^3-\widetilde w^3$, we get the same bound for the difference of $3zw^2+w^3$.
	Furthermore,
	\begin{equation*}
		\begin{aligned}
			\|\mathcal J(v)\|_{\mathscr Y}+\|\partial_y v\|_{\mathscr Y}&\le C,\\
			\|\mathcal J(v)-\mathcal J(\widetilde v)\|_{\mathscr Y}+\|\partial_y(v-\widetilde v)\|_{\mathscr Y}
			&\le C\|w-\widetilde w\|_{\mathscr X}.
		\end{aligned}
	\end{equation*}
	The bounds for $(\partial_s+3)(zw^2+w^3/3)$ and $z^2(\partial_s+3)\varphi$ involve only $z$ (which depends only on $\eta$) and the norms of $w,\varphi$, whereas all other terms in~\eqref{eq:center-data-FG} contain a factor estimated in~\eqref{eq:center-coefficient-bounds}.
	Thus
	\begin{equation*}
		\begin{aligned}
			\|F\|_{\mathscr Y}+\|G\|_{\mathscr Y}
			&\le C(\eta)\left(\|\varphi\|_{C^{1,2/3}(\R)}+\varepsilon^2\right)+C\lambda^2,\\
			\|F-\widetilde F\|_{\mathscr Y}+\|G-\widetilde G\|_{\mathscr Y}
			&\le C(\eta)\|\varphi-\widetilde\varphi\|_{C^{1,2/3}(\R)}
			+\left(C(\eta)\varepsilon+C\lambda^2\right)\|w-\widetilde w\|_{\mathscr X}.
		\end{aligned}
	\end{equation*}
	Here $\widetilde F,\widetilde G$ are defined by~\eqref{eq:center-data-FG} with $\widetilde w,\widetilde\varphi$.

		In particular, $F,G\in\mathscr Y$.
	By Step~1 and Lemma~\ref{lem:core-inverse}, problem~\eqref{lzpro} with data $(F,G)$ admits a unique solution $u_0\in C^{1,2/3}(\overline S)\subset\mathscr X$, and hence $\mathcal P_\varphi(w):=u_0+\varphi\in\mathscr X$ is well defined.
	Similarly, writing $\mathcal P_{\widetilde\varphi}(\widetilde w)=\widetilde u_0+\widetilde\varphi$, the difference $u_0-\widetilde u_0$ solves~\eqref{lzpro} with data $(F-\widetilde F,G-\widetilde G)$, and Lemma~\ref{lem:core-inverse} implies
	\begin{equation*}
		\|u_0\|_{\mathscr X}\le C(\eta)\bigl(\|F\|_{\mathscr Y}+\|G\|_{\mathscr Y}\bigr),\qquad
		\|u_0-\widetilde u_0\|_{\mathscr X}\le C(\eta)\bigl(\|F-\widetilde F\|_{\mathscr Y}+\|G-\widetilde G\|_{\mathscr Y}\bigr).
	\end{equation*}
	Since $\varphi$ and $\widetilde\varphi$ are independent of $y$, their $\mathscr X$-norms are $C^{1,2/3}(\R)$ norms.
	Combining these estimates with the bounds on $(F,G)$ and $(F-\widetilde F,G-\widetilde G)$ above, we obtain~\eqref{eq:center-map-bounds} with $C_0=C_0(\eta)>0$ and $C_1=C_1(\eta,\theta)>0$.
\end{proof}

\medskip\noindent
By~\eqref{eq:center-picard}, solving~\eqref{eq:core-correction} amounts to finding a fixed point
\[
 w=\mathcal P_\varphi(w).
\]
We use~\eqref{eq:center-map-bounds} to solve this equation for each profile $z_j$.
We then recover $U$ and compute $\partial_y U(\cdot,b)$.
\begin{lemma}\label{lem:core-branches}
Let $\delta$ be as in Lemma~\ref{lem:endpoint-perturbation}, and let $\varepsilon_0$ and $\lambda_2$ be as in Lemma~\ref{lem:core-map}.
There exist $\varepsilon=\varepsilon(\eta)\in(0,\varepsilon_0]$,
$\delta_1=\delta_1(\eta)\in(0,\delta)$ and $\lambda_3=\lambda_3(\eta,\theta)\in(0,\lambda_2]$
such that for $0\le\lambda<\lambda_3$ and
$\|\varphi\|_{C^{1,2/3}(\R)}\le\delta_1$, \eqref{eq:core-correction}
has a unique solution $w\in\overline{\mathscr B}_\varepsilon$ which is even in $y$.
Moreover, $w\in C^{1,2/3}(\overline S)$.
\end{lemma}

\begin{proof}
	Let $C_0,C_1$ be as in Lemma~\ref{lem:core-map}.
	By Lemma~\ref{lem:endpoint-perturbation}, there is a constant $C_2=C_2(\eta)>0$ such that, for either profile $z$,
	\begin{equation*}
		\|z_\tau-z\|_{\mathscr X}
		=\|z_\tau-z\|_{C[-b,b]}+\|z_\tau'-z'\|_{C[-b,b]}
		\le C_2|\tau|, \quad |\tau|<\delta,
	\end{equation*}
	where $z_\tau-z$ is extended constantly in $s$.
		To apply~\eqref{eq:center-map-bounds}, we successively choose $\varepsilon=\varepsilon(\eta)\in(0,\varepsilon_0]$, $\delta_1=\delta_1(\eta)\in(0,\delta)$, and $\lambda_3=\lambda_3(\eta,\theta)\in(0,\lambda_2]$ satisfying
	\begin{equation*}
		C_0\varepsilon\le\frac18,\qquad
		C_0\delta_1\le\frac{\varepsilon}{8},\qquad
		C_2\delta_1\le\frac{\varepsilon}{2},\qquad
		C_1\lambda_3^2\le\frac{\varepsilon}{8}.
	\end{equation*}
	Since $\varepsilon\le\varepsilon_0<a/4\le1/4$, for any $\|\varphi\|_{C^{1,2/3}(\R)}\le\delta_1$, $0\le\lambda<\lambda_3$, and $w,\widetilde w\in\overline{\mathscr B}_\varepsilon$, it follows from~\eqref{eq:center-map-bounds} that
	\begin{equation*}
		\begin{aligned}
			\|\mathcal P_\varphi(w)\|_{\mathscr X}
			&\le C_0(\delta_1+\varepsilon^2)+C_1\lambda_3^2\le\frac{3\varepsilon}{8},\\
			\|\mathcal P_\varphi(w)-\mathcal P_\varphi(\widetilde w)\|_{\mathscr X}
			&\le (C_0\varepsilon+C_1\lambda_3^2)\|w-\widetilde w\|_{\mathscr X}
			\le\frac12\|w-\widetilde w\|_{\mathscr X}.
		\end{aligned}
	\end{equation*}
	By the Banach contraction mapping principle, $\mathcal P_\varphi$ admits a unique fixed point $w\in\overline{\mathscr B}_\varepsilon$, with $\|w\|_{\mathscr X}\le3\varepsilon/8$.
	In view of~\eqref{eq:center-picard}, $w$ is the unique solution of~\eqref{eq:core-correction} in $\overline{\mathscr B}_\varepsilon$.

	Let $q\in\overline{\mathscr B}_\varepsilon$ be even in $y$ and put $x(s,y)=\e^s(z(y)+q(s,y))$.
	By the evenness of $z$ and $B_{\rm ext}$ in $y$, the function $t\mapsto (\partial_y H)(x(s,t),t)$ in~\eqref{eq:center-log-R} is odd.
	Consequently,
	\begin{equation*}
		\int_{-y}^b (\partial_y H)(x(s,t),t)\,\dd t=\int_y^b (\partial_y H)(x(s,t),t)\,\dd t,
	\end{equation*}
	and hence $R(s,-y)=R(s,y)$. In the formula for $f(q)$ in~\eqref{eq:core-correction}, both $\partial_y R$ and $z'+\partial_y q$ are odd in $y$ and their product is even, while all other terms are even.
	By uniqueness for~\eqref{eq:center-picard}, $\mathcal P_\varphi(q)$ is even in $y$.
	
	Thus $\mathcal P_\varphi$ preserves evenness in $y$.
	Since the iterates $\mathcal P_\varphi^n(0)$ are even in $y$ and converge to $w$ in $\mathscr X$, the fixed point $w$ is also even in $y$.
	Finally, since $w-\varphi$ solves~\eqref{lzpro} with $(F,G)\in\mathscr Y\times\mathscr Y$ defined by~\eqref{eq:center-data-FG}, Lemma~\ref{lem:core-inverse} implies that $w-\varphi\in C^{1,2/3}(\overline S)$.
	As $\varphi\in C^{1,2/3}(\R)$ is independent of $y$, it follows that $w\in C^{1,2/3}(\overline S)$.
\end{proof}

We next determine the limit of each branch as $s=\log|\xi|\to-\infty$.

\begin{corollary}\label{cor:core-profile-limit}
Let $z$ be either profile in Lemma~\ref{p:profiles} and let $w$ be the
corresponding solution in Lemma~\ref{lem:core-branches}.
If $\lim\limits_{s\to-\infty}\varphi(s)=\tau$, then $|\tau|\le\delta_1<\delta$ and
\[
 \|z+w(s,\cdot)-z_\tau\|_{C^1[-b,b]}
 +\|\partial_s w(s,\cdot)\|_{C[-b,b]}\to0
 \qquad\text{as }s\to-\infty,
\]
where $\delta_1$ is as in Lemma~\ref{lem:core-branches} and $z_\tau$ is the unique solution near $z$ given by Lemma~\ref{lem:endpoint-perturbation}.
\end{corollary}

\begin{proof}
Let $s_n\to-\infty$ and set $w_n(s,y):=w(s+s_n,y)$.
By Lemma~\ref{lem:core-branches}, $w_n$ are uniformly bounded in $C^{1,2/3}(\overline S)$.
By the Arzel\`a--Ascoli theorem, after passing to a subsequence, we have
\[
 w_n\to w_*\quad\text{in }C^1_{\loc}(\overline S),\qquad
 \|w_*\|_{\mathscr X}\le\liminf_{n\to\infty}\|w_n\|_{\mathscr X}
 =\|w\|_{\mathscr X}\le\varepsilon.
\]
Set $x(s,y)=\e^s(z(y)+w(s,y))$ and $\ell=\log R$.
Since $|x|+|\partial_s x|+|\partial_y x|\le C\e^s$, it follows from~\eqref{eq:center-B-factors}--\eqref{eq:center-quotients} that for $s\le0$ and $|y|\le b$,
\begin{equation}\label{eq:center-density-decay}
    |\ell|+|\partial_s\ell|+\left|\frac{\partial_y\ell}{\eta}\right|
    \le C\lambda^2\e^{4s},\qquad
    \left|\frac{\e^{-s}B_{\rm ext}\partial_xB_{\rm ext}}{\eta}\right|
    \le C\lambda^2\e^{2s}.
\end{equation}
By~\eqref{eq:center-density-decay}, $R(s+s_n,y)\to1$ in $C^1_{\loc}(\overline S)$ and
\[
 \e^{-(s+s_n)}\bigl|(B_{\rm ext}\,\partial_x B_{\rm ext})\bigl(x(s+s_n,y),y\bigr)\bigr|
 \le C\lambda^2\e^{2(s+s_n)}\longrightarrow0
\]
locally uniformly on $\overline S$.
We now replace $s$ by $s+s_n$ in~\eqref{eq:core-correction}.
Since $w_n\to w_*$ in $C^1_{\loc}(\overline S)$ and $\varphi(s+s_n)\to\tau$ locally uniformly,
we obtain in the limit, with $v_*:=z+w_*$,
\[
 \begin{cases}
 \partial_y^2 v_*+\eta^2(\partial_s+2)\bigl[v_*^2(v_*+\partial_s v_*)\bigr]=0
     &\text{in }\mathscr D'(S),\\
 v_*(s,\pm b)=a+\tau &\text{for }s\in\R.
 \end{cases}
\]
Hence $w_*$ solves~\eqref{eq:core-correction} with $\lambda=0$ and $\varphi\equiv\tau$.
By Lemma~\ref{lem:endpoint-perturbation}, $z_\tau-z$ solves the same problem.
Since $|\tau|\le\|\varphi\|_\infty\le\delta_1<\delta$, the choice of $\delta_1$ in the proof of Lemma~\ref{lem:core-branches} gives
$\|z_\tau-z\|_{\mathscr X}\le C_2|\tau|\le\varepsilon/2$.
By uniqueness in Lemma~\ref{lem:core-branches}, $w_*=z_\tau-z$.
Evaluating at $s=0$ gives the asserted convergence along the subsequence.
Since the sequence $s_n\to-\infty$ was arbitrary, the conclusion follows.
\end{proof}

For the rest of this subsection, let $\delta_1$ and $\lambda_3$ be as in Lemma~\ref{lem:core-branches}, and fix $0\le\lambda<\lambda_3$.
For $j=1,2$, fix $\varphi_j\in C^{1,2/3}(\R)$ with $\|\varphi_j\|_{C^{1,2/3}(\R)}\le\delta_1$, and let $w_j\in C^{1,2/3}(\overline S)$ be the corresponding solution in Lemma~\ref{lem:core-branches} for $z=z_j$.
Returning to the variable $\xi$, we define $U$ on $\overline S$ by
\begin{equation}\label{eq:core-two-sided-U}
 U(\xi,y):=
 \begin{cases}
 \xi\bigl[z_1(y)+w_1(\log|\xi|,y)\bigr] & \text{if }\xi<0,\\
 0 & \text{if }\xi=0,\\
 \xi\bigl[z_2(y)+w_2(\log|\xi|,y)\bigr] & \text{if }\xi>0.
 \end{cases}
\end{equation}

\begin{proposition}\label{p:core-weak-gluing}
	The function $U$ in~\eqref{eq:core-two-sided-U} is even in $y$, belongs to
	$C^{0,1}_{\loc}(\overline S)\cap C^{1,2/3}_{\loc}(\overline S\cap\{\xi\ne0\})$,
	and solves~\eqref{eq:Codazzi_U} on $S$ with
	$U(\xi,\pm b)=\xi\bigl[a+\varphi_j(\log|\xi|)\bigr]$ for $\xi<0$ ($j=1$) and $\xi>0$ ($j=2$).
	There exists $C=C(\eta)>0$ such that
	\[
	\frac a2\le\partial_\xi U(\xi,y)\le C,\qquad
	|\partial_y U(\xi,y)|\le C|\xi|
	\qquad\text{on }\overline S\cap\{\xi\ne0\},
	\]
	and the map $\Phi(\xi,y):=(U(\xi,y),y)$ is bi-Lipschitz on $(-1,1)\times[-b,b]$ with $\Omega_c\subset\Phi\bigl((-1,1)\times(-b,b)\bigr)$.
	Furthermore, if $\lim_{s\to-\infty}\varphi_j(s)=\tau_j$ for $j=1,2$, then uniformly for $|y|\le b$,
	\[
	\lim_{\xi\to0}\bigl(\partial_y U,R[U]\bigr)(\xi,y)=(0,1),\quad
	\lim_{\xi\to0^-}\partial_\xi U(\xi,y)=z_{1,\tau_1}(y),\quad
	\lim_{\xi\to0^+}\partial_\xi U(\xi,y)=z_{2,\tau_2}(y),
	\]
	where $z_{j,\tau_j}$ are given by Lemma~\ref{lem:endpoint-perturbation}.
\end{proposition}

\begin{proof}
	\textit{Step~1. Regularity and derivative bounds.}
	Fix $j\in\{1,2\}$, and consider $\xi<0$ for $j=1$ and $\xi>0$ for $j=2$, with $s=\log|\xi|$.
	By Lemma~\ref{lem:core-branches}, $w_j\in C^{1,2/3}(\overline S)$ is even in $y$, satisfies
	$w_j(s,\pm b)=\varphi_j(s)$ and $\|w_j\|_{\mathscr X}\le\varepsilon<a/4$.
	Since $\xi\mapsto\log|\xi|$ is smooth on $\R\setminus\{0\}$, it follows from~\eqref{eq:core-two-sided-U} that $U$ is even in $y$, belongs to $C^{1,2/3}_{\loc}(\overline S\cap\{\xi\ne0\})$, and satisfies
	$U(\xi,\pm b)=\xi\bigl[a+\varphi_j(\log|\xi|)\bigr]$.
	Moreover, differentiating~\eqref{eq:core-two-sided-U} for $\xi\ne0$ and using $\partial_\xi s=1/\xi$, we have
	\begin{equation*}
			\partial_\xi U(\xi,y)=z_j(y)+w_j(s,y)+\partial_s w_j(s,y),\quad 
			\partial_y U(\xi,y)=\xi\left[z_j'(y)+\partial_y w_j(s,y)\right].
	\end{equation*}
	Recalling $a\le z_j\le2$ and $\varepsilon<a/4\le1/4$, then there exists a constant $C=C(\eta)>0$, such that
	\begin{gather*}
		\frac a2\le a-2\varepsilon\le\partial_\xi U(\xi,y)\le2+2\varepsilon\le C,\\
		|U(\xi,y)|+|\partial_y U(\xi,y)|\le\bigl(2+\|z_j'\|_\infty+2\varepsilon\bigr)|\xi|\le C|\xi|.
	\end{gather*}

	In particular, $U(\xi,y)\to0=U(0,y)$ uniformly for $y\in[-b,b]$ as $\xi\to0$, and hence $U\in C(\overline S)$.
	For any fixed $y\in[-b,b]$ and $\xi_1<\xi_2$, integrating $\partial_\xi U$ in $\xi$ (splitting the interval at $0$ when $\xi_1<0<\xi_2$), we get
	\begin{equation}\label{eq:center-horizontal-increments}
		\frac a2(\xi_2-\xi_1)
		\le U(\xi_2,y)-U(\xi_1,y)
		\le(2+2\varepsilon)(\xi_2-\xi_1).
	\end{equation}
	Similarly, for any $d>0$, $|\xi|\le d$, and $y_1,y_2\in[-b,b]$, integrating $\partial_y U$ in $y$ implies
	$|U(\xi,y_2)-U(\xi,y_1)|\le Cd|y_2-y_1|$.
	Combining these bounds, we obtain $U\in C^{0,1}_{\loc}(\overline S)$.

	\medskip\noindent\textit{Step~2. Weak equation on $S$.}
	Fix $j\in\{1,2\}$, write $(z,w)=(z_j,w_j)$, and set $\sigma:=-1$ for $j=1$ and $\sigma:=1$ for $j=2$.
	For $(s,y)\in S$, let $v:=z+w$ and $\mathcal J(v):=v^2(v+\partial_s v)$, and note from~\eqref{eq:core-two-sided-U} that $U(\sigma\e^s,y)=\sigma\e^s v(s,y)$.
	Since $B_{\rm ext}(x,y)$ is even in $x$, \eqref{eq:core-density-integral} shows that $R(s,y):=R[U](\sigma\e^s,y)$ coincides with the density in Step~1 of the proof of Lemma~\ref{lem:core-map}.
	Evaluating $B_{\rm ext}$ and $\partial_x B_{\rm ext}$ at $(\e^s v(s,y),y)$, and combining
	\begin{equation*}
		\mathcal J(v)=z^3+(\partial_s+3)\left(z^2w+zw^2+\frac{w^3}{3}\right)
	\end{equation*}
	with~\eqref{eq:core-correction} and $z''=-2\eta^2z^3$, we find that $v$ satisfies
	\begin{equation*}
		\partial_y^2 v+\frac{\partial_y R}{R}\partial_y v
		+\eta^2\left[(\partial_s+2)\left(R^{-2}\mathcal J(v)\right)
		+\frac{\partial_s R}{R^3}\mathcal J(v)\right]
		=\e^{-s}B_{\rm ext}\partial_x B_{\rm ext}
		\qquad\text{in }\mathscr D'(S).
	\end{equation*}
	By~\eqref{eq:center-log-R}, $R$ is positive and belongs to $C^1(\overline S)$.
	Since $\partial_y v$ and $R^{-2}\mathcal J(v)$ are continuous on $\overline S$, the equation above contains at most first-order distributional derivatives of continuous functions and therefore extends by density to all test functions in $C_c^1(S)$.
	For any $\zeta\in C_c^\infty(S)$, we may thus test against $R\zeta\in C_c^1(S)$; applying the product rule to $\partial_y(R\zeta)$ and $\partial_s(R\zeta)$, we obtain
	\begin{equation*}
		\begin{aligned}
			-\int_S \partial_y v\,\partial_y(R\zeta)\,\dd s\,\dd y
			+\int_S (\partial_y R)\partial_y v\,\zeta\,\dd s\,\dd y
			&=-\int_S R\partial_y v\,\partial_y\zeta\,\dd s\,\dd y,\\
			\int_S \eta^2 R^{-2}\mathcal J(v)\bigl[2R\zeta-\partial_s(R\zeta)+(\partial_s R)\zeta\bigr]\,\dd s\,\dd y
			&=\int_S \eta^2 R^{-1}\mathcal J(v)(2\zeta-\partial_s\zeta)\,\dd s\,\dd y.
		\end{aligned}
	\end{equation*}
	Consequently,
	\begin{equation}
		\label{Deq}
		\partial_y(R\partial_y v)+\eta^2(\partial_s+2)\bigl(R^{-1}\mathcal J(v)\bigr)
		=\e^{-s}R B_{\rm ext}\partial_x B_{\rm ext}
		\qquad\text{in }\mathscr D'(S).
	\end{equation}

	We next pass from $(s,y)\in S$ to $(\xi,y)\in S\cap\{\sigma\xi>0\}$ via $\xi=\sigma\e^s$.
	Since $\partial_s\xi=\sigma\e^s$, $\sigma^2=1$, and $B_{\rm ext}\partial_x B_{\rm ext}$ is odd in $x$, we have
	\begin{equation*}
		\begin{gathered}
			\partial_y U(\sigma\e^s,y)=\sigma\e^s\partial_y v(s,y),\qquad
			\e^{2s}\mathcal J(v)(s,y)=\bigl(U^2\partial_\xi U\bigr)(\sigma\e^s,y),\\
			(B_{\rm ext}\partial_x B_{\rm ext})\bigl(U(\sigma\e^s,y),y\bigr)
			=\sigma\,(B_{\rm ext}\partial_x B_{\rm ext})\bigl(\e^s v(s,y),y\bigr).
		\end{gathered}
	\end{equation*}
	For any $\widetilde\zeta\in C_c^\infty(S\cap\{\sigma\xi>0\})$, set $\zeta(s,y):=\sigma\e^{2s}\widetilde\zeta(\sigma\e^s,y)\in C_c^\infty(S)$, which satisfies
	\begin{equation*}
		\partial_y\zeta(s,y)=\sigma\e^{2s}(\partial_y\widetilde\zeta)(\sigma\e^s,y),\qquad
		(\partial_s-2)\zeta(s,y)=\e^{3s}(\partial_\xi\widetilde\zeta)(\sigma\e^s,y).
	\end{equation*}
	Testing~\eqref{Deq} against $\zeta$ and changing variables to $\xi=\sigma\e^s$, we conclude that $U$ solves~\eqref{eq:Codazzi_U} on $S\cap\{\sigma\xi>0\}$ for $j=1,2$, and hence on $S\cap\{\xi\ne0\}$.

	To verify~\eqref{eq:Codazzi_U} across $\{\xi=0\}$, we now denote $R(\xi,y):=R[U](\xi,y)$ and evaluate $B_{\rm ext},\partial_x B_{\rm ext}$ at $(U(\xi,y),y)$.
	By the proof of Lemma~\ref{lem:core-map}, $1/2\le R\le2$ on $S\cap\{\xi\ne0\}$, and Step~1 implies
	\begin{equation}
		\label{quadbd}
		|R\partial_y U|\le C|\xi|,\qquad
		\left|\eta^2U^2R^{-1}\partial_\xi U\right|\le C|\xi|^2
		\qquad\text{on }S\cap\{\xi\ne0\}.
	\end{equation}
	Fix $\zeta\in C_c^\infty(S)$, and for $r>0$ choose a smooth cutoff $\chi_r\in C^\infty(\R)$ satisfying
	$0\le\chi_r\le1$, $\chi_r=0$ on $[-r,r]$, $\chi_r=1$ on $\R\setminus(-2r,2r)$, and $|\chi_r'|\le C/r$.
	Testing~\eqref{eq:Codazzi_U} on $S\cap\{\xi\ne0\}$ against $\chi_r\zeta\in C_c^\infty(S\cap\{\xi\ne0\})$, we obtain
	\begin{equation}
		\label{diseq}
		\begin{aligned}
			&\quad\int_S\chi_r\left(R\partial_y U\,\partial_y\zeta
			+\eta^2U^2R^{-1}\partial_\xi U\,\partial_\xi\zeta
			+R B_{\rm ext}\partial_xB_{\rm ext}\,\zeta\right)\,\dd\xi\,\dd y\\
			&=-\int_S\chi_r'\eta^2U^2R^{-1}\partial_\xi U\,\zeta\,\dd\xi\,\dd y .
		\end{aligned}
	\end{equation}
	Using the quadratic bound in \eqref{quadbd}, we estimate the right-hand side by
	\begin{equation*}
		\left|\int_S\chi_r'\eta^2U^2R^{-1}\partial_\xi U\,\zeta\,\dd\xi\,\dd y\right|
		\le\frac{C\|\zeta\|_\infty}{r}\int_{-b}^b\int_{r<|\xi|<2r}|\xi|^2\,\dd\xi\,\dd y
		\le C\|\zeta\|_\infty r^2\rightarrow0
	\end{equation*}
	as $r\downarrow0$. Passing to the limit $r\downarrow0$ in~\eqref{diseq} by the dominated convergence theorem, we conclude that~\eqref{eq:Codazzi_U} holds in $\mathscr D'(S)$.

	\medskip\noindent\textit{Step~3. Bi-Lipschitz coordinate map and limits at the axis.}
	For $(\xi_i,y_i)\in(-1,1)\times[-b,b]$, $i=1,2$, set $x_i:=U(\xi_i,y_i)$.
	By~\eqref{eq:center-horizontal-increments} and the bound $|\partial_y U|\le C$ on $(-1,1)\times[-b,b]$,
	\begin{equation*}
		\begin{aligned}
			|x_1-x_2|&\le C\bigl(|\xi_1-\xi_2|+|y_1-y_2|\bigr),\\
			\frac a2|\xi_1-\xi_2|
			&\le |U(\xi_1,y_1)-U(\xi_2,y_1)|
			\le |x_1-x_2|+C|y_1-y_2|.
		\end{aligned}
	\end{equation*}
	Hence $\Phi(\xi,y)=(U(\xi,y),y)$ is bi-Lipschitz on $(-1,1)\times[-b,b]$.
	Moreover, setting $(\xi_1,\xi_2)=(-1,0)$ and $(0,1)$ in~\eqref{eq:center-horizontal-increments} with $U(0,y)=0$ shows that
	\begin{equation*}
		U(-1,y)\le-\frac a2<\frac a2\le U(1,y)
		\qquad\text{for all }y\in[-b,b].
	\end{equation*}
	By continuity and strict monotonicity of $\xi\mapsto U(\xi,y)$, for every $(x,y)\in\Omega_c$ there exists a unique $\xi\in(-1,1)$ such that $U(\xi,y)=x$, which proves $\Omega_c\subset\Phi\bigl((-1,1)\times(-b,b)\bigr)$.

	Finally, for $0<|\xi|\le1$, it follows from Step~1, \eqref{eq:center-density-decay}, and $|R-1|\le2|\ell|$ that
	\begin{equation*}
		\sup_{|y|\le b}|\partial_y U(\xi,y)|\le C|\xi|,\qquad
		\sup_{|y|\le b}|R[U](\xi,y)-1|\le C\lambda^2|\xi|^4,
	\end{equation*}
	and hence $\lim_{\xi\to0}(\partial_y U,R[U])(\xi,y)=(0,1)$ uniformly for $|y|\le b$.
	
	If in addition $\lim_{s\to-\infty}\varphi_j(s)=\tau_j$ for $j=1,2$, then for $\xi<0$ ($j=1$) and $\xi>0$ ($j=2$) with $s=\log|\xi|$, Step~1 and Corollary~\ref{cor:core-profile-limit} imply
	\begin{equation*}
		\|\partial_\xi U(\xi,\cdot)-z_{j,\tau_j}\|_{C[-b,b]}
		\le\|z_j+w_j(s,\cdot)-z_{j,\tau_j}\|_{C[-b,b]}
		+\|\partial_s w_j(s,\cdot)\|_{C[-b,b]}
		\rightarrow0
	\end{equation*}
	as $s\to-\infty$. This establishes the uniform one-sided limits of $\partial_\xi U$ as $\xi\to0^-$ and $\xi\to0^+$.
\end{proof}

For $j=1,2$, set
\[
 h_j(s):=z_j'(b)+\partial_y w_j(s,b)\qquad\text{for }s\in\R.
\]
By \eqref{eq:core-two-sided-U}, $\partial_y U(0,b)=0$,
\[
 \partial_y U(-\xi,b)=-\xi h_1(\log\xi)\quad \text{and}\quad
 \partial_y U(\xi,b)=\xi h_2(\log\xi) \qquad \text{for } \xi>0.
\]

\begin{corollary}\label{cor:core-data}
There exists a constant $C=C(\eta)>0$ such that, for $j=1,2$,
\[
 \|h_j\|_{C^{1,2/3}(\R)}\le C,\qquad
 \|h_j-\widetilde h_j\|_{C^{1,2/3}(\R)}
 \le C\|\varphi_j-\widetilde\varphi_j\|_{C^{1,2/3}(\R)},
\]
where $\widetilde h_j$ corresponds to another $\widetilde\varphi_j\in C^{1,2/3}(\R)$ satisfying $\|\widetilde\varphi_j\|_{C^{1,2/3}(\R)}\le\delta_1$.
\end{corollary}

\begin{proof}
	Fix $j\in\{1,2\}$. Since $b>1$ by Lemma~\ref{p:profiles} and $\supp\eta\subset[-1/20,1/20]$, we have $\eta\equiv0$ on $[b/2,b]$.
	Since $w_j-\varphi_j$ solves~\eqref{lzpro} with the data in~\eqref{eq:center-data-FG}, we have
	\begin{equation*}
		\partial_y^2 w_j=\partial_y^2(w_j-\varphi_j)=0
		\qquad\text{in }\mathscr D'\bigl(\R\times(b/2,b)\bigr).
	\end{equation*}
	For each $\zeta\in C_c^\infty((b/2,b))$, the function $s\mapsto\int_{b/2}^b w_j(s,y)\zeta''(y)\,\dd y$ is continuous on $\R$ because $w_j\in C^{1,2/3}(\overline S)$.
	Testing the equation above against $\chi(s)\zeta(y)$ for arbitrary $\chi\in C_c^\infty(\R)$ shows that this function vanishes identically on $\R$.
	Thus $y\mapsto w_j(s,y)$ is affine on $[b/2,b]$ for every $s\in\R$, and
	\begin{equation*}
		h_j(s)=z_j'(b)+\frac2b\left(w_j(s,b)-w_j(s,b/2)\right).
	\end{equation*}
	By the definition of $\mathscr X$  and $\|w_j\|_{\mathscr X}\le\varepsilon<a/4$, 
	\begin{equation*}
		\|h_j\|_{C^{1,2/3}(\R)}
		\le |z_j'(b)|+\frac4b\|w_j\|_{\mathscr X}
		\le |z_j'(b)|+\frac{a}{b}.
	\end{equation*}

	Let $\widetilde w_j$ be the fixed point for $\widetilde\varphi_j$ with the same $z_j$ and $\lambda$.
	By~\eqref{eq:center-map-bounds} and the choice of $\varepsilon,\lambda_3$ in Lemma~\ref{lem:core-branches},
	\begin{equation*}
		\begin{aligned}
			\|w_j-\widetilde w_j\|_{\mathscr X}
			&=\|\mathcal P_{\varphi_j}(w_j)-\mathcal P_{\widetilde\varphi_j}(\widetilde w_j)\|_{\mathscr X}\\
			&\le C_0\|\varphi_j-\widetilde\varphi_j\|_{C^{1,2/3}(\R)}
			+\frac12\|w_j-\widetilde w_j\|_{\mathscr X}.
		\end{aligned}
	\end{equation*}
	Subtracting the two formulas for $h_j$ and $\widetilde h_j$, we obtain
	\begin{equation*}
		\|h_j-\widetilde h_j\|_{C^{1,2/3}(\R)}
		\le\frac4b\|w_j-\widetilde w_j\|_{\mathscr X}
		\le\frac{8C_0}{b}\|\varphi_j-\widetilde\varphi_j\|_{C^{1,2/3}(\R)}.
	\end{equation*}
	Both bounds depend only on $\eta$ by Lemma~\ref{p:profiles} and $C_0=C_0(\eta)$.
\end{proof}

Write $h:=\partial_y U(\cdot,b)$ for the Neumann datum of $U$ at $y=b$, and note that $\partial_y U(\cdot,-b)=-h$ since $U$ is even in $y$.
For $\xi<0$ ($j=1$) and $\xi>0$ ($j=2$), differentiating $h(\xi)=\xi h_j(\log|\xi|)$, we obtain
\begin{equation}
	\label{hprime}
	h'(\xi)=h_j(\log|\xi|)+h_j'(\log|\xi|).
\end{equation}
Combined with $h(0)=0$, Corollary~\ref{cor:core-data} implies that there exists $C=C(\eta)>0$ such that
\[
|h(\xi)|\le C|\xi|\quad\text{for }\xi\in\R,\qquad
|h'(\xi)|\le C\quad\text{for }\xi\ne0.
\]
Hence $h$ is globally Lipschitz on $\R$ with $\|h'\|_\infty\le C(\eta)$.

\subsection{The cap region}\label{sec:cap-boundary}

By symmetry, we work on $\Omega_{\rm up}=(-a/2,a/2)\times(b,b+t_0)$.
We evaluate $A,\rho$ and their derivatives at $t=y-b$.
For $\lambda>0$, \eqref{eq:rectangle-metric}--\eqref{eq:rectangle-curvature} and~\eqref{eq:second-form-normalization} reduce the Gauss equation to
\begin{subequations}\label{eq:cap-strip-gc}
\begin{equation}\label{eq:cap-strip-gauss}
 LN-M^2=A^2(\rho')^2\quad\text{a.e. in }\Omega_{\mathrm{up}},
\end{equation}
and the Codazzi equations \eqref{eq:codazzi-smooth} become
\begin{equation}\label{eq:cap-strip-codazzi}
 \begin{cases}
 \partial_y L-\partial_x M=\dfrac{A'}{A}L+AA'N
     & \text{in }\mathscr{D}'(\Omega_{\mathrm{up}}),\\[5pt]
 \partial_y(AM)-\partial_x(AN)=0
     & \text{in }\mathscr{D}'(\Omega_{\mathrm{up}}).
 \end{cases}
\end{equation}
\end{subequations}
As in Section~\ref{sec:core-boundary}, we seek conjugate coordinates given by a bi-Lipschitz map $\Phi(\xi,y)=(U(\xi,y),y)$ on $(-1,1)\times(b,b+t_0)$ with $\partial_\xi U>0$ a.e.
The conjugacy condition $(\Phi^*\II)_{\xi y}=0$ and
\eqref{eq:cap-strip-gauss} imply
\begin{equation}\label{eq:cap-conjugate-gauss}
 M=-L\,\partial_y U,\qquad
 L(N+M\,\partial_y U)=A^2(\rho')^2
 \quad\text{a.e. in }\Phi^{-1}(\Omega_{\mathrm{up}}).
\end{equation}
Consequently,
\begin{equation}\label{eq:cap-pullback-forms}
 \begin{aligned}
 \Phi^*g&=A^2\bigl(\partial_\xi U\,\dd\xi+\partial_y U\,\dd y\bigr)^2+\dd y^2,\\
 \Phi^*\II&=\lambda L(\partial_\xi U)^2\,\dd\xi^2
       +\lambda(N+M\,\partial_y U)\,\dd y^2.
 \end{aligned}
\end{equation}
Applying \eqref{eq:codazzi-one-form-change} to
\eqref{eq:cap-strip-codazzi} and using \eqref{eq:cap-conjugate-gauss},
we obtain
\begin{equation}\label{eq:cap-transformed-fluxes}
 \begin{cases}
 \partial_y(L\,\partial_\xi U)
     =\bigl(A^{-1}A'L+AA'N\bigr)\partial_\xi U
     & \text{in }\mathscr{D}'(\Phi^{-1}(\Omega_{\mathrm{up}})),\\[5pt]
 \partial_y(AM\,\partial_\xi U)
     -\partial_\xi\bigl[A(N+M\,\partial_y U)\bigr]=0
     & \text{in }\mathscr{D}'(\Phi^{-1}(\Omega_{\mathrm{up}})).
 \end{cases}
\end{equation}
As in the center region, we define $R$ in conjugate coordinates and
prescribe its value at $y=b$ by
\[
 R(\xi,y):=\frac{(\Phi^*\II)_{\xi\xi}}{\lambda\sqrt{\det(\Phi^*g)}}
          =\frac{L\,\partial_\xi U}{A},\qquad R(\xi,b)=1.
\]
As a consequence, \eqref{eq:cap-transformed-fluxes} becomes
\begin{equation}\label{eq:cap-density-derivative}
 \begin{cases}
 \partial_y(A^2R\,\partial_y U)
   +\partial_\xi\bigl(A^2(\rho')^2R^{-1}\partial_\xi U\bigr)=0
      & \text{in }\mathscr{D}'(\Phi^{-1}(\Omega_{\mathrm{up}})),\\[4pt]
 \partial_y(R^2)=(A^2)'\bigl((\rho')^2(\partial_\xi U)^2+R^2(\partial_y U)^2\bigr)
      & \text{in }\mathscr{D}'(\Phi^{-1}(\Omega_{\mathrm{up}})).
 \end{cases}
\end{equation}

We first seek a positive solution $R=R[U]$ of the second equation of \eqref{eq:cap-density-derivative}.
For almost every $\xi$, using variation of constants with $R(\xi,b)=1$, we have
\begin{equation}\label{eq:cap-density-integral}
 \begin{aligned}
 R[U](\xi,y)^2
 &=\exp\Bigl(\int_b^y (A^2)'(\sigma-b)(\partial_y U(\xi,\sigma))^2\,\dd\sigma\Bigr)\\
 &\quad+\int_b^y
   \exp\Bigl(\int_\tau^y (A^2)'(\sigma-b)(\partial_y U(\xi,\sigma))^2\,\dd\sigma\Bigr)\\
 &\qquad\qquad{}\times
   (A^2)'(\tau-b)[\rho'(\tau-b)]^2(\partial_\xi U(\xi,\tau))^2\,\dd\tau.
 \end{aligned}
\end{equation}
For almost every $(\xi,y)\in\Phi^{-1}(\Omega_{\mathrm{up}})$,
we recover the coefficients at $x=U(\xi,y)$ by
\begin{equation}\label{eq:cap-recovery}
 L=\frac{AR[U]}{\partial_\xi U},\qquad
 M=-L\,\partial_y U,\qquad
 N=L(\partial_y U)^2+\frac{A(\rho')^2\,\partial_\xi U}{R[U]}.
\end{equation}

For smooth $U$ and $R=R[U]>0$, the first equation of
\eqref{eq:cap-density-derivative} gives
\[
 \partial_y^2 U+(\rho')^2\partial_\xi^2 U=F[U],
\]
where
\[
 F[U]:=(\rho')^2(1-R^{-2})\partial_\xi^2 U
 -\partial_y\log(A^2R)\,\partial_y U+(\rho')^2 R^{-3}(\partial_\xi R)\,\partial_\xi U.
\]
For $|\xi|<3$, we use \eqref{eq:cap-density-integral} to define $R[U]$.
With the cutoff $\theta$ used in~\eqref{Bext}, define
\[
 F_{\rm ext}[U](\xi,y):=
 \begin{cases}
 \theta(3\xi)F[U](\xi,y) & \text{if }|\xi|<3,\\
 0 & \text{if }|\xi|\ge3.
 \end{cases}
\]
Then $F_{\rm ext}[U]=F[U]$ for $|\xi|\le1$.
Let $h\colon\R\to\R$ be a Lipschitz function with $h(0)=0$.
For a given $\beta\in\R$, we seek a function $U$
satisfying the auxiliary mixed boundary value problem
\begin{equation}\label{eq:cap-bvp}
 \begin{cases}
 \partial_y^2 U+(\rho')^2\partial_\xi^2 U=F_{\rm ext}[U]
     & \text{a.e. in }\R\times(b,b+t_0),\\[3pt]
 \partial_y U=h(\xi) & \text{on }\R\times\{b\},\\
 U=a\xi+\beta & \text{on }\R\times\{b+t_0\}.
 \end{cases}
\end{equation}
We will normalize $U(0,b)=0$ by shifting $U$ and $\beta$ by the same constant.

When $\lambda=0$, we have $A=R=1$ and $F_{\rm ext}[U]=0$.
For each $\beta\in\R$, we construct a solution $U^0$ to
\begin{equation}\label{eq:linear-cap-bvp}
 \begin{cases}
 \partial_y^2 U^0+(\rho')^2\partial_\xi^2 U^0=0
     & \text{in }\R\times(b,b+t_0),\\[3pt]
 \partial_y U^0=h(\xi) & \text{on }\R\times\{b\},\\
 U^0=a\xi+\beta & \text{on }\R\times\{b+t_0\}.
 \end{cases}
\end{equation}
For $\lambda>0$, we seek a solution of the form $U=U^0+U^1$, where
the correction $U^1$ satisfies homogeneous boundary conditions.
Since $\rho'(y-b)>0$ for $y>b$, we subtract \eqref{eq:linear-cap-bvp}
from \eqref{eq:cap-bvp} and divide the interior equation by $(\rho')^2$ to obtain
\begin{equation}\label{eq:cap-correction-y}
 \begin{cases}
 \partial_\xi^2 U^1+(\rho')^{-2}\partial_y^2 U^1
      =(\rho')^{-2}F_{\rm ext}[U^0+U^1]
      &\text{a.e. in }\R\times(b,b+t_0),\\[3pt]
 \partial_y U^1=0 &\text{on }\R\times\{b\},\\
 U^1=0 &\text{on }\R\times\{b+t_0\}.
 \end{cases}
\end{equation}

\medskip\noindent
We first study the linear problem \eqref{eq:linear-cap-bvp}.
\begin{proposition}\label{p:cap-linear}
Let $h\colon\R\to\R$ be Lipschitz. For each $\beta\in\R$,
\eqref{eq:linear-cap-bvp} has a unique solution
\[
 U^0\in C^1(\R\times[b,b+t_0])\cap C^\infty(\R\times(b,b+t_0])
\]
satisfying that
for any $y \in (b,b+t_0)$,
\[
 \begin{aligned}
 \|\partial_\xi U^0(\cdot,y)-a\|_{L^\infty(\mathbb{R})}
   &\le (b+t_0-y)\|h'\|_{L^\infty(\mathbb{R})},\\
 \|\partial_y U^0(\cdot,y)-h\|_{L^\infty(\mathbb{R})}
   &\to 0 \quad \text{as }y\to b,\\
 \|\partial_\xi\partial_y U^0(\cdot,y)\|_{L^\infty(\mathbb{R})}
   &\le \|h'\|_{L^\infty(\mathbb{R})},\\
 \rho(y-b)\|\partial_\xi^2 U^0(\cdot,y)\|_{L^\infty(\mathbb{R})}
   &\le C(t_0)\|h'\|_{L^\infty(\mathbb{R})}.
 \end{aligned}
\]
\end{proposition}
\begin{proof}
Set $t=y-b$ and let $v(\xi,t)=\partial_y U^0(\xi,b+t)$.
If $U^0$ is a classical solution to \eqref{eq:linear-cap-bvp}, then $v$ satisfies
\begin{equation}\label{eq:cap-normal-bvp}
 \begin{cases}
 \partial_t\bigl((\rho'(t))^{-2}\partial_t v\bigr)+\partial_\xi^2v=0
    &\text{in }\R\times(0,t_0),\\
 v=h(\xi)&\text{on }\R\times\{0\},\\
 \partial_t v=0&\text{on }\R\times\{t_0\}.
 \end{cases}
\end{equation}
We will look for a solution $v(\xi,t)$ to \eqref{eq:cap-normal-bvp}. Once we solve \eqref{eq:cap-normal-bvp}, we set
\begin{equation}\label{eq:cap-recover-U0}
 U^0(\xi,b+t)=a\xi+\beta-\int_t^{t_0}v(\xi,\tau)\,\dd\tau .
\end{equation}

\medskip\noindent\textit{Step~1. Construct approximate solutions.}
Without loss of generality, we assume $h(0) = 0$, $M=\|h'\|_{L^\infty(\mathbb{R})}$. For each integer $k>1/t_0$, extend $h|_{[-k,k]}$
to a $4k$-periodic function $h_k$ on $[-2k,2k]$, with
 $\|h_k'\|_{L^\infty(\mathbb{R})}\le M$ and $\|h_k\|_{L^\infty(\mathbb{R})}\le kM$.
On the periodic cylinder $D_k=(\R/(4k\Z))\times(1/k,t_0)$, consider
\begin{equation}\label{eq:cap-normal-bvp-k}
 \begin{cases}
 \partial_t\bigl((\rho'(t))^{-2}\partial_t v_k\bigr)+\partial_\xi^2v_k=0
    &\text{in }D_k,\\
 v_k=h_k(\xi)&\text{on }\{t=1/k\},\\
 \partial_t v_k=0&\text{on }\{t = t_0\}.
 \end{cases}
\end{equation}
Let $H_k = \{v \in H^1(D_k) \mid v(\xi,1/k) = h_k(\xi) \text{ in the trace sense}\}$, and let $v_k$ be the minimizer of the functional
\[
 I_k[v] \coloneqq \int_{D_k}\bigl((\rho'(t))^{-2}|\partial_t v|^2+|\partial_\xi v|^2\bigr)
    \,\dd\xi\,\dd t
\]
over $H_k$. Since $(\rho'(t))^{-2} \ge c_k > 0$ in $D_k$, the minimizer is uniquely determined by Poincar\'e's inequality, and $v_k$ is a weak solution to~\eqref{eq:cap-normal-bvp-k}. Because~\eqref{eq:cap-normal-bvp-k} is uniformly elliptic in $D_k$, we have $v_k \in C^\infty(D_k)$, and $v_k$ is smooth up to the upper boundary $\{ t = t_0\}$.

\medskip\noindent\textit{Step~2. Estimate $v_k$ and pass to the limit.}\@
By the maximum principle on $D_k$, since $\| h_k \|_{L^\infty(\mathbb{R})} \le kM$ and $\|h_k(\cdot+z) - h_k(\cdot)\|_{L^\infty(\mathbb{R})} \le M|z|$ for all $z \in \mathbb{R}$, we have
\[
 |v_k(\xi,t)|\le kM,\qquad |v_k(\xi+z,t)-v_k(\xi,t)|\le M|z| \qquad \text{for all }(\xi,t) \in D_k.
\]
Hence $\| \partial_\xi v_k \|_{L^\infty(D_k)} \le M$.
To compare $v_k$ with the lower boundary data, define the barrier function
\[
 m(t)=\int_0^t(t_0-\tau)[\rho'(\tau)]^2\,\dd\tau,\qquad
 w_1(\xi,t) = |\xi - \xi_0|^2 + 2m(t), \quad \xi_0 \in \mathbb{R}.
\]
Note that $0<m(t)<C(t_0)$ for $0<t<t_0$, and $w_1$ satisfies
\begin{equation}\label{eq:cap-barrier-1}
 \begin{cases}
 \partial_t\bigl((\rho'(t))^{-2}\partial_t w_1\bigr)+\partial_\xi^2w_1=0
    &\text{in }\mathbb{R} \times (0,t_0),\\
	w_1 \ge |\xi -\xi_0|^2 &\text{on }\{t=1/k\}, \\
 \partial_t w_1=0&\text{on }\{t = t_0\}.
 \end{cases}
\end{equation}
Extend $v_k$ and $h_k$ periodically to $\mathbb{R} \times [1/k,t_0]$. For each $\xi_0\in\R$, the function $\tilde{v}_k(\xi,t) := (v_k(\xi,t) - h_k(\xi_0))^2$ is a subsolution to the same equation:
\begin{equation*}
 \begin{cases}
 \partial_t\bigl((\rho'(t))^{-2}\partial_t \tilde{v}_k\bigr)+\partial_\xi^2 \tilde{v}_k \ge 0
    &\text{in }\mathbb{R} \times (1/k,t_0),\\
	\tilde{v}_k \le M^2|\xi -\xi_0|^2 &\text{on }\{t=1/k\}, \\
 \partial_t \tilde{v}_k=0&\text{on }\{t = t_0\}.
 \end{cases}
\end{equation*}
Since $\|v_k\|_{L^\infty(D_k)} + \|h_k\|_{L^\infty(\mathbb{R})} \le 2kM$, we have $\tilde{v}_k \le 4k^2M^2 \le M^2 w_1$ on $\{\xi=\pm R_0\}$ whenever $R_0 \ge |\xi_0|+2k$. Applying the maximum principle to $\tilde{v}_k - M^2w_1$ on $(-R_0,R_0) \times (1/k,t_0)$ and letting $R_0\to\infty$, we obtain
\begin{equation}\label{eq:cap-square-barrier}
 |v_k(\xi,t)-h_k(\xi_0)|^2
 \le M^2\bigl((\xi-\xi_0)^2+2m(t)\bigr) \qquad \text{for all }(\xi,t) \in \R \times (1/k,t_0).
\end{equation}
Taking $\xi_0=\xi \in [-k,k]$ in \eqref{eq:cap-square-barrier} gives
$|v_k(\xi,t) - h(\xi)|\le M\sqrt{2m(t)}$. For $R\gg1$ and $0<\varepsilon<t_0/2$, the functions $v_k$ with $k>\max\{R,1/\varepsilon\}$ are uniformly bounded on $(-R,R)\times(\varepsilon,t_0]$. Since they satisfy the same uniformly elliptic equation with $\partial_t v_k=0$ on $\{t=t_0\}$, they are uniformly bounded in $C^m((-R/2,R/2) \times (2\varepsilon, t_0])$ for every $m\ge 1$. Consequently, after passing to a subsequence,
\begin{equation*}
	v_k \to v \quad \text{in } C^\infty_{\loc} (\mathbb{R} \times (0,t_0]),
\end{equation*}
and $v$ satisfies
\begin{equation}\label{eq:cap-v-bounds}
 |\partial_\xi v(\xi,t)|\le M,\qquad
 |v(\xi,t)-h(\xi) |\le M\sqrt{2m(t)} \qquad \text{for all }(\xi,t) \in \mathbb{R} \times (0,t_0).
\end{equation}
Thus $v$ extends continuously to $t=0$ with trace $h$ and solves
\eqref{eq:cap-normal-bvp} in the classical sense.

\medskip\noindent\textit{Step~3. Estimates.}
Defining $U^0$ by~\eqref{eq:cap-recover-U0}, we obtain $U^0\in C^1(\R\times[b,b+t_0])\cap C^\infty(\R\times(b,b+t_0])$ solving~\eqref{eq:linear-cap-bvp}.
By the estimates for $v$ in~\eqref{eq:cap-v-bounds}, for $b<y\le b+t_0$,
\begin{equation}\label{eq:cap-data-bounds}
 \begin{aligned}
 \|\partial_\xi U^0(\cdot,y)-a\|_{L^\infty(\mathbb{R})}&\le (b+t_0-y)M,\qquad
 \|\partial_\xi\partial_y U^0(\cdot,y)\|_{L^\infty(\mathbb{R})}\le M,\\
 \|\partial_y U^0(\cdot,y) -h \|_{L^\infty(\mathbb{R})} &\le M\sqrt{2m(y-b)}.
 \end{aligned}
\end{equation}
Let $w_2(\xi,y) := \partial_\xi U^0(\xi,y)-a$, and fix $\varepsilon\in(0,\min\{1/2,t_0/2\})$ sufficiently small. For any $\xi_0 \in \mathbb{R}$ and $0<y_0-b<\varepsilon$, rescale $w_2$ near $(\xi_0,y_0)$ by
\[
 \tilde{w}_2(\tilde{\xi},\tilde{y}) \coloneqq w_2\bigl(\xi_0 + \rho(y_0-b)\tilde{\xi},\,y_0 + (y_0-b)^2\tilde{y}\bigr).
\]
Then $\tilde{w}_2$ is uniformly bounded on $[-1,1]^2$ by~\eqref{eq:cap-data-bounds} and satisfies
\begin{equation*}
	\partial_{\tilde{y}}^2 \tilde{w}_2 + \left( \frac{y_0-b}{y_0 -b + (y_0-b)^2\tilde{y}} \right)^4 \left( \frac{\rho(y_0 -b + (y_0-b)^2\tilde{y})}{\rho(y_0-b)} \right)^2\partial_{\tilde{\xi}}^2 \tilde{w}_2 = 0 \quad \text{in }(-1,1)^2.
\end{equation*}
In the rescaled equation, the coefficient of $\partial_{\tilde{\xi}}^2$ is
uniformly bounded above and below by positive constants for $|\tilde{y}|<1$ and $0<y_0-b<\varepsilon$. By the interior gradient estimate,
\[
 |\partial_{\tilde{\xi}}\tilde{w}_2(0,0)| \le C \| \tilde{w}_2\|_{L^\infty((-1,1)^2)} \le Ct_0 M.
\]
Scaling back, we obtain
\begin{equation}\label{eq:cap-second-derivative-estimate}
	\left| \rho(y_0-b)\partial_{\xi}^2 U^0(\xi_0,y_0) \right| \le Ct_0M
\end{equation}
for every $\xi_0 \in \mathbb{R}$ and $0<y_0-b<\varepsilon$.
For $b+\varepsilon\le y_0<b+t_0$, interior and Dirichlet boundary
estimates with $w_2(\cdot,b+t_0)=0$ yield
\[
\|\partial_{\xi}w_2 \|_{L^\infty(\{y\ge b+\varepsilon\})} \le C(t_0,\varepsilon) \| w_2\|_{L^\infty(\{y\ge b+\varepsilon/2\})} \le C(t_0,\varepsilon) M.
\]
Combining this with~\eqref{eq:cap-second-derivative-estimate}, we obtain $\rho(y-b)|\partial_\xi^2 U^0(\xi,y)|\le C(t_0)M$ throughout the strip.

\medskip\noindent\textit{Step~4. Uniqueness.}
Let $u$ be the difference of two solutions of \eqref{eq:linear-cap-bvp} satisfying the stated estimates.
Then $\partial_y u(\cdot,b)=0$, $u(\cdot,b+t_0)=0$, and the bound on $\partial_\xi u$ gives
$|u(\xi,y)|\le C(1+|\xi|)$ uniformly in $y$. For $\varepsilon>0$, set
\[
 w_3(\xi,y)=\varepsilon\left(1+\xi^2+b+t_0-y
       +C_0\int_y^{b+t_0}(\tau-b)\,\dd\tau\right),
 \qquad C_0>2\|\rho'\|_{L^\infty(0,t_0)}^2.
\]
Since $\partial_y^2 w_3+(\rho')^2\partial_\xi^2 w_3
=\varepsilon(2(\rho')^2-C_0)<0$, neither $u-w_3$ nor $-u-w_3$ can attain an interior maximum.
On $y=b$, the inward derivative $\partial_y(\pm u-w_3)=\varepsilon>0$ also excludes a maximum.
Both functions are nonpositive at the top and on $\xi=\pm R$ for all sufficiently large $R$.
Thus $|u|\le w_3$ throughout the strip. Letting $\varepsilon\downarrow0$ gives $u\equiv0$.
\end{proof}
For the Neumann data from the center region, we can also estimate the
difference of $\partial_\xi U^0(\cdot,b)$.
\begin{lemma}\label{lem:log-trace}
Let $0<t_0\le1/2$ and $h_1,h_2\in C^{1,2/3}(\R)$. For $\xi>0$, set
\[
 h(-\xi)=-\xi h_1(\log\xi),\qquad h(0)=0,\qquad h(\xi)=\xi h_2(\log\xi).
\]
For $0<r\le1$, the solution $U^0$ of Proposition~\ref{p:cap-linear} satisfies
\[
 \begin{aligned}
 \|\partial_\xi U^0(\e^{-r}\,\cdot,b)-\partial_\xi U^0(\cdot,b)\|_\infty
 &\le Ct_0 r^{2/3}\max_{j=1,2}\|h_j\|_{C^{1,2/3}(\R)},
 \end{aligned}
\]
where $C$ is independent of $t_0$ and $r$.
\end{lemma}
\begin{proof}
\setlength{\abovedisplayskip}{6pt plus 1pt minus 1pt}
\setlength{\belowdisplayskip}{6pt plus 1pt minus 1pt}
\setlength{\belowdisplayshortskip}{5pt plus 1pt minus 1pt}
Fix $0<r\le1$ and put
$M=\|h'\|_\infty$ and $M_*=\max_{j=1,2}\|h_j\|_{C^{1,2/3}(\R)}$.
Note that $h'(\xi)=(h_j+h_j')(\log|\xi|)$, with $j=1$ for $\xi <0$ and $j=2$ for $\xi>0$.
Since $\log|\e^{-r}\xi|=\log|\xi|-r$,
\[
 M\le2M_*,\qquad
 \|h'(\e^{-r}\,\cdot)-h'\|_{L^\infty}\le 2M_*r^{2/3}.
\]
Set $t=y-b$ and $w(\xi,t)=a\xi+\beta-U^0(\xi,b+t)$. Then $w \in C^1(\mathbb{R}\times[0,t_0])\cap C^\infty(\mathbb{R}\times(0,t_0])$, with $w(\xi,t_0)=0$ and $\partial_t w(\xi,0)=-h(\xi)$. Moreover, $w$ satisfies
\begin{equation}\label{eq:cap-eqn-of-w}
	\partial_{t}^2 w + [\rho'(t)]^2 \partial_{\xi}^2 w = 0 \quad \text{in } \mathbb{R} \times (0,t_0).
\end{equation}
We want $\rho(T_r(t))=\e^{-r}\rho(t)$ so that $\rho$ and $\xi$ scale together. This gives $1/T_r(t)=1/t+r$ for $t>0$. Set
\[
 T_r(t)=\frac{t}{1+rt},\qquad
 w_r(\xi,t)=\e^r(1+rt)\,w(\e^{-r}\xi,T_r(t)).
\]
It is easy to verify that $w_r$ satisfies \eqref{eq:cap-eqn-of-w}.
For $w_r - w$, we have
\[
 \partial_\xi (w_r-w)(\xi,0)
 =\partial_\xi U^0(\xi,b)-\partial_\xi U^0(\e^{-r}\xi,b).
\]
It therefore suffices to estimate $\partial_\xi(w_r-w)(\xi,0)$.
By \eqref{eq:cap-data-bounds},
$\|\partial_\xi w(\cdot,t)\|_{L^\infty(\mathbb{R})}\le(t_0-t)M$ for every $0\le t\le t_0$. In particular,
$\partial_\xi w(\cdot,t_0)=0$, so at the top we have
\[
 \|\partial_\xi (w_r-w)(\cdot,t_0)\|_{L^\infty(\mathbb{R})}
 \le(1+rt_0)\bigl(t_0-T_r(t_0)\bigr)M=rt_0^2M.
\]
At the bottom, we have the Neumann boundary condition
\[
 \partial_t (w_r-w)(\xi,0)
 =h(\xi)-\e^r h(\e^{-r}\xi)+r\e^r w(\e^{-r}\xi,0).
\]
Since $\|\partial_\xi w(\cdot,0)\|_\infty\le t_0M$, the Neumann boundary value is Lipschitz, with
\begin{equation*}
	\| h'(\cdot)- h'(\e^{-r}\cdot) + r\partial_\xi w(\e^{-r}\cdot,0) \|_{L^\infty(\mathbb{R})} \le 2M_* r^{2/3}+rt_0M.
\end{equation*}
Since the bottom datum $\partial_t(w_r-w)(\cdot,0)$ is only known to be Lipschitz, we use difference quotients.
For $d\ne0$, set
\[
 W_d(\xi,t)=\frac{(w_r-w)(\xi+d,t)-(w_r-w)(\xi,t)}{d}.
\]
Then $W_d$ satisfies \eqref{eq:cap-eqn-of-w} and is bounded by
$\|\partial_\xi (w_r-w)(\cdot,t)\|_{L^\infty(\mathbb{R})} \le C(t_0)M$ on $\mathbb{R}\times [0,t_0]$, while
\begin{equation*}
	\| \partial_t W_d(\cdot,0) \|_{L^\infty(\mathbb{R})} \le \| \partial_\xi \partial_t (w_r-w)(\cdot,0) \|_{L^\infty(\mathbb{R})} \le 2M_* r^{2/3} + rt_0M.
\end{equation*}
The bounds are uniform for $d \neq 0$.
We claim that for any $(\xi,t) \in \mathbb{R} \times(0,t_0)$,
\[
 |W_d(\xi,t)|\le \|W_d(\cdot,t_0)\|_{L^\infty(\mathbb{R})}+(t_0-t)\|\partial_t W_d(\cdot,0)\|_{L^\infty(\mathbb{R})}.
\]
Indeed, as in the uniqueness proof of Proposition~\ref{p:cap-linear}, add $\varepsilon[1+\xi^2+(t_0-t)+C(t_0^2-t^2)]$ to the right-hand
side, with $C>\|\rho'\|_{L^\infty(0,t_0)}^2$. Subtracting this barrier from
$\pm W_d$ and applying the maximum principle on $(-R,R)\times (0,t_0)$ for sufficiently large $R>1$, we let $\varepsilon\downarrow0$
to prove the claim.
Setting $t=0$ and letting $d\to0$, we obtain
\[
 \|\partial_\xi (w_r-w)(\cdot,0)\|_\infty
 \le 2rt_0^2M+2t_0M_*r^{2/3} \le C t_0 M_* r^{2/3}.
\]
\end{proof}

In~\eqref{eq:cap-correction-y}, we use $\rho=\rho(t)$
from Section~\ref{subsec:ode} as the normal coordinate.
Since $t=y-b=(t_0^{-1}-\log\rho)^{-1}$ for $0<\rho<1$,
we have
\[
 \mathcal L:=\partial_\xi^2+(\rho')^{-2}\partial_y^2
 =\partial_\xi^2+\partial_\rho^2+\frac{1-2t}{\rho}\partial_\rho.
\]
Theorfore, it suffices to stufy
\begin{equation}\label{eq:cap-correction}
 \begin{cases}
 \mathcal L U^1=\mathcal N_h(U^1)&\text{a.e. in }\R\times(0,1),\\
 \partial_\rho U^1=0&\text{on }\R\times\{0\},\\
 U^1=0&\text{on }\R\times\{1\}.
 \end{cases}
\end{equation}
\begin{subequations}
Here $\mathcal N_h(U^1)=(\rho')^{-2}F_{\rm ext}[U^0+U^1]$.
As in the definition of $F_{\rm ext}$, we extend the right-hand side by zero for $|\xi|\ge 3$. Thus
\begin{equation}\label{eq:cap-source}
 \begin{aligned}
 \mathcal N_h(U^1)=\theta(3\xi)\bigl[
 (1-R^{-2})\partial_\xi^2 U
 -\partial_\rho\log(A^2R)\,\partial_\rho U+R^{-3}(\partial_\xi R)\,\partial_\xi U\bigr],
 \end{aligned}
\end{equation}
where $U=U^0+U^1$ and $R=R[U]$.
We evaluate $A$ and $\rho'$ at $t(\rho)$ and $U^0$ at $(\xi,b+t(\rho))$.
Since $\partial_y=\rho'\partial_\rho$, \eqref{eq:cap-density-integral} becomes
\begin{equation}\label{eq:cap-density-rho}
 \begin{aligned}
 R[U](\xi,\rho)^2
 &=\exp\Bigl(\int_0^\rho
 [\partial_\rho(A^2)(\rho'\partial_\rho U)^2](\xi,\sigma)\,\dd\sigma\Bigr)\\
 &\quad+\int_0^\rho\exp\Bigl(\int_\tau^\rho
 [\partial_\rho(A^2)(\rho'\partial_\rho U)^2](\xi,\sigma)\,\dd\sigma\Bigr)
 [\partial_\rho(A^2)(\rho'\partial_\xi U)^2](\xi,\tau)\,\dd\tau .
 \end{aligned}
\end{equation}
\end{subequations}

\begin{lemma}\label{lem:cap-inverse}
Let $1<p<\infty$. If $t_0>0$ is sufficiently small depending only on $p$,
then for every $f\in L^p(\R\times(0,1))$, there is a unique solution
$U^1\in W^{2,p}(\R\times(0,1))$ to
\begin{equation}\label{eq:cap-U1}
 \begin{cases}
 \mathcal L U^1=f &\text{a.e. in }\R\times(0,1),\\
 \partial_\rho U^1=0 &\text{on }\R\times\{0\},\\
 U^1=0 &\text{on }\R\times\{1\}.
 \end{cases}
\end{equation}
Moreover, there is a positive constant $C$ depending only on $p$ such that
\[
 \|U^1\|_{W^{2,p}(\R\times(0,1))}
 \le C\|f\|_{L^p(\R\times(0,1))}.
\]
\end{lemma}
\begin{proof}
	Set $\mathcal{L}_0 := \partial_\xi^2 + \partial_\rho^2 + \frac{1}{\rho} \partial_\rho$. If $\tilde{u}(\xi,z) = u(\xi,|z|)$ on $\mathbb{R} \times \mathbb{R}^2$ is radially symmetric in $z$, then with $\rho = |z|$ we have
	\begin{equation*}
		\Delta \tilde{u}(\xi,z) = \mathcal{L}_0 u (\xi,\rho).
	\end{equation*}
	For any $f \in L^p(\mathbb{R}\times(0,1))$, we extend $f$ to $\tilde{f}$ on $\mathbb{R}\times B_1(0)$, with $B_1(0) \subset \mathbb{R}^2$, by
	\begin{equation*}
		\tilde{f}(\xi,z) := f(\xi,|z|).
	\end{equation*}
	Then $\tilde{f} \in L^p(\mathbb{R}\times B_1(0))$, and it is classical that there exists a unique solution $\tilde{u} \in W^{2,p}(\mathbb{R}\times B_1(0))$ to
	\begin{equation*}
		\begin{cases}
				\Delta \tilde{u} = \tilde{f} &\text{in } \mathbb{R} \times B_1(0),  \\
				\tilde{u} = 0 & \text{on } \mathbb{R} \times \partial B_1(0),
		\end{cases}
	\end{equation*}
	with $\| \tilde{u} \|_{W^{2,p}} \le C_p \| \tilde{f} \|_{L^p}$ for a constant $C_p$ depending only on $p$. By polar coordinates, we have
	\begin{equation*}
	\int_{\mathbb{R}\times(0,1)} |f|^p \, \dd\xi\,\dd\rho = \frac{1}{2\pi}\int_{\mathbb{R}\times B_1(0)} \frac{\left| \tilde{f} \right|^p}{|z|} \, \dd\xi\,\dd z .
	\end{equation*}
	The weight $w(\xi,z)=|z|^{-1}$ belongs to $A_p(\R^3)$ for every $1<p<\infty$.
	Choose $\chi\in C_c^\infty(B_1(0))$ equal to one on $B_{1/2}(0)$.
	Applying the weighted Calder\'on--Zygmund inequality~\cite[(1.2)]{Hytonen2012}
	to the zero extension of $\chi(z)\tilde u$ on $\R^3$, we obtain
	\[
	 \|D^2(\chi\tilde u)\|_{L^p(w)}
	 \le C_p\|\chi\tilde f+2\nabla\chi\cdot\nabla\tilde u+\tilde u\Delta\chi\|_{L^p(w)}
	 \le C_p\|\tilde f\|_{L^p(w)}.
	\]
	Indeed, $w\le2$ for $|z|\ge1/2$, so the unweighted estimate controls
	the terms involving derivatives of $\chi$ as well as $D^2\tilde u$ on $\{|z|\ge1/2\}$. Hence
	\begin{equation}\label{eq:cap-weighted-Lp}
	\int_{\mathbb{R}\times B_1(0)} \frac{\left| D^2 \tilde{u} \right|^p}{|z|} \, \dd\xi\,\dd z \le C_p \int_{\mathbb{R}\times B_1(0)} \frac{\big| \tilde{f} \big|^p}{|z|} \, \dd\xi\,\dd z .
	\end{equation}
	By uniqueness, $\tilde u$ is radial in $z$. Writing $\tilde u(\xi,z)=u(\xi,|z|)$, we have
	\[
	 |D^2\tilde u|^2=|D^2u|^2+|\rho^{-1}\partial_\rho u|^2
	 \qquad (\rho=|z|>0).
	\]
	Thus \eqref{eq:cap-weighted-Lp} bound $D^2u$ and $\rho^{-1}\partial_\rho u$
	in $L^p(\R\times(0,1))$. Since $u$ and $\partial_\xi u$ vanish at $\rho=1$,
	integration in $\rho$ gives
	\[
	 \|u\|_{W^{2,p}}+\|\rho^{-1}\partial_\rho u\|_{L^p}\le C_p\|f\|_{L^p}.
	\]
	For almost every $\xi$, $\partial_\rho u(\xi,\cdot)$ is continuous on $[0,1]$,
	so integrability of $|\rho^{-1}\partial_\rho u|^p$ forces its trace at $\rho=0$ to vanish.
	Consequently, $u$ solves
	\begin{equation*}
	\begin{cases}
		\mathcal L_0 u=f &\text{a.e. in }\R\times(0,1),\\
		\partial_\rho u =0 &\text{on }\R\times\{0\},\\
		u=0 &\text{on }\R\times\{1\}.
	\end{cases}
	\end{equation*}
	Conversely, if $v\in W^{2,p}$ solves this problem, Hardy's inequality gives
	$\|\rho^{-1}\partial_\rho v\|_{L^p}\le C_p\|\partial_\rho^2 v\|_{L^p}$.
	By the Hessian identity, the radial lift $\tilde v(\xi,z)=v(\xi,|z|)$ and its derivatives
	through order two off the axis belong to $L^p(\R\times B_1(0))$.
	These are weak derivatives on the entire cylinder by Fubini's theorem, since almost every
	line parallel to each coordinate axis misses $\{z=0\}$.
	Thus $\tilde v$ solves the same Dirichlet problem as $\tilde u$, proving uniqueness.

	Let $X=\{u\in W^{2,p}(\R\times(0,1)):\partial_\rho u(\cdot,0)=0,\ u(\cdot,1)=0\}$,
	equipped with the $W^{2,p}$ norm. We rewrite~\eqref{eq:cap-U1} in $X$ as
	\begin{equation*}
		U^1 = TU^1 \coloneqq u + \mathcal{L}_0^{-1}\left( \frac{2t}{\rho} \partial_\rho U^1 \right).
	\end{equation*}
	For $u_1, u_2 \in X$, we have
	\begin{equation*}
		\|  Tu_1 -Tu_2 \|_{X} \le 2C_p t_0 \left\|  \frac{1}{\rho} \partial_\rho u_1 - \frac{1}{\rho} \partial_\rho u_2\right\|_{L^p} \le 2C_p t_0 \| u_1 -u_2 \|_X .
	\end{equation*}
	The last inequality follows from $\partial_\rho u_i = 0$ on $\{\rho = 0\}$ and Hardy's inequality. Hence, when $2C_p t_0 \le 1/2$, the contraction mapping principle provides a unique solution $U^1$ with $(1-2C_pt_0) \| U^1 \|_X \le C_p \| f\|_{L^p}$.
\end{proof}
Let $D:=(-3,3)\times(0,1)$. For functions $v(\xi,\rho)$ defined in $D$, write
\[
 \|v\|_*:=\|\rho^{-2}v\|_{L^\infty(D)}
  +\|\rho^{-1}\partial_\rho v\|_{L^\infty(D)}+\|\partial_\xi v\|_{L^{12}(D)}.
\]
\begin{lemma}\label{lem:cap-density}
Let $h\colon\R\to\R$ be Lipschitz, $h(0)=0$ and let $U^0_h$ be given by
Proposition~\ref{p:cap-linear} with Neumann boundary value $h$. There exist constants $\lambda_4,C>0$
depending only on $t_0$ and  $\|h'\|_{L^\infty(\mathbb{R})}$
such that, for $0<\lambda<\lambda_4$ and $U^1(\xi,\rho) \in W^{2,12}(\R\times(0,1))$, with $\| U^1(\xi,\rho) \|_{W^{2,12}} \le 1$,
\eqref{eq:cap-density-rho} defines a positive function $R=R[U^0_h+U^1](\xi,\rho)$
on $(-3,3)\times[0,1]$ and
\[
 \|R^2-1\|_*+\|\mathcal N_h(U^1)\|_{L^{12}(D)}
 \le C\lambda^2.
\]
For two such pairs $(h,U^1)$ and $(\widetilde h,\widetilde U^1)$, let $C$ and $\lambda_4$ depend only on $t_0$ and a common Lipschitz bound for $h$ and $\widetilde h$. Then the corresponding
$R$ and $\widetilde R$ satisfy
\[
 \begin{aligned}
 \|R^2-\widetilde R^2\|_*+
 \|\mathcal N_h(U^1)-\mathcal N_{\widetilde h}(\widetilde U^1)\|_{L^{12}(D)}
 \le C\lambda^2
 \bigl(\|h'-\widetilde h'\|_{L^\infty(\mathbb{R})}+\|U^1-\widetilde U^1\|_{W^{2,12}(\mathbb{R}\times(0,1))}\bigr).
 \end{aligned}
\]
\end{lemma}
\begin{proof}
Since $\partial_y =\rho' \partial_{\rho}$, Proposition~\ref{p:cap-linear}
and \eqref{eq:cap-data-bounds} give, for any $(\xi,\rho) \in \mathbb{R}\times(0,1)$,
\[
 \begin{aligned}
 &\left( |\partial_\xi U^0-a|+|\rho'\partial_\rho U^0-h|+\rho'|\partial_\xi\partial_\rho U^0|
 +\rho|\partial_\xi^2 U^0| \right)(\xi,\rho) \le C(t_0)\|h'\|_{L^\infty(\mathbb{R})}.
 \end{aligned}
\]
For $U^1\in W^{2,12}(\mathbb{R}\times (0,1))$ with $\|U^1\|_{W^{2,12}}\le 1$, Sobolev embedding gives
\[
 \|\partial_\xi U^1\|_{L^{\infty}(\mathbb{R}\times (0,1))}+\|\partial_\rho U^1\|_{L^{\infty}(\mathbb{R}\times (0,1))} \le C.
\]
Since $h(0)=0$, we have $|h(\xi)|\le 3\|h'\|_\infty$ for $|\xi|<3$.
Thus, for $U=U^0_h+U^1$ on $D=(-3,3)\times(0,1)$, we obtain
\[
 \|\partial_\xi U\|_{L^\infty(D)}+\|\rho'\partial_\rho U\|_{L^\infty(D)}
 +\|\rho'\partial_\rho\partial_\xi U\|_{L^{12}(D)}
 +\|\rho\partial_\xi^2 U\|_{L^{12}(D)}
 \le C(t_0,\|h'\|_\infty).
\]
By Lemma~\ref{lem:ode-A}, $|\partial_\rho(A^2)|\le C_{t_0}\lambda^2\rho$.
Hence \eqref{eq:cap-density-rho} gives, for $(\xi,\rho)\in D$,
\begin{equation*}
  \begin{aligned}
  & \left| R^2(\xi,\rho) -1 \right|  \le \exp\left( C \lambda ^2 \rho^2 \right) (1+ C\lambda^2 \rho^2) -1, \\
  & \left| \partial_\rho (R^2) (\xi,\rho) \right| \le C\lambda^2\rho (|R^2(\xi,\rho)| + 1),
  \end{aligned}
\end{equation*}
where the constants $C$ depend only on $t_0$ and $\| h'\|_{L^\infty}$. Hence, when $\lambda < \lambda_4$ is sufficiently small, $\rho^{-2} |R^2-1| \le C \lambda^2 < 1/4$, and $|\rho^{-1} \partial_\rho R| \le C\lambda^2$.
Differentiating \eqref{eq:cap-density-rho} in $\xi$ and using
$|\partial_\rho(A^2)|\le C_{t_0}\lambda^2\rho$, we obtain
\begin{equation*}
  \|\partial_\xi(R^2)\|_{L^{12}(D)}
  \le C\lambda^2\left(\|\rho'\partial_\xi\partial_\rho U\|_{L^{12}(D)}
  +\|\rho\partial_\xi^2 U\|_{L^{12}(D)}\right).
\end{equation*}
Hence $\| \partial_\xi R \|_{L^{12}} \le C\lambda^2$ since $|R-1| \le C\lambda^2 \rho^2 \le 1/4$. To summarize, we have
\begin{equation*}
  \|R^2-1\|_* \le C\lambda^2
\end{equation*}
for every $\lambda < \lambda_4$, where $C$ and $\lambda_4$ depend on $t_0$ and $\| h' \|_{L^\infty}$.
Applying these estimates to the difference of the integrands gives
the stated bound for $\|R^2-\widetilde R^2\|_*$.

Since $\rho\partial_\rho U=t^2\rho'\partial_\rho U$, the preceding bounds on $U$
and the cutoff in \eqref{eq:cap-source} give
\[
 \begin{aligned}
 \|\mathcal N_h(U^1)\|_{L^{12}(D)}
 &\le C\Bigl(\|\rho^{-2}(1-R^{-2})\|_{L^\infty(D)}
       +\|\rho^{-1}\partial_\rho\log(A^2R)\|_{L^\infty(D)}
 +\|R^{-3}\partial_\xi R\|_{L^{12}(D)}\Bigr)\\
 &\le C\lambda^2.
 \end{aligned}
\]
Here $C$ depends only on $t_0$ and $\|h'\|_{L^\infty(\R)}$.
For two sets of data with a common Lipschitz bound, apply Proposition~\ref{p:cap-linear} to $a\xi+U_h^0-U_{\widetilde h}^0$ with Neumann datum $h-\widetilde h$.
Subtracting the products in~\eqref{eq:cap-source} and using $\rho\partial_\rho=t^2\rho'\partial_\rho$, we obtain
\[
 \|\mathcal N_h(U^1)-\mathcal N_{\widetilde h}(\widetilde U^1)\|_{L^{12}(D)}
 \le C\|R^2-\widetilde R^2\|_*
 +C\lambda^2\bigl(\|h'-\widetilde h'\|_{L^\infty(\R)}
            +\|U^1-\widetilde U^1\|_{W^{2,12}(\R\times(0,1))}\bigr).
\]
Combining this with the estimate for $\|R^2-\widetilde R^2\|_*$ completes the proof.
\end{proof}
Take $0<t_0<1/2$ as in Lemma~\ref{lem:cap-inverse} with $p=12$.
For $h$, $U^1$ and $\lambda$ as in Lemma~\ref{lem:cap-density},
consider the mixed boundary value problem
\begin{equation}\label{eq:cap-picard}
 \begin{cases}
 \mathcal L u=\mathcal N_h(U^1)&\text{a.e. in }\R\times(0,1),\\
 \partial_\rho u=0&\text{on }\R\times\{0\},\\
 u=0&\text{on }\R\times\{1\}.
 \end{cases}
\end{equation}
By Lemmas~\ref{lem:cap-inverse} and~\ref{lem:cap-density},
\eqref{eq:cap-picard} has a unique solution $u\in W^{2,12}(\R\times(0,1))$.
We set $\mathcal P_h(U^1):=u$. Thus \eqref{eq:cap-correction} is
equivalent to the fixed point problem
\[
 U^1=\mathcal P_h(U^1).
\]

\begin{lemma}\label{lem:cap-solvability}
  Let $h$ be Lipschitz on $\mathbb{R}$ with $h(0)=0$.
There exists $\lambda_5\in(0,\lambda_4]$ such that for $0<\lambda<\lambda_5$,
\eqref{eq:cap-correction} has a unique solution $U_h^1$ with
$\|U_h^1\|_{W^{2,12}(\R\times(0,1))}<1$.
\end{lemma}

\begin{proof}
Applying Lemma~\ref{lem:cap-inverse} to~\eqref{eq:cap-picard} and using Lemma~\ref{lem:cap-density}, we have, for $u,v \in W^{2,12}(\mathbb{R} \times (0,1))$ with $\|u\|_{W^{2,12}},\|v\|_{W^{2,12}}\le 1$,
\begin{equation*}
  \| \mathcal{P}_h(u) - \mathcal{P}_h(v) \|_{W^{2,12}} \le C \| \mathcal{N}_h(u) - \mathcal{N}_h(v) \|_{L^{12}} \le C \lambda^2 \|u-v\|_{W^{2,12}},
\end{equation*}
where $C$ depends only on $t_0$ and $\| h'\|_{L^\infty}$.
Choose $0<\lambda_5\le\lambda_4$ so that $C\lambda_5^2\le1/2$. Since
\begin{equation*}
	\| \mathcal{P}_h(0) \|_{W^{2,12}} \le C\lambda^2 < 1/2 \qquad \text{for } 0<\lambda < \lambda_5,
\end{equation*}
$\mathcal P_h$ is a contraction mapping on the closed unit ball of $W^{2,12}(\mathbb{R} \times (0,1))$, and hence admits a unique fixed point.
\end{proof}
\begin{corollary}\label{cor:cap-traces}
Let $h$, $\lambda < \lambda_5$ and $U_h^1$ be as in Lemma~\ref{lem:cap-solvability}. For $0<r\le1$,
\[
 \begin{aligned}
 \|U_h^1(\cdot,0)\|_{C^{1,5/6}(\R)} &\le C\lambda^2,\\
 \|\partial_\xi U_h^1(\e^{-r}\,\cdot,0)-\partial_\xi U_h^1(\cdot,0)\|_{L^\infty(\mathbb{R})}
 &\le C\lambda^2 r^{5/6}.
 \end{aligned}
\]
The constant $C$ depends only on $t_0$ and $\| h' \|_{L^\infty}$.
For two slopes $h,\widetilde h$ with $h(0)=\widetilde h(0)=0$ and a
common Lipschitz bound, both estimates hold for $U_h^1-U_{\widetilde h}^1$
with the right-hand sides multiplied by $\|h'-\widetilde h'\|_\infty$.
\end{corollary}
\begin{proof}
By Lemma~\ref{lem:cap-inverse} and Lemma~\ref{lem:cap-density}, on $\mathbb{R} \times (0,1)$,
\[
\| U_h^1 \|_{W^{2,12}} \le C \|\mathcal L U_h^1\|_{L^{12}} = C \| \mathcal{N}_h(U_h^1) \|_{L^{12}}\le C \lambda^2 .
\]
Sobolev embedding gives the first inequality.

For the second inequality, fix $0<r\le1$. For $|\xi|\le1$, the first inequality gives
\begin{equation*}
\left| \partial_\xi U_h^1(\e^{-r}\xi,0) - \partial_\xi U_h^1(\xi,0) \right| \le C\lambda ^2\left| \e^{-r}\xi -\xi \right|^{5/6} \le C\lambda^2 r^{5/6}.
\end{equation*}
For $|\xi| \ge 1$, the distance between $\xi$ and $\e^{-r}\xi$
can be large even when $r$ is small. We therefore first show that
$\xi U_h^1 \in W^{2,12}(\R\times(0,1))$. For $T\ge1$, set $m_T(\xi):=\xi\theta(\xi/T)$, where $\theta$ is the cutoff function in~\eqref{Bext}.
Then $\|m_T'\|_\infty+\|m_T''\|_\infty\le C$ uniformly in $T$.
Since $\mathcal N_h(U_h^1)$ vanishes for $|\xi|\ge4/3$ by
\eqref{eq:cap-source}, we have
\[
 \mathcal L(m_TU_h^1)
 =\xi\mathcal N_h(U_h^1)+2m_T'\partial_\xi U_h^1+m_T''U_h^1.
\]
The product $m_TU_h^1$ satisfies the homogeneous boundary conditions
in \eqref{eq:cap-correction}. Hence Lemma~\ref{lem:cap-inverse} gives
\[
 \|m_TU_h^1\|_{W^{2,12}}
 \le C\bigl(\|\mathcal N_h(U_h^1)\|_{L^{12}}+\|U_h^1\|_{W^{1,12}}\bigr)
 \le C\lambda^2.
\]
Since $m_T(\xi)=\xi$ for $|\xi|\le3T$, letting $T\to\infty$ yields
$\|\xi U_h^1\|_{W^{2,12}}\le C\lambda^2$. By Sobolev embedding and
$\xi\partial_\xi U_h^1=\partial_\xi(\xi U_h^1)-U_h^1$, it follows that
$\xi \partial_\xi U_h^1(\xi,0) \in C^{5/6}(\mathbb{R})$. Hence, for $|\e^r\xi|\ge1$,
\[
 \begin{aligned}
 |\partial_\xi U_h^1(\e^r\xi,0)-\partial_\xi U_h^1(\xi,0)|
 &\le \frac{|\e^r\xi\,\partial_\xi U_h^1(\e^r\xi,0)
             -\xi\,\partial_\xi U_h^1(\xi,0)|}{|\e^r\xi|}+\frac{|\e^r\xi-\xi|}{|\e^r\xi|}\,|\partial_\xi U_h^1(\xi,0)|\\
 &\le C\lambda^2\bigl(r^{5/6}|\e^r\xi|^{-1/6}+r\bigr)
 \le C\lambda^2r^{5/6}.
 \end{aligned}
\]
Replacing $\xi$ by $\e^{-r}\xi$ in this estimate gives the second inequality for every $|\xi|\ge1$.
Finally, subtracting the two equations in \eqref{eq:cap-correction}
and applying Lemmas~\ref{lem:cap-inverse} and~\ref{lem:cap-density} gives
\[
 \|U_h^1-U_{\widetilde h}^1\|_{W^{2,12}}
 \le C\lambda^2\|h'-\widetilde h'\|_\infty .
\]
Thus the preceding argument applies to
$U_h^1-U_{\widetilde h}^1$ and gives both estimates for the difference.
\end{proof}
\begin{proposition}\label{p:cap}
Fix $M>0$ and let $h\colon\R\to\R$ be Lipschitz with $h(0)=0$ and $\|h'\|_{L^\infty(\R)}\le M$.
Take $t_0>0$ sufficiently small depending only on $M,a$ and within the range of Lemma~\ref{lem:cap-inverse} for $p=12$.
Let $\lambda_5=\lambda_5(t_0,M,a)>0$ be as in Lemma~\ref{lem:cap-solvability}, decreased if necessary.
For $0<\lambda<\lambda_5$, let $U^0$ and $U^1=U^1_h$ be given by Proposition~\ref{p:cap-linear} and Lemma~\ref{lem:cap-solvability}, respectively, and set
\[
 U(\xi,y):=U^0(\xi,y)+U^1(\xi,\rho(y-b)), \qquad R = R[U].
\]
Then the function $U$ solves~\eqref{eq:cap-bvp} and satisfies
\[
 U\in C^1(\R\times[b,b+t_0])\cap W^{2,12}_{\loc}(\R\times(b,b+t_0)),
 \qquad \partial_\xi U\ge a/2 \quad \text{in } \R\times(b,b+t_0).
\]
By adding a constant to $\beta$ in \eqref{eq:cap-bvp}, we may assume $U(0,b) =0$, hence
\begin{equation}\label{eq:cap-base-trace-normalized}
 U(\xi,b)=U^0(\xi,b)-U^0(0,b)+U_h^1(\xi,0)-U_h^1(0,0)
 \qquad\text{for }\xi\in\R.
\end{equation}
With this normalization, the map $\Phi(\xi,y)=(U(\xi,y),y)$ is bi-Lipschitz on
$(-1,1)\times(b,b+t_0)$ and its image contains $\Omega_{\mathrm{up}}$.
\end{proposition}

\begin{proof}
Under the bound $\|h'\|_\infty\le M$, the estimates in Lemma~\ref{lem:cap-density} are uniform in $h$.
Thus $\lambda_5$ in the proof of Lemma~\ref{lem:cap-solvability} can be chosen independently of $h$.
By the estimate in the proof of Corollary~\ref{cor:cap-traces} and Sobolev embedding,
\[
 \|U^1\|_{C^1(\R\times[0,1])}
 \le C\|U^1\|_{W^{2,12}(\R\times(0,1))}\le C(t_0,M)\lambda^2.
\]
Together with Proposition~\ref{p:cap-linear}, this gives the stated regularity of $U$.
Since $\rho'(0)=0$, the correction has zero $y$-derivative at $y=b$.
Thus \eqref{eq:linear-cap-bvp} and \eqref{eq:cap-correction} give \eqref{eq:cap-bvp}.
Only derivatives of $U^0$ enter \eqref{eq:cap-source} and \eqref{eq:cap-density-rho}.
We may therefore subtract $U(0,b)$ from both $U^0$ and $\beta$, leaving $U^1$ unchanged.
This gives $U(0,b)=0$ and \eqref{eq:cap-base-trace-normalized}.

For $t_0<1$, direct integration gives $2m(t_0)=(1+t_0)/2<1$.
Since $h(0)=0$, \eqref{eq:cap-data-bounds} yields
$|\partial_y U^0(0,y)|\le M\sqrt{2m(t_0)}\le M$. Hence, for $b\le y\le b+t_0$,
\[
 \begin{aligned}
 |U(0,y)|&\le t_0M+\|\partial_\rho U^1\|_{L^\infty},\\
 \|\partial_\xi U(\cdot,y)-a\|_{L^\infty}
 &\le t_0M+\|\partial_\xi U^1\|_{L^\infty}.
 \end{aligned}
\]
Taking $t_0$ sufficiently small and then decreasing $\lambda_5$ if necessary,
we make both bounds at most $a/4$. Thus $\partial_\xi U\ge 3a/4$ and
\[
 U(-1,y)\le -a/2<a/2\le U(1,y).
\]
Since $\partial_y U$ is bounded for $|\xi|\le1$, the map
$\Phi(\xi,y)=(U(\xi,y),y)$ is bi-Lipschitz on $(-1,1)\times(b,b+t_0)$
and its image contains $\Omega_{\rm up}$.
\end{proof}

\subsection{Proof of Proposition~\ref*{p:gluing}}\label{sec:matching-joins}
Let $\varepsilon$, $\delta_1$, and $\lambda_3$ be as in Lemma~\ref{lem:core-branches}. We equip the boundary data space with the maximum norm,
\[
  \mathscr X_\partial :=\{\vec{\varphi} =(\varphi_1,\varphi_2): \varphi_j\in C^{1,2/3}(\R),\ j=1,2\},\qquad
  \|\vec{\varphi}\|_{\mathscr X_\partial} := \max_{j=1,2}\|\varphi_j\|_{C^{1,2/3}(\R)},
\]
and set
\[
  \overline{\mathscr B}_\partial(\delta_1) := \{\vec{\varphi}\in \mathscr X_\partial: \|\vec{\varphi}\|_{\mathscr X_\partial}\le \delta_1\}.
\]

For $0<\lambda<\lambda_3$ and $\vec{\varphi}=(\varphi_1,\varphi_2)\in\overline{\mathscr B}_\partial(\delta_1)$, let $U_{\rm c}$ be the center solution in Proposition~\ref{p:core-weak-gluing} and set $\Phi_{\rm c}(\xi,y):=(U_{\rm c}(\xi,y),y)$.
On $\Omega_c$, define $\II_{\rm c}$ by~\eqref{eq:second-form-normalization} and~\eqref{eq:core-recovery}.
Set $h:=\partial_y U_{\rm c}(\cdot,b)$.
By the evenness of $U_{\rm c}$ in $y$, Corollary~\ref{cor:core-data} and~\eqref{hprime}, we have
\[h(0)=0,\quad \partial_y U_{\rm c}(\cdot,-b)=-h,\quad \text{and}\quad \|h'\|_\infty\le C(\eta) 
\]
 uniformly for $\vec{\varphi}\in\overline{\mathscr B}_\partial(\delta_1)$.

By Proposition~\ref{p:cap}, we may therefore choose $t_1=t_1(\eta)\in(0,1/2]$ and, for each $0<t_0<t_1$, $\lambda_5=\lambda_5(\eta,t_0)>0$ independently of $\vec{\varphi}$.
For $0<\lambda<\min\{\lambda_3,\lambda_5\}$, let $U_{\rm cap}$ be the solution of~\eqref{eq:cap-bvp} constructed in Proposition~\ref{p:cap} with
\[
\partial_y U_{\rm cap}(\xi,b)=h(\xi),\qquad
U_{\rm cap}(\xi,b+t_0)=a\xi+\beta,\qquad
U_{\rm cap}(0,b)=0.
\]
Set $\Phi_{\rm cap}(\xi,y):=(U_{\rm cap}(\xi,y),y)$ and define $\II_{\rm cap}$ on $\Omega_{\rm up}$ by~\eqref{eq:second-form-normalization} and~\eqref{eq:cap-recovery}.

\begin{proof}[Proof of Proposition~\ref{p:gluing}]
	\textit{Step~1. Fixed point of the boundary matching map.}
	For $j=1,2$ put $\sigma_j=(-1)^j$. Define
    $\mathcal A\colon\overline{\mathscr B}_\partial(\delta_1)\to\mathscr X_\partial$ by
    \begin{equation}\label{eq:cap-return-v2}
        \mathcal A_j[\vec{\varphi}](s)
        :=\sigma_j\e^{-s}U_{\rm cap}(\sigma_j\e^s,b)-a,\qquad s\in\R.
    \end{equation}
    By Proposition~\ref{p:core-weak-gluing} and the normalization at $\xi=0$,
    $\vec{\varphi}=\mathcal A[\vec{\varphi}]$ if and only if
	\begin{equation}\label{eq:match-cap-center}
	U_{\rm c}(\xi,b)=U_{\rm cap}(\xi,b)\qquad\text{for all }\xi\in\R.
	\end{equation}

    Fix $j$ and write $\sigma=\sigma_j$. By~\eqref{eq:cap-return-v2} and $U_{\rm cap}(0,b)=0$,
	\[
	 \begin{aligned}
	  \mathcal A_j[\vec{\varphi}](s)
	  &=\int_0^1\bigl[\partial_\xi U_{\rm cap}(t\sigma\e^s,b)-a\bigr]\,\dd t,\\
	  \mathcal A_j[\vec{\varphi}]'(s)
	  &=\partial_\xi U_{\rm cap}(\sigma\e^s,b)-a-\mathcal A_j[\vec{\varphi}](s).
	 \end{aligned}
	\]
	Therefore, we immediately have
	\[
	\|\mathcal A_j[\vec{\varphi}]\|_\infty+\|\mathcal A_j[\vec{\varphi}]'\|_\infty
	\le 3\|\partial_\xi U_{\rm cap}(\cdot,b)-a\|_\infty.
	\]
	Fix $s_1>s_2$ and set $r:=s_1-s_2>0$; then $\sigma\e^{s_2}=\e^{-r}\sigma\e^{s_1}$.
	When $r>1$, $|\mathcal A_j[\vec{\varphi}]'(s_2)-\mathcal A_j[\vec{\varphi}]'(s_1)|$ is bounded by $2\|\mathcal A_j[\vec{\varphi}]'\|_\infty$.
	When $0<r\le1$, subtracting the formulas above at $s_1-r$ and $s_1$ shows that
	\[
	|\mathcal A_j[\vec{\varphi}]'(s_1-r)-\mathcal A_j[\vec{\varphi}]'(s_1)|
	\le 2\|\partial_\xi U_{\rm cap}(\e^{-r}\,\cdot,b)-\partial_\xi U_{\rm cap}(\cdot,b)\|_\infty.
	\]
	Then, we obtain
	\[
		\|\mathcal A[\vec{\varphi}]\|_{\mathscr X_\partial}
		\le C\|\partial_\xi U_{\rm cap}(\cdot,b)-a\|_\infty+C\sup_{0<r\le1}r^{-2/3}
		\|\partial_\xi U_{\rm cap}(\e^{-r}\,\cdot,b)-\partial_\xi U_{\rm cap}(\cdot,b)\|_\infty.
	\]
	For the difference $\mathcal A[\vec{\varphi}]-\mathcal A[\vec{\psi}]$ associated with two cap solutions $U_{\rm cap}$ and $\widetilde U_{\rm cap}$, the constant $a$ cancels, and the same estimate holds with $\partial_\xi(U_{\rm cap}-\widetilde U_{\rm cap})(\cdot,b)$ in place of $\partial_\xi U_{\rm cap}(\cdot,b)-a$.

	By~\eqref{eq:cap-base-trace-normalized}, $\partial_\xi U_{\rm cap}(\xi,b)=\partial_\xi U^0(\xi,b)+\partial_\xi U_h^1(\xi,0)$.
	For any $\vec{\varphi},\vec{\psi}\in\overline{\mathscr B}_\partial(\delta_1)$, let $h$ and $\widetilde h$ denote the corresponding Neumann data, with half-line profiles $(h_1,h_2)$ and $(\widetilde h_1,\widetilde h_2)$ as in Corollary~\ref{cor:core-data}.
	Since $\partial_\xi U^0(\cdot,b)-a$ is independent of $\beta$ and linear in $h$, applying Proposition~\ref{p:cap-linear} and Lemma~\ref{lem:log-trace} to the $U^0$ term and Corollary~\ref{cor:cap-traces} to the $U_h^1$ term, and using~\eqref{hprime} and $r^{5/6}\le r^{2/3}$ for $0<r\le1$, we obtain
	\[
	 \begin{aligned}
	  \|\mathcal A[\vec{\varphi}]\|_{\mathscr X_\partial}
	  &\le Ct_0\max_{j=1,2}\|h_j\|_{C^{1,2/3}(\R)}+C_{t_0}\lambda^2,\\
	  \|\mathcal A[\vec{\varphi}]-\mathcal A[\vec{\psi}]\|_{\mathscr X_\partial}
	  &\le Ct_0\max_{j=1,2}\|h_j-\widetilde h_j\|_{C^{1,2/3}(\R)}
	       +C_{t_0}\lambda^2\|h'-\widetilde h'\|_\infty.
	 \end{aligned}
	\]
	Recalling the formula~\eqref{hprime} on each half-line, we deduce from Corollary~\ref{cor:core-data} that
	\[
	 \begin{aligned}
	  \|\mathcal A[\vec{\varphi}]\|_{\mathscr X_\partial}
	  &\le C(\eta)t_0+C(\eta,t_0)\lambda^2,\\
	  \|\mathcal A[\vec{\varphi}]-\mathcal A[\vec{\psi}]\|_{\mathscr X_\partial}
	  &\le \bigl(C(\eta)t_0+C(\eta,t_0)\lambda^2\bigr)\|\vec{\varphi}-\vec{\psi}\|_{\mathscr X_\partial}.
	 \end{aligned}
	\]
	Since $\delta_1<\delta<a\le1$ by Lemmas~\ref{p:profiles}--\ref{lem:endpoint-perturbation} and~\ref{lem:core-branches}, we may choose $t_*=t_*(\eta)\in(0,t_1]$ with $C(\eta)t_*\le\delta_1/4$ and, for each $0<t_0<t_*$, choose $\lambda_0=\lambda_0(\eta,t_0)\in(0,\min\{\lambda_3,\lambda_5\}]$ with $C(\eta,t_0)\lambda_0^2\le\delta_1/4$.
	For every $0<\lambda<\lambda_0$, we then have
	\[
		\|\mathcal A[\vec{\varphi}]\|_{\mathscr X_\partial}
		\le \frac{\delta_1}{2}, \quad 
		\|\mathcal A[\vec{\varphi}]-\mathcal A[\vec{\psi}]\|_{\mathscr X_\partial}
		\le \frac{1}{2}\|\vec{\varphi}-\vec{\psi}\|_{\mathscr X_\partial}.
	\]
	Consequently, $\mathcal A$ maps $\overline{\mathscr B}_\partial(\delta_1)$ into itself with contraction constant at most $1/2$, and admits a unique fixed point $\vec{\varphi}\in\overline{\mathscr B}_\partial(\delta_1)$ by the Banach contraction mapping principle.

	\medskip\noindent\textit{Step~2. Gluing of $\II$ and the weak Gauss--Codazzi equations.}
	At the fixed point $\vec{\varphi}$ of $\mathcal A$, \eqref{eq:match-cap-center} holds.
	On $(-1,1)\times[-b-t_0,b+t_0]$, define $(U,R)$ by
	\[
	(U,R)(\xi,y):=
	\begin{cases}
		(U_{\rm c},R[U_{\rm c}])(\xi,y) & \text{if }|y|\le b,\\[2pt]
		(U_{\rm cap},R[U_{\rm cap}])(\xi,|y|) & \text{if }b<|y|\le b+t_0.
	\end{cases}
	\]
	By~\eqref{eq:match-cap-center}, Proposition~\ref{p:core-weak-gluing}, and Proposition~\ref{p:cap}, $U$ is continuous across $y=\pm b$ and Lipschitz with $\partial_\xi U\ge a/2$ almost everywhere.
	Hence $\Phi(\xi,y):=(U(\xi,y),y)$ is bi-Lipschitz on $(-1,1)\times(-b-t_0,b+t_0)$ and its image contains $\Omega$ in~\eqref{eq:rectangle-domain}; in particular, both $\Phi_{\rm c}^{-1}(\Omega_c)$ and $\Phi_{\rm cap}^{-1}(\Omega_{\mathrm{up}})$ lie in $\{|\xi|<1\}$.
	
	On $\Omega$, we define $\II$ in \eqref{eq:second-form-normalization} by setting
	\[
	(L,M,N)(x,y):=
	\begin{cases}
		(L_{\rm c},M_{\rm c},N_{\rm c})(x,y) & \text{if }|y|<b,\\[2pt]
		(L_{\rm cap},M_{\rm cap},N_{\rm cap})(x,y) & \text{if }b<y<b+t_0,\\[2pt]
		(L_{\rm cap},-M_{\rm cap},N_{\rm cap})(x,-y) & \text{if }-b-t_0<y<-b,
	\end{cases}
	\]
	which coincides with $\II_{\rm c}$ on $\Omega_c$, with $\II_{\rm cap}$ on $\Omega_{\mathrm{up}}$, and with the reflection of $\II_{\rm cap}$ across $y=0$ on $\Omega\cap\{y<-b\}$.
	By~\eqref{eq:core-recovery} and~\eqref{eq:cap-recovery}, we have $L>0$ almost everywhere and
	\[
	 LN-M^2=
	 \begin{cases}
	  B(x,y)^2\eta(y)^2 x^2 & \text{for }|y|<b,\\[2pt]
	  A(|y|-b)^2[\rho'(|y|-b)]^2 & \text{for }b<|y|<b+t_0,
	 \end{cases}
	\]
	which shows that the Gauss equation~\eqref{eq:gauss-smooth} holds almost everywhere in $\Omega$.
	Furthermore, since $U$ is Lipschitz with $\partial_\xi U\ge a/2$, both $DU$ and $(\partial_\xi U)^{-1}$ are bounded on $\Phi^{-1}(\Omega)$, while the proofs of Lemmas~\ref{lem:core-map} and~\ref{lem:cap-density} show that $R$ and $R^{-1}$ are also bounded there.
	Since $L>0$ and $LN-M^2\ge0$ almost everywhere, it follows that
	\[
	 \II\ge0\quad\text{a.e.\ in }\Omega,\qquad
	 \|\II\|_{L^\infty(\Omega)}\le C(\eta,t_0)\lambda.
	\]

	We next verify the weak Codazzi equations, first on each open subrectangle.
	For $|\xi|<1$, it follows from~\eqref{eq:center-horizontal-increments} and the definition of $F_{\rm ext}$ that
	\[
	|U_{\rm c}(\xi,y)|\le(2+2\varepsilon)|\xi|<3\quad \text{for}\; |y|\le b,\quad
	F_{\rm ext}[U_{\rm cap}]=F[U_{\rm cap}]\quad \text{for}\; b<y<b+t_0.
	\]
	Since $B_{\rm ext}=B$ on $[-3,3]\times[-b,b]$, the auxiliary system~\eqref{eq:Codazzi_U} for $U_{\rm c}$ reduces to~\eqref{eq:Codazzi_conjugate_rewritten} on $\Phi_{\rm c}^{-1}(\Omega_c)$.
	On $(-1,1)\times(b,b+t_0)$, Proposition~\ref{p:cap} and the proof of Lemma~\ref{lem:cap-density} ensure that
	\[
	 U_{\rm cap}\in W^{2,12}_{\loc},\qquad
	 R[U_{\rm cap}]\in W^{1,12}_{\loc},\qquad
	 R[U_{\rm cap}]\ge \frac{1}{\sqrt{2}}.
	\]
	Multiplying the interior equation of~\eqref{eq:cap-bvp} by $A^2 R[U_{\rm cap}]$ and combining this with~\eqref{eq:cap-density-integral}, we see that $(U_{\rm cap},R[U_{\rm cap}])$ solves~\eqref{eq:cap-density-derivative} on $(-1,1)\times(b,b+t_0)$ and hence on $\Phi_{\rm cap}^{-1}(\Omega_{\mathrm{up}})$.
	By Lemma~\ref{lem:weak-coordinate-change} and reflection symmetry across $y=0$, \eqref{eq:codazzi-smooth} holds in $\mathscr D'(\Omega\setminus\{y=\pm b\})$.

	Next, we extend~\eqref{eq:codazzi-smooth} across $y=b$ on $\mathcal U_b:=\bigl((-a/2,a/2)\setminus\{0\}\bigr)\times(-b,b+t_0)$.
	For $0<|\xi|<1$, differentiating~\eqref{eq:match-cap-center} in $\xi$ shows that $\partial_\xi U_{\rm c}(\xi,b)=\partial_\xi U_{\rm cap}(\xi,b)=\partial_\xi U(\xi,b)$.
	By Propositions~\ref{p:core-weak-gluing} and~\ref{p:cap}, $\partial_\xi U$ and $\partial_y U$ extend continuously across $y=b$ for $0<|\xi|<1$, with $\partial_y U(\xi,b)=h(\xi)$.
    By~\eqref{eq:core-density-integral}, the trace of $R$ from below is $1$.
    Since $|R[U_{\rm cap}]^2-1|\le C\lambda^2\rho^2$ by Lemma~\ref{lem:cap-density}, $R$ also tends to $1$ as $y\downarrow b$.
	
	Since $B(x,b)=A(0)=1$ and $\eta(b)=\rho'(0)=0$, it follows from~\eqref{eq:core-recovery} and~\eqref{eq:cap-recovery} that $(L_{\rm c},M_{\rm c},N_{\rm c})$ and $(L_{\rm cap},M_{\rm cap},N_{\rm cap})$ extend continuously to $\bigl((-a/2,a/2)\setminus\{0\}\bigr)\times\{b\}$ with the common trace
	\[
	 (L_{\rm c},M_{\rm c},N_{\rm c})(x,b)=(L_{\rm cap},M_{\rm cap},N_{\rm cap})(x,b)
	 =\frac{\bigl(1,-h(\xi),h(\xi)^2\bigr)}{\partial_\xi U(\xi,b)}
	 \qquad\text{at }x=U(\xi,b).
	\]
	By reflection symmetry across $y=0$, defining $(L,M,N)$ on $\bigl((-a/2,a/2)\setminus\{0\}\bigr)\times\{\pm b\}$ by these common traces makes $\II$ continuous on $\Omega\setminus\Gamma$.
	Fix $\zeta\in C_c^\infty(\mathcal U_b)$, and for small $r>0$ choose $\chi_r\in C^\infty(\R)$ with $0\le\chi_r\le1$ satisfying
	\[
	 \chi_r(y)=0 \quad \text{for}\; |y-b|\le r, \qquad
	 \chi_r(y)=1 \quad \text{for}\; |y-b|\ge2r, \qquad
	 |\chi_r'|\le\frac{C}{r}.
	\]
	Testing~\eqref{eq:weak-gc} against $\chi_r\zeta\in C_c^\infty(\Omega_c\cup\Omega_{\mathrm{up}})$, we obtain, for $k=1,2$,
	\[
	 \int_{\mathcal U_b}\chi_r\bigl[\II_{2k}\partial_x\zeta-\II_{1k}\partial_y\zeta
	 -(\Gamma^m_{2k}\II_{1m}-\Gamma^m_{1k}\II_{2m})\zeta\bigr]\,\dd x\,\dd y
	 =\int_{\mathcal U_b}\chi_r'(y)\II_{1k}\zeta\,\dd x\,\dd y.
	\]
	Since $(\II_{11},\II_{12})=\lambda(L,M)$, $\int_{b-2r}^{b-r}\chi_r'(y)\,\dd y=-1$, and $\int_{b+r}^{b+2r}\chi_r'(y)\,\dd y=1$, the right-hand sides for $k=1,2$ converge as $r\downarrow0$ to
	\[
	 \lambda\int_{-a/2}^{a/2}
	 \bigl[(L_{\rm cap},M_{\rm cap})-(L_{\rm c},M_{\rm c})\bigr](x,b)
	 \,\zeta(x,b)\,\dd x=0,
	\]
	while the left-hand sides converge by the dominated convergence theorem.
	Hence~\eqref{eq:weak-gc} holds on $\mathcal U_b$, and by reflection symmetry across $y=0$ it also holds on $\Omega\setminus\{(0,\pm b)\}$.

	Finally, fix $\zeta\in C_c^\infty(\Omega)$, and for small $r>0$ choose $\psi_r\in C^\infty(\R^2)$ with $0\le\psi_r\le1$ such that $\psi_r=0$ on the $r$-balls centered at $(0,\pm b)$, $\psi_r=1$ outside the $2r$-balls, and $|D\psi_r|\le C/r$.
	Testing~\eqref{eq:weak-gc} on $\Omega\setminus\{(0,\pm b)\}$ against $\psi_r\zeta$, we obtain, for $k=1,2$,
	\[
	\begin{aligned}
		&\quad\left|\int_\Omega\psi_r\bigl[\II_{2k}\partial_x\zeta-\II_{1k}\partial_y\zeta
		-(\Gamma^m_{2k}\II_{1m}-\Gamma^m_{1k}\II_{2m})\zeta\bigr]\,\dd x\,\dd y\right|\\
		&=\left|\int_\Omega\bigl(\II_{1k}\partial_y\psi_r-\II_{2k}\partial_x\psi_r\bigr)\zeta\,\dd x\,\dd y\right|\\
		&\le \frac{C}{r}\|\II\|_{L^\infty(\Omega)}\|\zeta\|_\infty
		\sum_{\sigma=\pm1}\int_{r<|(x,y-\sigma b)|<2r}\dd x\,\dd y
		\le C\|\II\|_{L^\infty(\Omega)}\|\zeta\|_\infty r.
	\end{aligned}
	\]
	Letting $r\downarrow0$ and applying the dominated convergence theorem, we establish~\eqref{eq:codazzi-smooth} in $\mathscr D'(\Omega)$.

	\medskip\noindent\textit{Step~3. One-sided limits along $\Gamma$.}
	Since $U_{\rm cap}(\cdot,b)\in C^1(\R)$ and $U_{\rm cap}(0,b)=0$, letting $s\to-\infty$ in~\eqref{eq:cap-return-v2} at the fixed point $\vec{\varphi}=\mathcal A[\vec{\varphi}]$ shows that
	\[
	 \lim_{s\to-\infty}\varphi_1(s)
	 =\lim_{s\to-\infty}\varphi_2(s)
	 =\partial_\xi U_{\rm cap}(0,b)-a=:\tau.
	\]
	Here $\tau=\tau(t_0,\lambda)$ satisfies $|\tau|\le\|\vec{\varphi}\|_{\mathscr X_\partial}\le\delta_1<\delta$, and therefore Proposition~\ref{p:core-weak-gluing} applies with $\tau_1=\tau_2=\tau$.
	For $0<|x|<a/2$ and $|y|\le b$, write $x=U_{\rm c}(\xi,y)$.
	Since $U_{\rm c}(0,y)=0$ and $\partial_\xi U_{\rm c}\ge a/2$, $\xi$ and $x$ have the same sign with $|\xi|\le 2|x|/a$, and hence $\xi\to0^\pm$ uniformly in $y\in[-b,b]$ as $x\to0^\pm$.
	
	Combining Proposition~\ref{p:core-weak-gluing} with~\eqref{eq:core-recovery} and $B(0,y)=1$, we obtain
	\[
	 \begin{aligned}
	  \lim_{x\to0^-}(L(x,y),M(x,y),N(x,y))&=\bigl(z_{1,\tau}(y)^{-1},0,0\bigr),\\
	  \lim_{x\to0^+}(L(x,y),M(x,y),N(x,y))&=\bigl(z_{2,\tau}(y)^{-1},0,0\bigr),
	 \end{aligned}
	\]
	uniformly for $|y|\le b$.
	By~\eqref{eq:second-form-normalization}, this establishes~\eqref{eq:gluing-axis-limit} with $\widehat z_j=z_{j,\tau}$ for $j=1,2$, and we complete the proof of Proposition~\ref{p:gluing}.
\end{proof}

\section{Proof of Theorem~\ref*{thm:main}}\label{sec:proof-main}

\subsection{The local convex graph}\label{sec:realize}

We first apply Mardare's theorem (Theorem~\ref{thm:mardare}) to $(g,\II)$ from Proposition~\ref{p:gluing}, and show that the resulting isometric immersion forms a $C^{1,1}$ convex graph near $\Gamma$.

Smoothness away from $\Gamma$ relies on Proposition~\ref{p:matching}, which establishes that $(U,R)$ from Section~\ref{sec:matching-joins} is smooth on $\{0<|\xi|<1\}\times(-b-t_0,b+t_0)$.
For $t_0$ as in Proposition~\ref{p:gluing}, we choose $\lambda_0=\lambda_0(\eta,t_0)>0$ sufficiently small so that both Proposition~\ref{p:gluing} and Proposition~\ref{p:matching} apply for all $0<\lambda<\lambda_0$.

\begin{proposition}\label{p:graph}
For $t_0$ and $0<\lambda<\lambda_0$ as above, let $(\Omega,g)$ and $\Gamma$ be given by~\eqref{eq:rectangle-domain}--\eqref{eq:rectangle-metric}, and let $\II$ be the form constructed in the proof of Proposition~\ref{p:gluing}.
There exist an open neighborhood $\Omega'\subset\Omega$ of $\Gamma$ and a $C^{1,1}$ isometric embedding $X\colon (\Omega',g)\to\R^3$ satisfying~\eqref{eq:FTS} with $X \in C^\infty(\Omega'\setminus\Gamma)$ and
\[
 X=(Y,H_0\circ Y),\qquad
 X(0,y)=(0,y,0)\quad\text{for }|y|\le b.
\]
Here the map $Y\colon\Omega'\to\mathcal V$ is a $C^{1,1}$ diffeomorphism onto a convex
domain $\mathcal V\subset\R^2$, and the function $H_0\in C^{1,1}(\mathcal V)\cap C^\infty(\mathcal V\setminus\Gamma)$ is convex.
\end{proposition}

\begin{proof}
	\textit{Step~1. Establish smoothness near $\Omega\cap\{\abs{y}\le b,\ x\ne0\}$.}
	Since $\Omega$ is simply connected, $g$ is smooth on $\Omega$, and $\II\in L^\infty(\Omega)$ satisfies~\eqref{eq:gauss-smooth} and~\eqref{eq:codazzi-smooth} in $\mathscr{D}'(\Omega)$, Theorem~\ref{thm:mardare} provides an isometric immersion $X\in C^{1,1}_{\loc}(\Omega;\R^3)$ satisfying~\eqref{eq:FTS} in $\Omega$ and the Gauss formula~\eqref{eq:frame} a.e.\ in $\Omega$.
	
	Let $J=(-b-t_0,b+t_0)$. In the proof of Proposition~\ref{p:gluing}, the image of $(-1,1)\times J$ under $\Phi(\xi,y)=(U(\xi,y),y)$ contains $\Omega$, and $\II$ is recovered from the fixed-point solution $(U,R)$ via the bi-Lipschitz homeomorphism $\Phi\colon\Phi^{-1}(\Omega)\to\Omega$.
	Fix any $(x_0,y_0)\in\Omega$ with $\abs{y_0}\le b$ and $x_0\ne0$, and set $(\xi_0,y_0):=\Phi^{-1}(x_0,y_0)$.
	On the center strip, $U(0,y_0)=0$ and $\partial_\xi U(\cdot,y_0)\ge a/2$ a.e., whence $\abs{x_0}=\abs{U(\xi_0,y_0)}\ge(a/2)\abs{\xi_0}$; since $0<\abs{x_0}<a/2$, we have
	\[
	0<\abs{\xi_0}\le\frac{2\abs{x_0}}{a}<1.
	\]
	By Proposition~\ref{p:matching}, $(U,R)$ is smooth near $(\xi_0,y_0)$, where $\det D\Phi=\partial_\xi U\ge a/2>0$ and $R>0$.
	By the inverse function theorem, $\Phi^{-1}$ is smooth near $(x_0,y_0)$, and~\eqref{eq:core-recovery} and~\eqref{eq:cap-recovery} furnish the smooth representative
	\[
	L=\sqrt{\det g}\,\frac{R\circ\Phi^{-1}}{(\partial_\xi U)\circ\Phi^{-1}},\qquad
	M=-L\bigl((\partial_y U)\circ\Phi^{-1}\bigr),\qquad
	N=\frac{M^2+\lambda^{-2}K_g\det g}{L}
	\]
	near $(x_0,y_0)$.
	By continuity on overlaps, $\II$ admits a unique smooth representative on an open neighborhood $\mathcal U_1\subset\Omega\setminus\Gamma$ of $\Omega\cap\{\abs{y}\le b,\ x\ne0\}$.
	On $\mathcal U_1$, the right-hand side of~\eqref{eq:frame} is a smooth function of $(x,y)$ and $DX$, and bootstrapping from $DX\in C^{0,1}_{\loc}(\mathcal U_1)$ implies $X\in C^\infty(\mathcal U_1;\R^3)$.
	
	\medskip\noindent\textit{Step~2. Straighten $\Gamma$ by parallel-line integration.}
	For $0<\abs{x}<a/2$ and $\abs{y}\le b$, substituting the Christoffel symbols~\eqref{eq:app-christoffel} of $g=\dd x^2+B^2\,\dd y^2$ and~\eqref{eq:second-form-normalization} into~\eqref{eq:frame}, we obtain
	\[
	\begin{cases}
		\partial_y\partial_xX
		=\dfrac{\partial_xB}{B}\,\partial_yX+\lambda M\mathbf n,\\[6pt]
		\partial_y^2X
		=-B(\partial_xB)\,\partial_xX+\dfrac{\partial_yB}{B}\,\partial_yX+\lambda N\mathbf n.
	\end{cases}
	\]
	By Lemma~\ref{lem:ode-B} and~\eqref{eq:gluing-axis-limit}, we have $1/2\le B\le1$ and $\partial_xB,\partial_yB,M,N\to0$ uniformly on $[-b,b]$ as $|x|\to0$, while $\abs{\partial_xX}=1$, $\abs{\partial_yX}=B\le1$, and $\abs{\mathbf n}=1$. By the fundamental theorem of calculus,
	\[
	\sup_{\abs{y}\le b}\abs{DX(x,y)-DX(x,0)}
	\le b\sup_{\abs{y}\le b}\abs{\partial_y DX(x,y)}
	\rightarrow 0
	\qquad\text{as }x\to0.
	\]
	Continuity of $DX$ implies $DX(0,y)=DX(0,0)$ for all $\abs{y}\le b$.
	Since $g(0,0)=I_2$, after a rotation and a translation we normalize $X(0,0)=0$ and $DX(0,0)=(e_1,e_2)$, whence $DX(0,y)=(e_1,e_2)$ and $X(0,y)=(0,y,0)$ for all $\abs{y}\le b$.
	
	\medskip\noindent\textit{Step~3. Construct a $C^{1,1}$ graph chart over a convex domain.}
	Set $Y:=(X^1,X^2)\in C^{1,1}_{\loc}(\Omega;\R^2)$.
	By Step~2, $Y(0,y)=(0,y)$ and $DY(0,y)=I_2$ for $\abs{y}\le b$, which implies $Y(\Gamma)=\Gamma$.
	By continuity of $DY$ and compactness of $\Gamma$, we choose an open subrectangle $Q$ with $\Gamma\subset Q\Subset\Omega$ on which $\norm{DY-I_2}_{L^\infty(Q)}\le 1/2$. Consequently,
	\[
	\abs{Y(q)-Y(p)}\ge\frac12\abs{q-p}\qquad 
	\text{for all } p,q\in Q,
	\]
	while $\det DY>0$ and $\norm{(DY)^{-1}}_{L^\infty(Q)}\le2$.
	By the inverse function theorem, $Y|_Q$ is a $C^{1,1}$ diffeomorphism onto an open neighborhood $Y(Q)\subset\R^2$ of $\Gamma$.
	Choose $\varepsilon_1>0$ small enough that the convex open neighborhood
	\[
	\mathcal V:=\bigl\{q\in\R^2 : \operatorname{dist}(q,\Gamma)<\varepsilon_1\bigr\}
	\]
	satisfies $\mathcal V\Subset Y(Q)$, and set
	\[
	\Omega':=(Y|_Q)^{-1}(\mathcal V)\subset Q,\qquad
	H_0:=X^3\circ(Y|_{\Omega'})^{-1}\in C^{1,1}(\mathcal V).
	\]
	Then $Y|_{\Omega'}\colon\Omega'\to\mathcal V$ is a $C^{1,1}$ diffeomorphism, and $X=(Y,H_0\circ Y)$ is a $C^{1,1}$ isometric embedding on $\Omega'$.
	
	\medskip\noindent\textit{Step~4. Prove convexity of $H_0$ and smoothness away from $\Gamma$.}
	Since $(\partial_xX\times\partial_yX)\cdot e_3=\det DY>0$ on $\Omega'$, the unit normal in~\eqref{eq:FTS} is
	\[
	\mathbf n=\frac{(-DH_0\circ Y,\,1)}{\sqrt{1+\abs{DH_0\circ Y}^2}}
	\qquad\text{in }\Omega'.
	\]
	Because $Y|_{\Omega'}\colon\Omega'\to\mathcal V$ is bi-Lipschitz and $H_0\in C^{1,1}(\mathcal V)$, differentiating $X^3=H_0\circ Y$ twice almost everywhere and taking the inner product of $\partial_i\partial_j X$ with $\mathbf n$ shows that, for $i,j\in\{x,y\}$,
	\begin{equation}\label{eq:graph-hessian}
		\begin{aligned}
		\sqrt{1+\abs{DH_0\circ Y}^2}\,\II_{ij}
		&=\partial_i\partial_j X^3-(DH_0\circ Y)\cdot\partial_i\partial_j Y\\
		&=\bigl[(DY)^\T(D^2H_0\circ Y)DY\bigr]_{ij}
		\quad\text{a.e.\ in }\Omega'.
		\end{aligned}
	\end{equation}
	Since $DY$ is invertible on $\Omega'$ and $Y$ maps null sets to null sets, \eqref{eq:graph-hessian} and $\II\ge0$ a.e.\ in $\Omega'$ imply $D^2H_0\ge0$ a.e.\ in $\mathcal V$. 
	As $H_0\in C^{1,1}(\mathcal V)$, its Hessian is positive semidefinite.
	Then it follows from Dudley~\cite[Theorem~3.1]{Dudley1977} that $H_0$ is convex on the convex domain $\mathcal V$.
	
	Since $H_0$ is convex, $X=(Y,H_0\circ Y)$ is locally convex on $\Omega'$. By Lemma~\ref{lem:convex-regularity} and~\eqref{eq:rectangle-curvature}, we also obtain $X\in C^\infty\bigl(\Omega'\cap\{\abs{y}>b\};\R^3\bigr)$.
	Combined with Step~1, this establishes $X\in C^\infty(\Omega'\setminus\Gamma;\R^3)$, and hence $H_0=X^3\circ(Y|_{\Omega'})^{-1}\in C^\infty(\mathcal V\setminus\Gamma)$.
\end{proof}

\subsection{Perturbation and completion}\label{sec:close}

Since $K_g$ also vanishes on the strips where $\eta=0$ in the center region, we next perturb the height of the convex graph in Proposition~\ref{p:graph}.
This makes the Gaussian curvature positive off $\Gamma$, while keeping the induced metric smooth in the original $(x,y)$ coordinates.

\begin{lemma}\label{lem:height-perturbation}
Let $X=(Y,H_0\circ Y)$ be as in Proposition~\ref{p:graph}. There exist an
open ellipse $E$ centered at the origin with $\Gamma\subset E\Subset\mathcal V$
and a convex function $\Theta\in C^\infty(\overline E)$ such that
\[
 \Theta=0\quad\text{on }\Gamma,\qquad D^2\Theta>0\quad\text{in }E\setminus\Gamma.
\]
On $Y^{-1}(E)$, the function $u=\Theta\circ Y$ is smooth and $X+ue_3$
induces a smooth metric with zero Gaussian curvature along $\Gamma$.
\end{lemma}

\begin{proof}
    We first approximate $\Gamma$ by nested ellipses.	
	For $t\in\R$, $q=(q_1,q_2)\in\R^2$, and integers $j\ge1$, set
	\[
	\vartheta_0(t):=\int_0^{\max\{t,0\}}\e^{-1/v}\,\dd v,\qquad
	P_j(q):=j^2q_1^2+\frac{q_2^2}{(b+j^{-1})^2},\qquad
	\Theta_j(q):=\vartheta_0\bigl(P_j(q)-1\bigr).
	\]
	Then $\vartheta_0\in C^\infty(\R)$ satisfies $\vartheta_0=0$ on $(-\infty,0]$ and $\vartheta_0',\vartheta_0''>0$ on $(0,\infty)$.
	As $j\to\infty$, the compact ellipses $\{P_j\le1\}$ decrease monotonically to $\Gamma=\{0\}\times[-b,b]$, with $\Gamma\subset\{P_j<1\}$ for all $j\ge1$. Thus, we can choose $j_0\ge1$ large enough that the open ellipse $E_{j_0}:=\{P_{j_0}<1\}$ satisfies $\Gamma\subset E_{j_0}\Subset\mathcal V$.
	Each $\Theta_j\in C^\infty(\R^2)$ vanishes on $\{P_j<1\}\supset\Gamma$, and since $D^2P_j>0$,
	\[
	D^2\Theta_j
	=\vartheta_0'(P_j-1)\,D^2P_j+\vartheta_0''(P_j-1)\,DP_j\otimes DP_j\ge 0 \qquad \text{on}\; \R^2
	\]
	and $D^2\Theta_j>0$ on $\{P_j>1\}$.
	
	Since $E_{j_0}\Subset\mathcal V$ and $Y\colon\Omega'\to\mathcal V$ in Proposition~\ref{p:graph} is a homeomorphism, we have $U_{j_0}:=Y^{-1}(E_{j_0})\Subset\Omega'$. For each $j\ge 1$, define
	\[u_j:=\Theta_j\circ Y.
	\]
	Each $u_j$ vanishes on the open neighborhood $Y^{-1}(\{P_j<1\})$ of $\Gamma$, while $X,Y\in C^\infty(\Omega'\setminus\Gamma)$ by Proposition~\ref{p:graph}; hence $u_j$ and $\dd X^3\otimes\dd u_j$ are smooth on $\Omega'$. For each $j\ge 1$, the three norms below are finite by compactness, so we can choose
	 $c_j>0$ such that
	\[
	c_j\Bigl(
	\norm{\Theta_j}_{C^j(\overline{E_{j_0}})}
	+\norm{u_j}_{C^j(\overline{U_{j_0}})}
	+\norm{\dd X^3\otimes\dd u_j}_{C^j(\overline{U_{j_0}})}
	\Bigr)\le 2^{-j},\qquad j\ge 1.
	\]
Consider the series
\begin{equation}
	\label{series}
		\Theta:=\sum_{j=1}^\infty c_j\Theta_j,\qquad
	u=\Theta\circ Y=\sum_{j=1}^\infty c_j u_j,\qquad
	\dd X^3\otimes\dd u=\sum_{j=1}^\infty c_j\,\dd X^3\otimes\dd u_j.
\end{equation}
	Since the $C^m$ norm is bounded by the $C^j$ norm whenever $j\ge m$, for every $m\ge0$, the first series converges in $C^m(\overline{E_{j_0}})$, and the other two converge in $C^m(\overline{U_{j_0}})$.
	Thus $\Theta\in C^\infty(\overline{E_{j_0}})$ is convex with $\Theta=0$ on $\Gamma$, while $u$ and $\dd X^3\otimes\dd u$ are smooth on $\overline{U_{j_0}}$.
	Moreover, for each $q\in E_{j_0}\setminus\Gamma$, choose $j\ge1$ with $P_j(q)>1$; then~\eqref{series} gives $D^2\Theta(q)\ge c_j D^2\Theta_j(q)>0$.
	
		Finally, it remains to verify that $X+ue_3$ induces a smooth Riemannian metric on $U_{j_0}$ with zero Gaussian curvature along $\Gamma$.
	On $U_{j_0}$, set $\widetilde g:=(X+ue_3)^*\delta$, and using $X^*\delta=g$, we obtain
	\[
	\widetilde g
	=g+\dd X^3\otimes\dd u+\dd u\otimes\dd X^3+\dd u\otimes\dd u\in C^\infty(U_{j_0}).
	\]
	For every $v\in\R^2\setminus\{0\}$, invertibility of $DY$ yields $\widetilde g(v,v)=\abs{DY\,v}^2+\abs{\dd(X^3+u)(v)}^2\ge\abs{DY\,v}^2>0$, so $\widetilde g$ is a smooth Riemannian metric on $U_{j_0}$.
	Since each $u_j$ and $\dd X^3\otimes\dd u_j$ vanishes in a neighborhood of $\Gamma$, the $C^m$-convergence in~\eqref{series} gives
	\[
	D^k(\widetilde g-g)|_\Gamma=0, \qquad k=0,1,2,
	\]
	whence $K_{\widetilde g}|_\Gamma=K_g|_\Gamma=0$ by~\eqref{eq:app-intrinsic-curvature} and~\eqref{eq:rectangle-curvature}. Taking $E=E_{j_0}$ completes the proof.
\end{proof}

We next complete this perturbed graph to a closed convex surface and pull its induced metric back to $\mathbb S^2$.

\begin{proposition}\label{p:close}
There exist a compact convex body $\mathcal K\subset\R^3$, a $C^{1,1}$ embedding
$F\colon\mathbb S^2\to\R^3$ onto $\partial\mathcal K$, and a smooth arc
$\Gamma\subset\mathbb S^2$ such that the induced metric $g_*=F^*\delta$
is smooth and
\[
 K_{g_*}=0\quad\text{on }\Gamma,\qquad
 K_{g_*}>0\quad\text{on }\mathbb S^2\setminus\Gamma.
\]
Moreover, $F(\Gamma)$ is a line segment and $F\notin C^2(\mathbb S^2)$.
\end{proposition}

\begin{proof}
	\textit{Step~1. Close the perturbed convex graph onto $\partial\mathcal K$.}
	Write $\Gamma_0:=\{0\}\times[-b,b]$ for the planar segment in~\eqref{eq:rectangle-domain}.
	Let $X$, $E$, $\Theta$, and $u=\Theta\circ Y$ be given by Proposition~\ref{p:graph} and Lemma~\ref{lem:height-perturbation}, and set
	\[
	H:=H_0+\Theta\in C^{1,1}(\overline E)\cap C^\infty(E\setminus\Gamma_0).
	\]
	Since $H_0$ and $\Theta$ are convex, $H$ is convex on $\overline E$ with $D^2H=D^2H_0+D^2\Theta\ge D^2\Theta>0$ in $E\setminus\Gamma_0$.
	Along $\Gamma_0$, $H=0$ by Proposition~\ref{p:graph} and Lemma~\ref{lem:height-perturbation}, so
	\[
	L_0:=\operatorname{graph}(H|_{\Gamma_0})=\{0\}\times[-b,b]\times\{0\}.
	\]
	Applying Lemma~\ref{lem:ellipsoidal-completion} to $H$ on $E$ with $S=\Gamma_0$ yields a compact convex body $\mathcal K\subset\R^3$ and an open neighborhood $V\subset\R^3$ of $L_0$ such that
	\[
	V\cap\partial\mathcal K=V\cap\operatorname{graph}H,
	\]
	and $\partial\mathcal K\setminus L_0$ is smooth with positive Gaussian curvature.
	
	\medskip\noindent\textit{Step~2. Construct a smooth structure on $\partial\mathcal K$ and a $C^{1,1}$ embedding $F\colon\mathbb S^2\to\R^3$.}
	Replacing $V$ by $V\cap(E\times\R)$ if necessary, there exists an open neighborhood $E_0:=\bigl\{q\in E : (q,H(q))\in V\bigr\}$ of $\Gamma_0$ in $E$ such that
	\[
	W_0:=V\cap\partial\mathcal K=\bigl\{(q,H(q)) : q\in E_0\bigr\}
	\]
	is an open neighborhood of $L_0$ in $\partial\mathcal K$.
	
	Set $U_0:=Y^{-1}(E_0)\subset Y^{-1}(E)$ and $\Phi_0:=(X+ue_3)|_{U_0}$.
	Since $X+ue_3=(Y,H\circ Y)$ on $Y^{-1}(E)$ and $Y|_{U_0}\colon U_0\to E_0$ is a homeomorphism, $\Phi_0\colon U_0\to W_0$ is a homeomorphism.
	On $W_0\setminus L_0$, the horizontal projection $\pi(q,z)=q$ is a smooth graph chart of $\partial\mathcal K\setminus L_0$ onto $E_0\setminus\Gamma_0$, and the transition map
	\[
	\pi\circ\Phi_0|_{U_0\setminus\Gamma_0}
	=Y|_{U_0\setminus\Gamma_0}\colon U_0\setminus\Gamma_0\rightarrow E_0\setminus\Gamma_0
	\]
	is a smooth diffeomorphism, since $Y\in C^\infty(\Omega'\setminus\Gamma_0;\R^2)$ by Proposition~\ref{p:graph}.
	Hence the chart $(W_0,\Phi_0^{-1})$ is $C^\infty$-compatible with the smooth structure on $\partial\mathcal K\setminus L_0$, so $\partial\mathcal K$ becomes a smooth closed surface.
	
	Since $\partial\mathcal K$ is homeomorphic to $\mathbb S^2$ via radial projection from an interior point of $\mathcal K$, the classification of compact smooth surfaces~\cite[Chapter~9, Theorem~3.5]{Hirsch} gives a $C^\infty$ diffeomorphism $\Psi\colon\mathbb S^2\to\partial\mathcal K$.
	Let $\iota\colon\partial\mathcal K\hookrightarrow\R^3$ be the inclusion map, and define
	\[
	F:=\iota\circ\Psi\colon\mathbb S^2\to\R^3,\qquad
	\phi:=\Psi^{-1}\circ\Phi_0\colon U_0\to\Psi^{-1}(W_0),\qquad
	\Gamma:=\phi(\Gamma_0)\subset\mathbb S^2.
	\]
	By construction of the smooth structure on $\partial\mathcal K$, $\phi$ is a $C^\infty$ diffeomorphism, $\Gamma$ is a smooth arc, and
	\[
	F\circ\phi=X+ue_3\in C^{1,1}(U_0;\R^3),
	\]
	whose differential has rank two on $U_0$ because $DY$ is invertible.
	
	Moreover, $u=\Theta\circ Y=0$ on $\Gamma_0$ gives $(F\circ\phi)(0,y)=(0,y,0)$ for $\abs{y}\le b$, hence $F(\Gamma)=L_0$ is a line segment.
	Away from $\Gamma$, $\Psi$ restricts to a $C^\infty$ diffeomorphism from $\mathbb S^2\setminus\Gamma$ onto the smooth surface $\partial\mathcal K\setminus L_0$, so $F|_{\mathbb S^2\setminus\Gamma}$ is a smooth embedding.
	Since $F\colon\mathbb S^2\to\partial\mathcal K$ is a homeomorphism, it follows that $F$ is a $C^{1,1}$ embedding onto $\partial\mathcal K$.
	
	\medskip\noindent\textit{Step~3. Verify smoothness and curvature of $g_*$.}
	Since $g_*=F^*\delta$ and $\phi$ is a $C^\infty$ diffeomorphism, we have
	\[
	\phi^*g_*=(F\circ\phi)^*\delta=(X+ue_3)^*\delta
	\qquad\text{on }U_0.
	\]
	By Lemma~\ref{lem:height-perturbation}, $\phi^*g_*$ is a smooth metric on $U_0$ with zero Gaussian curvature along $\Gamma_0$, and hence $g_*$ is smooth on $\Psi^{-1}(W_0)$ with $K_{g_*}=0$ on $\Gamma$.
	On $\mathbb S^2\setminus\Gamma$, since $F$ is a smooth embedding onto $\partial\mathcal K\setminus L_0$, Step~1 implies that $g_*$ is smooth with $K_{g_*}>0$. Thus $g_*$ is smooth on $\mathbb S^2$.
	
	\medskip\noindent\textit{Step~4. Exclude $C^2$ regularity of $F$.}
	Arguing by contradiction, suppose that $F\in C^2(\mathbb S^2;\R^3)$.
	Since $\phi$ and $u$ are smooth on $U_0$, the immersion $X=F\circ\phi-ue_3$ belongs to $C^2(U_0;\R^3)$.
	Then $\partial_x^2X\cdot\mathbf n$ is continuous at $(0,0)\in U_0$, and by~\eqref{eq:FTS}, $\partial_x^2X\cdot\mathbf n=\II_{xx}$ a.e.\ in $U_0$.
	By continuity, this identity holds pointwise on each side of $\Gamma_0$ near the origin.
	Meanwhile, $\widehat z_1$ and $\widehat z_2$ are continuous with $\widehat z_1(0)<\widehat z_2(0)$ by Lemma~\ref{lem:endpoint-perturbation} and Proposition~\ref{p:gluing}, and the uniform limits~\eqref{eq:gluing-axis-limit} therefore imply
	\[
	\lim_{\substack{(x,y)\to(0,0)\\ x<0}}\II_{xx}(x,y)
	=\frac{\lambda}{\widehat z_1(0)}
	>\frac{\lambda}{\widehat z_2(0)}
	=\lim_{\substack{(x,y)\to(0,0)\\ x>0}}\II_{xx}(x,y).
	\]
	This contradicts the continuity of $\partial_x^2X\cdot\mathbf n$ at $(0,0)$. Hence $F\notin C^2(\mathbb S^2)$.
\end{proof}

Combining Proposition~\ref{p:close} with Pogorelov's rigidity theorem (Lemma~\ref{lem:convex-rigidity}), we now complete the proof of Theorem~\ref{thm:main}.

\begin{proof}[Proof of Theorem~\ref{thm:main}]
	Let $\mathcal K$, $F$, $g_*$, and $\Gamma$ be as in Proposition~\ref{p:close}.
	It remains to prove the following claims:
	\begin{itemize}[nosep]
		\item $\Gamma$ is a minimizing $g_*$-geodesic arc.
		\item There is no $C^2$ isometric immersion of $(\mathbb S^2,g_*)$ into $\R^3$.
	\end{itemize}
	
	To prove the first item, let $\gamma$ parametrize $\Gamma$ by arc length with respect to $g_*$.
	Since $F$ is an isometric embedding from $(\mathbb S^2,g_*)$ into $\R^3$, $F\circ\gamma$ moves along the line segment $F(\Gamma)$ at unit speed without reversing direction, and $F$ preserves curve lengths. Thus, for any $s<t$ in the parameter interval, we have
	\[
	t-s=|F(\gamma(t))-F(\gamma(s))|
	\le d_{g_*}(\gamma(s),\gamma(t))
	\le \operatorname{Length}_{g_*}(\gamma|_{[s,t]})=t-s.
	\]
	It follows that $\gamma$ is a unit-speed minimizing geodesic for $g_*$.
	
	Finally, we prove the second item by contradiction.
	Suppose that there exists a $C^2$ isometric immersion $\widetilde F\colon (\mathbb S^2,g_*) \to \R^3$.
	By Lemma~\ref{lem:closed-convexity}, $\widetilde F$ is an embedding onto $\partial\widetilde{\mathcal K}$ for some compact convex body $\widetilde{\mathcal K}\subset\R^3$.
	Since $F$ and $\widetilde F$ are $C^1$ embeddings with $F^*\delta=\widetilde F^*\delta=g_*$, the intrinsic distances satisfy
	\[
	d_{\partial\mathcal K}(F(p),F(q))
	=d_{g_*}(p,q)
	=d_{\partial\widetilde{\mathcal K}}(\widetilde F(p),\widetilde F(q))
	\quad\text{for all }p,q\in\mathbb S^2.
	\]
	Thus $\widetilde F\circ F^{-1}\colon\partial\mathcal K\to\partial\widetilde{\mathcal K}$ is a surjective isometry for the intrinsic distances.
	By Lemma~\ref{lem:convex-rigidity}, there exists a Euclidean rigid motion $\mathcal R\colon\R^3\to\R^3$ such that $\widetilde F\circ F^{-1} = \mathcal R|_{\partial\mathcal K}$, and hence
	\[
	F=\mathcal R^{-1}\circ\widetilde F\in C^2(\mathbb S^2),
	\]
	which contradicts Proposition~\ref{p:close}.
	This completes the proof of Theorem~\ref{thm:main}.
\end{proof}

\begin{appendices}
\section{Preliminaries on surface theory}\label{app:forms}

We use coordinates $(x^1,x^2)=(x,y)$, write $\partial_i=\partial/\partial x^i$,
and sum over repeated indices from $1$ to $2$.
Let $g$ be a smooth Riemannian metric on a domain $\mathcal U\subset\R^2$ and set $(g^{ij})=(g_{ij})^{-1}$.
Its Christoffel symbols and Gaussian curvature are given by
\begin{equation}\label{eq:app-christoffel}
    \Gamma^k_{ij}=\tfrac12 g^{k\ell}
    (\partial_i g_{j\ell}+\partial_j g_{i\ell}-\partial_\ell g_{ij})
\end{equation}
and
\begin{equation}\label{eq:app-intrinsic-curvature}
    K_g\det g
    =g_{1\ell}\bigl(\partial_1\Gamma^\ell_{22}-\partial_2\Gamma^\ell_{12}
    +\Gamma^m_{22}\Gamma^\ell_{1m}-\Gamma^m_{12}\Gamma^\ell_{2m}\bigr).
\end{equation}
For the classical surface formulas, see do Carmo~\cite[Chapters~2--4]{doCarmo}.

For a symmetric bilinear form $\II\in L^\infty_{\loc}(\mathcal U)$,
\eqref{eq:gauss-smooth} holds in $\mathscr D'(\mathcal U)$ if and only if $\det\II=K_g\det g$ almost everywhere in $\mathcal U$.
Writing out~\eqref{eq:codazzi-smooth} in coordinates and integrating by parts, we see that~\eqref{eq:codazzi-smooth} holds in $\mathscr D'(\mathcal U)$ if and only if
\begin{equation}\label{eq:weak-gc}
    \int_{\mathcal U}(\II_{2k}\partial_1\zeta-\II_{1k}\partial_2\zeta)\,\dd x\,\dd y
    =\int_{\mathcal U}(\Gamma^m_{2k}\II_{1m}-\Gamma^m_{1k}\II_{2m})\zeta\,\dd x\,\dd y
\end{equation}
for $k=1,2$ and every $\zeta\in C_c^\infty(\mathcal U)$.
We use the following special case of Mardare's theorem~\cite[Theorem~4.1]{Mardare}
(see also~\cite[Theorem~2.1]{MardareCR}).

\begin{theorem}\label{thm:mardare}
Let $\mathcal U\subset\R^2$ be a simply connected domain with a smooth Riemannian metric $g$.
Suppose that a symmetric bilinear form $\II\in L^\infty_{\loc}(\mathcal U)$ satisfies
\eqref{eq:gauss-smooth} and~\eqref{eq:codazzi-smooth} in $\mathscr D'(\mathcal U)$.
Then there exists an immersion $X\in W^{2,\infty}_{\loc}(\mathcal U;\R^3)$,
unique up to an orientation-preserving Euclidean rigid motion, such that for $i,j\in\{1,2\}$,
\begin{equation}\label{eq:FTS}
 \begin{cases}
 \partial_iX\cdot\partial_jX=g_{ij} & \text{in }\mathcal U,\\[3pt]
 \partial_i\partial_jX\cdot\mathbf n=\II_{ij} & \text{a.e.\ in }\mathcal U,
 \end{cases}
 \qquad
 \mathbf n=\frac{\partial_xX\times\partial_yX}
                {|\partial_xX\times\partial_yX|}.
\end{equation}
\end{theorem}

Differentiating $\partial_iX\cdot\partial_jX=g_{ij}$ almost everywhere
and combining~\eqref{eq:app-christoffel} with~\eqref{eq:FTS}, we obtain the Gauss formula
\begin{equation}\label{eq:frame}
    \partial_i\partial_jX=\Gamma^k_{ij}\partial_kX+\II_{ij}\mathbf n
    \qquad\text{a.e.\ in }\mathcal U .
\end{equation}
In particular, if $\II$ is smooth on an open subset of $\mathcal U$,
then $X$ is smooth there by bootstrapping~\eqref{eq:frame}.

\medskip\noindent
We next record the change of variables used in Section~\ref{sec:corecap}.

\begin{lemma}\label{lem:weak-coordinate-change}
Let $\Phi(\xi,y)=(U(\xi,y),y)$ be a bi-Lipschitz homeomorphism from a planar domain
$\widetilde{\mathcal U}$ onto a planar domain $\mathcal U$ with $\partial_\xi U>0$ a.e.
Let $f,g\in L^\infty_{\loc}(\mathcal U)$ and $h\in L^1_{\loc}(\mathcal U)$.
Then $\partial_y f+\partial_x g=h$ in $\mathscr D'(\mathcal U)$ if and only if
\begin{equation}\label{eq:codazzi-one-form-change}
    \partial_y\bigl[(f\circ\Phi)\partial_\xi U\bigr]
    +\partial_\xi\bigl[g\circ\Phi-(f\circ\Phi)\partial_y U\bigr]
    =(h\circ\Phi)\partial_\xi U
    \quad\text{in }\mathscr D'(\widetilde{\mathcal U}).
\end{equation}
\end{lemma}

\begin{proof}
Since $\Phi$ is bi-Lipschitz with $\det D\Phi=\partial_\xi U>0$ a.e., $(h\circ\Phi)\partial_\xi U\in L^1_{\loc}(\widetilde{\mathcal U})$.
By mollification, both equations admit compactly supported Lipschitz test functions,
with uniform convergence of the functions and $L^1$ convergence of their gradients.
The map $\zeta\mapsto\phi:=\zeta\circ\Phi^{-1}$ is a bijection between these test spaces, and since bi-Lipschitz homeomorphisms preserve null sets, the chain rule holds almost everywhere on $\widetilde{\mathcal U}$:
\[
    \partial_\xi\zeta=(\partial_x\phi\circ\Phi)\,\partial_\xi U,\qquad
    \partial_y\zeta=(\partial_x\phi\circ\Phi)\,\partial_y U+\partial_y\phi\circ\Phi .
\]
Changing variables via $(x,y)=\Phi(\xi,y)$ with Jacobian $\det D\Phi=\partial_\xi U$, we obtain
\[
    \begin{aligned}
    &\int_{\mathcal U}(f\partial_y\phi+g\partial_x\phi+h\phi)\,\dd x\,\dd y\\
    =&\int_{\widetilde{\mathcal U}}\bigl[
        (f\circ\Phi)\partial_\xi U\,\partial_y\zeta
      +\bigl(g\circ\Phi-(f\circ\Phi)\partial_y U\bigr)\partial_\xi\zeta
      +(h\circ\Phi)\partial_\xi U\,\zeta\bigr]\,\dd\xi\,\dd y ,
    \end{aligned}
\]
from which the equivalence follows.
\end{proof}

\medskip\noindent
Finally, we recall the characterization of isothermal coordinates used in Section~\ref{subsec:c31-example}.

\begin{lemma}\label{Lem-Cauchy-Riemann-Beltrami}
Let $g=E\,\dd x^2+2F\,\dd x\,\dd y+G\,\dd y^2$ be a continuous Riemannian metric on a domain $U\subset\R^2$, and let $\Phi=(u,v)$ be an orientation-preserving $C^1$ diffeomorphism onto its image.
Then $(\Phi^{-1})^*g=\e^{2\lambda}(\dd u^2+\dd v^2)$
for some $\lambda\in C^0(\Phi(U))$ if and only if
\begin{equation}\label{eqn:Beltrami}
    \partial_x v=\frac{F\partial_x u-E\partial_y u}{\sqrt{EG-F^2}},\qquad
    \partial_y v=\frac{G\partial_x u-F\partial_y u}{\sqrt{EG-F^2}}.
\end{equation}
In this case,
\begin{equation}\label{eqn:isothermal-lambda}
    \lambda=\frac12\log\left(\frac{EG-F^2}
    {G(\partial_x u)^2-2F\partial_x u\,\partial_y u+E(\partial_y u)^2}\right)\circ\Phi^{-1}.
\end{equation}
\end{lemma}


\section{Smoothness away from the segment}\label{sec:matching-smooth}

Let $(U,R)$ be defined as in Step~2 of the proof of Proposition~\ref{p:gluing}, and let $J=(-b-t_0,b+t_0)$.
In this appendix, we establish the regularity away from $\xi=0$ used in Section~\ref{sec:realize}.
Since $U$ takes affine boundary values at $y=\pm(b+t_0)$, we can work on the whole interval $J$ and treat the interfaces $y=\pm b$ as interior lines.

\begin{proposition}\label{p:matching}
For $t_0$ as in Proposition~\ref{p:gluing} and $\lambda>0$ sufficiently
small depending on $\eta,t_0$, the functions $U,R$ are smooth on
$\{0<|\xi|<1\}\times J$, including both interfaces $y=\pm b$.
\end{proposition}

\begin{proof}
    \textit{Step~1. A weak equation on the whole vertical interval.}
    Fix an open interval $I\Subset(-1,0)$ or $I\Subset(0,1)$.
    On $I\times J$, define $d(y)$, $Z=(Z_1,Z_2):=(\partial_y U,d(y)\partial_\xi U)$, and $(F_1,F_2,f)$ by
    \[
        \begin{aligned}
            d(y)&:=
            \begin{cases}
                \eta(y) & \text{if }|y|\le b,\\
                \rho'(|y|-b) & \text{if }b<|y|<b+t_0,
            \end{cases}\\[4pt]
            (F_1,F_2,f)&:=
            \begin{cases}
                \bigl(RZ_1,\,U^2Z_2/R,\,RB\,\partial_xB\bigr) & \text{if }|y|<b,\\[2pt]
                \bigl(A^2RZ_1,\,A^2Z_2/R,\,0\bigr) & \text{if }b<|y|<b+t_0,
            \end{cases}
        \end{aligned}
    \]
    where $B,\partial_xB$ are evaluated at $(U(\xi,y),y)$ and $A$ is evaluated at $|y|-b$.
    By~\eqref{eq:center-horizontal-increments}, $|U(\xi,y)|<3$ for $|\xi|<1$ and $|y|\le b$, so $B_{\rm ext}=B$ along the entire integration segment in~\eqref{eq:core-density-integral}.
    As shown in Step~2 of the proof of Proposition~\ref{p:gluing}, the first equation of~\eqref{eq:cap-density-derivative} holds on $(-1,1)\times(b,b+t_0)$, and the same equation holds on $I\times(-b-t_0,-b)$ by reflection across $y=0$.
    By~\eqref{eq:match-cap-center}, the traces of $U$ from both sides coincide along $y=\pm b$.
    
    Moreover, since $U$ and $B$ are even in $y$, the integrand in~\eqref{eq:core-density-integral} is odd, which implies $R(\xi,\pm b)=1$.
    Together with $A(0)=1$, this shows that the one-sided traces of $F_1$ both equal $h(\xi)$ at $y=b$ and $-h(\xi)$ at $y=-b$.
    Consequently, the interface boundary terms from~\eqref{eq:Codazzi_U} and~\eqref{eq:cap-density-derivative} cancel, and we obtain
    \begin{equation}\label{eq:joined-weak}
        \partial_y F_1+\partial_\xi(dF_2)=f
        \quad\text{in }\mathscr D'(I\times J),\qquad
        U(\xi,\pm(b+t_0))=a\xi+\beta .
    \end{equation}

    \medskip\noindent\textit{Step~2. Estimates for the linearized equation.}
    For each $\xi\in I$, write $W(\xi):=\bigl(U(\xi,\cdot),Z(\xi,\cdot)\bigr)$ and set
    \[
        \mathscr H:=H^1(J)\times L^2(J;\R^2).
    \]
    We view $F=(F_1,F_2)$ and $f$ as mappings of $W$ into $L^2(J;\R^2)$ and $L^2(J)$, respectively, where $R$ is expressed in terms of $U$ on $(-b,b)$ via~\eqref{eq:core-density-integral}, in terms of $Z$ on $(b,b+t_0)$ via~\eqref{eq:cap-density-integral} with $(\partial_yU)^2=Z_1^2$ and $(\rho')^2(\partial_\xi U)^2=Z_2^2$, and on $(-b-t_0,-b)$ via the reflected formula.
    Fix $\xi,\xi+r\in I$ and $t\in[0,1]$, and set
    \[
        \bar W=(\bar U,\bar Z):=(1-t)W(\xi)+tW(\xi+r).
    \]
    Throughout this step, $R,F,f$ and their Fr\'echet derivatives are evaluated at $\bar W$, $L^2$ norms are taken in $y$ over the indicated subintervals of $J$, and constants may depend on $\eta$ and $t_0$.

    On the center interval $(-b,b)$, differentiating~\eqref{eq:core-density-integral} with respect to $U$ shows that
    \[
        D_U\log R[u](y)
        =-2(\partial_x\log B)\bigl(\bar U(y),y\bigr)u(y)
         -\int_y^b (\partial_{xy}\log B)\bigl(\bar U(s),s\bigr)u(s)\,\dd s .
    \]
    By~\eqref{eq:center-B-factors}, $|\partial_x\log B|+|\partial_x(B\partial_xB)|\le C\eta^2$ and $|\partial_{xy}\log B|\le C|\eta|$, whence $\|D_U R[u]\|_2\le C\|\eta u\|_2$ on $(-b,b)$.
    Since $|\bar Z_1|\le C$ and $|\bar Z_2|\le C|\eta|$, differentiating $F$ and $f$ yields
    \[
        D_Z F=\diag(R,\bar U^2/R),\qquad D_Z f=0,\qquad
        \|D_U F[u]\|_2+\|D_U f[u]\|_2\le C\|\eta u\|_2 .
    \]
    By~\eqref{eq:center-horizontal-increments}, $U(\xi,\cdot)$ and $U(\xi+r,\cdot)$ have the same sign on $(-b,b)$ with absolute values at least $\frac a2\operatorname{dist}(0,I)$, and hence $|\bar U|\ge\frac a2\operatorname{dist}(0,I)$ throughout $(-b,b)$.

    On the two cap intervals, $D_U F=0$ and $f=0$. On the upper cap $(b,b+t_0)$, write $S=R^2$ and $c(y):=(A^2)'(y-b)$.
    For $H=(H_1,H_2)\in L^2(J;\R^2)$, differentiating the equation for $S$ shows that $D_Z S[H]$ solves
    \[
        \partial_y(D_Z S[H])
        =c\bigl(\bar Z_1^2D_Z S[H]+2S\bar Z_1H_1+2\bar Z_2H_2\bigr),
        \qquad D_Z S[H](b)=0 .
    \]
    Since $\|\bar Z\|_2\le C_{t_0}$ and $\|c\|_\infty\le C_{t_0}\lambda^2$, the integrating factor and its reciprocal are bounded by $\exp(\|c\|_\infty\|\bar Z_1\|_2^2)$.
    Integrating the linear equations for $S-1$ and $D_Z S[H]$ and applying the Cauchy--Schwarz inequality, we obtain
    \[
        \|S-1\|_\infty\le C_{t_0}\lambda^2,\qquad
        \|D_Z S[H]\|_\infty\le C_{t_0}\lambda^2\|H\|_2 .
    \]
    By symmetry, both bounds also hold on the lower cap $(-b-t_0,-b)$.
    In particular, for sufficiently small $\lambda$, we have $S\ge1/2$ along all segments under consideration.
    Combining Lemma~\ref{lem:ode-A} with
    \[
        D_Z F[H]=A^2(RH_1,R^{-1}H_2)
                    +A^2D_Z R[H](\bar Z_1,-R^{-2}\bar Z_2),
    \]
    we deduce that $\|D_Z F[H]-H\|_2\le C_{t_0}\lambda^2\|H\|_2$ on both caps.
    Choosing $\lambda>0$ small enough depending only on $\eta$ and $t_0$, we conclude that
    \begin{equation}\label{eq:joined-coercivity}
        \int_J D_Z F[H]\cdot H\,\dd y\ge c_I\|H\|_{L^2(J)}^2,\qquad c_I>0 ,
    \end{equation}
    where $c_I$ depends on $I$ only through the lower bound on $|\bar U|$ in the center, whereas the smallness condition on $\lambda$ is independent of $I$.

    Higher Fr\'echet derivatives of $F$ and $f$ are controlled similarly.
    On $(-b,b)$, $H^1(-b,b)$ embeds into $C[-b,b]$ and all derivatives of $B$ are bounded on $[-3,3]\times[-b,b]$.
    On each cap interval, $Z_i\mapsto Z_i^2$ is smooth from $L^2$ into $L^1$, and integration from $y=\pm b$ maps $L^1$ boundedly into $C$ on the closed cap interval.
    Consequently, \eqref{eq:core-density-integral} and~\eqref{eq:cap-density-integral} define smooth maps into the spaces of continuous functions on each closed piece of $J$ wherever $R>0$.
    The uniform bounds on $\|\bar W\|_{\mathscr H}$, $R$, and $R^{-1}$ therefore bound the Fr\'echet derivatives of $F$ and $f$ of every fixed order along the segments above.

    \medskip\noindent\textit{Step~3. Horizontal difference quotients.}
    We prove by induction on $m$ that $W\in H^m_{\loc}(I;\mathscr H)$ for every integer $m\ge0$.
    For $m=0$, this follows immediately from the Lipschitz bound on $U$.
    Assume $m\ge1$ and $W\in H^{m-1}_{\loc}(I;\mathscr H)$.
    Fix $\chi\in C_c^\infty(I)$ and open subintervals $I_0,I_1$ satisfying $\supp\chi\subset I_0\Subset I_1\Subset I$.
    For $0<|r|<\operatorname{dist}(I_0,\partial I_1)$, so that $I_0+sr\subset I_1$ for all $0\le s\le1$, define
    \begin{gather*}
        \delta_r v(\xi):=\frac{v(\xi+r)-v(\xi)}r,\qquad
        w:=\delta_r\partial_\xi^{m-1}(U-a\xi-\beta),\\
        H:=(\partial_y w,d\,\partial_\xi w),\qquad E:=\|\chi H\|_2 .
    \end{gather*}
    Unless otherwise noted, $L^2$ norms below are taken over $I_0\times J$, and $C>0$ is independent of $r$.
    Since $d$ is independent of $\xi$, we have $H=\delta_r\partial_\xi^{m-1}Z\in L^2(I_0\times J;\R^2)$ for each fixed $r$, with $d\,\partial_\xi w$ understood in the distributional sense.
    The trace maps $H^1(J)\to\R$ at the endpoints of $J$ are bounded and commute with weak differentiation and difference quotients in $\xi$.
    By~\eqref{eq:joined-weak}, $w$ has zero trace at $y=\pm(b+t_0)$, and Poincar\'e's inequality in $y$ together with the fundamental theorem of calculus in $\xi$ implies
    \[
        \|\chi w\|_2\le C E,\qquad
        d\,w=\int_0^1\partial_\xi^{m-1}Z_2(\xi+sr,y)\,\dd s
               -\mathbf 1_{\{m=1\}}ad,\qquad
        \|d\,w\|_2\le C ,
    \]
    where the last estimate follows from the induction hypothesis on $I_1$.

    Let $A_r$ denote $D_ZF$ evaluated at $W(\xi+r)$ when $m\ge2$, and the average of $D_ZF$ along the segment from $W(\xi)$ to $W(\xi+r)$ when $m=1$.
    In either case, \eqref{eq:joined-coercivity} holds with $A_r$ in place of $D_ZF$.
    We show that
    \begin{equation}\label{eq:joined-remainder}
        \begin{aligned}
            \delta_r\partial_\xi^{m-1}F&=A_r[H]+P,\qquad
            g_r:=\delta_r\partial_\xi^{m-1}f,\\
            \|\chi P\|_2+\|\chi g_r\|_2&\le C(1+\sqrt E).
        \end{aligned}
    \end{equation}
    When $m=1$, the mean value theorem expresses $P$ and $g_r$ as the segment averages of $D_U F[w+a]$ and $D_U f[w+a]$, respectively, so Step~2 and $\|d\,w\|_2\le C$ immediately imply~\eqref{eq:joined-remainder}.

    When $m\ge2$, for $G\in\{F,f\}$, the chain rule yields
    \[
        \partial_\xi^{m-1}G(W)
        =DG(W)[\partial_\xi^{m-1}W]
        +\sum_{\substack{k\ge2,\ j_i\ge1\\j_1+\cdots+j_k=m-1}}
           c_{j_1,\ldots,j_k}D^kG(W)
           [\partial_\xi^{j_1}W,\ldots,\partial_\xi^{j_k}W],
    \]
    which holds for weak $\xi$-derivatives by mollifying $W$ in $\xi$, since $H^1_{\loc}(I;\mathscr H)\subset C(I;\mathscr H)$ and $G$ is smooth near the range of $W$.
    Applying $\delta_r$ to the leading term produces
    \[
        D_ZG(W(\xi+r))[H]+D_UG(W(\xi+r))[w]
        +\bigl(\delta_r DG(W)\bigr)[\partial_\xi^{m-1}W(\xi)] .
    \]
    By Step~2, $\|D_UG(W(\xi+r))[w]\|_2\le C\|d\,w\|_2\le C$.
    If $m\ge3$, the induction hypothesis and one-dimensional Sobolev embedding ensure that $\partial_\xi^j W\in L^\infty_{\loc}(I;\mathscr H)$ for $0\le j\le m-2$.
    Whenever $\delta_r$ acts on a factor $\partial_\xi^j W$ with $j\le m-2$, it produces a translate average of $\partial_\xi^{j+1}W$; whenever $\delta_r$ acts on $D^kG(W)$, the mean value theorem produces a factor $\delta_r W$.
    In every resulting term, the derivative orders sum to $m$ and at most one factor has order $m-1$; bounding that factor in $L^2(I_0;\mathscr H)$ and all lower-order factors in $L^\infty(I_0;\mathscr H)$ via the induction hypothesis on $I_1$ establishes~\eqref{eq:joined-remainder} for $m\ge3$.

    If $m=2$, the sum over $k\ge2$ is empty and it remains to bound $\bigl(\delta_r DG(W)\bigr)[\partial_\xi W]$.
    By the induction hypothesis on $I_1$, $\|\delta_r W\|_{L^2(I_0;\mathscr H)}\le C$.
    Since $\partial_\xi\delta_r W=(w,H)$, we have
    \[
        \|\partial_\xi(\chi\delta_r W)\|_{L^2(I_0;\mathscr H)}
        \le C+\|\chi w\|_2+\|\chi \partial_y w\|_2+\|\chi H\|_2
        \le C(1+E).
    \]
    Integrating $\partial_\xi\|\chi\delta_r W\|_{\mathscr H}^2$ in $\xi$ over $I_0$ shows that
    \[
        \|\chi\delta_r W\|_{L^\infty(I_0;\mathscr H)}^2
        \le 2\|\chi\delta_r W\|_{L^2(I_0;\mathscr H)}
             \|\partial_\xi(\chi\delta_r W)\|_{L^2(I_0;\mathscr H)}
        \le C(1+E).
    \]
    Combining this bound with the uniform estimate on $D^2G$ from Step~2, we obtain
    \[
        \bigl\|\chi\bigl(\delta_r DG(W)\bigr)[\partial_\xi W]\bigr\|_2
        \le C\|\chi\delta_r W\|_{L^\infty(I_0;\mathscr H)}
             \|\partial_\xi W\|_{L^2(I_0;\mathscr H)}
        \le C(1+\sqrt E),
    \]
    completing the proof of~\eqref{eq:joined-remainder}.

    \medskip\noindent\textit{Step~4. The energy estimate.}
    We apply $\delta_r\partial_\xi^{m-1}$ to~\eqref{eq:joined-weak} and test against $\chi^2 w$.
    To justify this test function, we mollify $\chi^2w$ with respect to $\xi$: since $\supp\chi\Subset I_0$, $d=d(y)$ is independent of $\xi$, and $w$ vanishes at $y=\pm(b+t_0)$, each mollification with sufficiently small radius belongs to $H_0^1(I_0\times J)$, and the mollified functions, their $y$-derivatives, and $d$ times their $\xi$-derivatives converge in $L^2(I_0\times J)$ to $\chi^2w$, $\chi^2\partial_y w$, and $d\partial_\xi(\chi^2w)$, respectively.
    Passing to the limit in the weak formulation yields
    \[
        \begin{aligned}
            \int_{I_0\times J}\chi^2 A_r[H]\cdot H\,\dd\xi\,\dd y
            =-\int_{I_0\times J}\chi^2(P\cdot H+g_rw)\,\dd\xi\,\dd y
            -2\int_{I_0\times J}\chi\chi' d\,w\,\bigl(A_r[H]+P\bigr)_2\,\dd\xi\,\dd y .
        \end{aligned}
    \]
    Since $A_r$ acts in $y$ at each fixed $\xi$, we have $\chi A_r[H]=A_r[\chi H]$, and Step~2 implies $\|\chi A_r[H]\|_2\le CE$.
    Combining~\eqref{eq:joined-coercivity} and~\eqref{eq:joined-remainder} with the bounds on $w$ from Step~3, we deduce that
    \[
        \begin{aligned}
            c_I E^2
            \le E\|\chi P\|_2+\|\chi w\|_2\|\chi g_r\|_2
                 +2\|\chi'd\,w\|_2\bigl(CE+\|\chi P\|_2\bigr)
            \le C(1+E^{3/2}).
        \end{aligned}
    \]
    Hence $E$ is bounded uniformly for all sufficiently small $r\ne0$.
    Choosing $I_0$ and $\chi$ so that $\chi=1$ on any given compact subinterval of $I$, we obtain $r$-independent bounds on $\delta_r\partial_\xi^{m-1}U$ in $L^2_\xi(H^1(J))$ and on $\delta_r\partial_\xi^{m-1}Z$ in $L^2_\xi(L^2(J;\R^2))$ there, which implies $W\in H^m_{\loc}(I;\mathscr H)$ and completes the induction.

    \medskip\noindent\textit{Step~5. Recover the normal derivatives.}
    By Step~4 and one-dimensional Sobolev embedding, $W\in C^\infty(I;\mathscr H)$.
    By Step~2, $F$ and $f$ depend smoothly on $\xi$ with values in $L^2(J)$, and all $\xi$-derivatives of $R$ are continuous on each closed piece of $J$.
    From $\partial_y F_1=f-\partial_\xi(dF_2)$ it follows that $U,F_1\in C^\infty(I;H^1(J))$, so all horizontal derivatives of $U$ and $F_1$ are jointly continuous on $I\times\overline J$.
    Recovering $\partial_y U$ via
    \[
        \partial_y U=
        \begin{cases}
            F_1/R & \text{if } |y|<b,\\
            F_1/(A^2R) & \text{if } b<|y|<b+t_0,
        \end{cases}
    \]
    we see that $\partial_y U$ and all its horizontal derivatives extend continuously across $y=\pm b$, since the traces of $R$ from both sides equal $1$ there and $A(0)=1$.
    Moreover, 
    \[
        \begin{aligned}
            \partial_y R&=-\frac R B\bigl(\partial_y B+2(\partial_x B)\partial_y U\bigr)
                \qquad \text{for } |y|<b,\\
            \partial_y R&=\frac{(A^2)'}{2R}
                 \bigl((\rho')^2(\partial_\xi U)^2+R^2(\partial_y U)^2\bigr)
                \qquad \text{for } b<y<b+t_0,
        \end{aligned}
    \]
    where in the first identity $\partial_y B$ denotes the partial derivative at fixed $x$, evaluated at $(U(\xi,y),y)$.
    Substituting the expression for $\partial_y U$ into these equations and into $\partial_y F_1=f-\partial_\xi(dF_2)$ expresses $\partial_y U$, $\partial_y F_1$, and $\partial_y R$ on each subinterval in terms of smooth coefficients together with $U,F_1,R$ and their horizontal derivatives; differentiating successively in $y$ proves smoothness up to the interfaces on each closed piece.

    Finally, at $y=b$, both $A-1$ and $\rho'$ vanish to infinite order.
    On the upper cap, the formulas $\partial_y F_1=-\partial_\xi\bigl(A^2(\rho')^2\partial_\xi U/R\bigr)$ and $\partial_y R$ above contain the flat factors $(\rho')^2$ and $(A^2)'$, respectively, so all positive-order $y$-derivatives of $F_1$ and $R$ vanish at $y=b$.
    Since $F_1(\xi,b)=h(\xi)$ and $R(\xi,b)=1$, the upper traces at $y=b$ satisfy
    \[
        \partial_y U(\xi,b)=h(\xi),\qquad
        \partial_y^k(\partial_y U,R)(\xi,b)=(0,0)\qquad\text{for all }k\ge1.
    \]
    Meanwhile, since $\eta=0$ and $B=1$ on $b/2\le y\le b$, it follows from~\eqref{eq:core-density-integral} and~\eqref{eq:Codazzi_U} that
    \[
        U_{\rm c}(\xi,y)=U_{\rm cap}(\xi,b)+(y-b)h(\xi),\qquad R_{\rm c}(\xi,y)=1 .
    \]
    Thus all derivatives of $(U,R)$ from both sides match along $y=b$, and reflection across $y=0$ establishes the same matching along $y=-b$. Since $I$ was arbitrary, the proof is complete.
\end{proof}
\end{appendices}

\bigskip
\phantomsection
\addcontentsline{toc}{section}{Acknowledgments}
\noindent\textbf{Acknowledgments.} We are deeply grateful to Professors YanYan Li and Jingang Xiong for introducing us to this line of research and for many enlightening discussions.

\medskip
\noindent\textbf{Data availability.} No data were generated or analyzed in this study.

\medskip
\noindent\textbf{Conflict of interest.} The authors declare that they have no conflicts of interest.

\phantomsection

\bigskip
\bigskip
\noindent\begin{minipage}{\linewidth}
\raggedright
Q. Jiang\par
School of Mathematical Sciences, Beijing Normal University, Beijing 100875, China\\
Email: \href{mailto:202531130031@mail.bnu.edu.cn}{\textsf{202531130031@mail.bnu.edu.cn}}

\bigskip
Q. Ma\par
Department of Mathematics, Rutgers University--New Brunswick,\\
Hill Center, 110 Frelinghuysen Road, Piscataway, NJ 08854, USA\\
Email: \href{mailto:qi.ma@rutgers.edu}{\textsf{qi.ma@rutgers.edu}}

\bigskip
H.-Y. Wang\par
School of Mathematical Sciences, Laboratory of Mathematics and Complex Systems, MOE\\
Beijing Normal University, Beijing 100875, China\\
Email: \href{mailto:wanghuayang@amss.ac.cn}{\textsf{wanghuayang@amss.ac.cn}}
\end{minipage}
\end{document}